\documentclass[11pt,a4paper,reqno]{amsart}
\usepackage[T1]{fontenc}
\usepackage[utf8]{inputenc}
\usepackage{lmodern}
\usepackage{amssymb,mathtools}
\usepackage[margin=25.7mm,top=26mm,bottom=27mm,headheight=14pt,headsep=13pt]{geometry}
\usepackage[expansion=false]{microtype}
\usepackage{enumitem,needspace,xcolor,booktabs,capt-of}
\usepackage[unicode,hidelinks,
 pdfauthor={Liviu P\u{a}unescu and Florin R\u{a}dulescu},pdftitle={Uncountably many shades between sofic and hyperlinear groups}]{hyperref}
\usepackage{bookmark}
\usepackage{tikz}
\setlist[enumerate]{label=\textup{(\arabic*)},leftmargin=2em,topsep=4pt,itemsep=3pt,parsep=0pt}
\newtheorem{thm}{Theorem}[section]
\newtheorem{main}{Theorem}

\newtheorem{lem}[thm]{Lemma}
\newtheorem{prop}[thm]{Proposition}
\newtheorem{cor}[thm]{Corollary}
\newtheorem*{claimlem}{Lemma}

\theoremstyle{definition}
\newtheorem{defn}[thm]{Definition}

\theoremstyle{remark}
\newtheorem{rem}[thm]{Remark}
\numberwithin{equation}{section}
\newcommand{\Z}{\mathbb Z}
\newcommand{\N}{\mathbb N}

\newcommand{\Cr}{\mathcal C_r}
\newcommand{\Cb}{\mathcal C_{\mathrm{bd}}}
\newcommand{\Sof}{\mathsf{Sof}}
\newcommand{\Hyp}{\mathsf{Hyp}}
\newcommand{\res}{\operatorname{Res}_{\mathrm{sof}}}
\newcommand{\id}{\mathrm{id}}
\newcommand{\one}{\mathbf 1}
\newcommand{\HH}{\mathcal H}
\newcommand{\Pm}{\mathcal P_m}
\newcommand{\ph}{\varphi}
\newcommand{\II}{\mathrm{II}_1}
\newcommand{\dH}{d_{\mathrm H}}
\newcommand{\norm}[1]{\lVert #1\rVert_2}
\newcommand{\ul}{\lim_{n\to\omega}}
\DeclareMathOperator{\tr}{tr}
\DeclareMathOperator{\Tr}{Tr}
\DeclareMathOperator{\Sym}{Sym}
\DeclareMathOperator{\Fix}{Fix}
\DeclareMathOperator{\Aut}{Aut}
\DeclareMathOperator{\Ad}{Ad}
\DeclareMathOperator{\rank}{rank}
\DeclareMathOperator{\Ind}{Ind}
\DeclareMathOperator{\SL}{SL}
\DeclareMathOperator{\diag}{diag}
\DeclareMathOperator{\Spec}{Spec}
\DeclareMathOperator{\Rea}{Re}
\newcommand{\arxiv}[1]{\href{https://arxiv.org/abs/#1}{arXiv:#1}}
\newcommand{\doi}[1]{\href{https://doi.org/#1}{\textup{doi:}#1}}
\allowdisplaybreaks[1]
\newcommand{\RR}{\mathcal R}

\newcommand{\ofactor}{\mathbin{\bar\otimes}}
\title{Uncountably many shades between sofic and hyperlinear groups}
\author{Liviu P\u{a}unescu}
\address[Liviu P\u{a}unescu]{Institute of Mathematics \textquotedblleft Simion Stoilow\textquotedblright\ of the Romanian Academy, Calea Grivi\textcommabelow{t}ei 21, 010702 Bucharest, Romania}
\email{liviu.paunescu@imar.ro}
\author{Florin R\u{a}dulescu}
\address[Florin R\u{a}dulescu]{Dipartimento di Matematica, Universit\`{a} degli Studi di Roma
  \textquotedblleft Tor Vergata\textquotedblright, Via della Ricerca Scientifica 1, 00133 Roma, Italy}
\address{Member of the Institute of Mathematics \textquotedblleft Simion Stoilow\textquotedblright\ of the Romanian Academy, Calea Grivi\textcommabelow{t}ei 21, 010702 Bucharest, Romania}
\email{radulesc@mat.uniroma2.it}
\date{29 December 2026}
\makeatletter
\@ifundefined{subjclassname@2020}{%
  \@namedef{subjclassname@2020}{\textup{2020} Mathematics Subject Classification}%
}{}
\makeatother
\begin{document}

\begin{abstract}
Let $\res(G)$ be the intersection of the kernels of the homomorphisms
of a countable group $G$ into sofic groups. We construct two uncountable families
of classes between the sofic and the hyperlinear groups. In the first,
the elements of $[\res(G),\res(G)]$ have finite order with prime
divisors in a prescribed set. In the second, we iterate the residual
through the countable ordinals. Every nonempty difference of two
classes from these families contains continuum many ICC groups with
isomorphic sofic residuals and isomorphic quotients by these residuals.
Their group von Neumann algebras are pairwise nonisomorphic
McDuff $\II$ factors. We compute the residual of a restricted
wreath product and prove that $H\wr W$ is hyperlinear for every
hyperlinear $H$, where $W$ is the dyadic de Cornulier--Thom group.
Finally, if $G$ admits an approximation by unitaries permuting blocks
of fixed dimension, then $\res(G)$ is abelian. The group $G*\Z$ admits
such an approximation precisely when $G$ is sofic.
\end{abstract}
\maketitle

\section{Introduction}\label{sec:1}

\subsection{The sofic residual}
How much of a hyperlinear group can be detected by homomorphisms
into sofic groups? The intersection of their kernels, the \emph{sofic
residual} $\res(G)$, measures precisely what these homomorphisms lose.
For countable $G$ the quotient $G/\res(G)$ is itself sofic
(Proposition~\ref{thm:2.2}). We shall see that even among hyperlinear
groups the residual can be a quasicyclic group, a solvable group of
any prescribed positive derived length, or the whole group.

The groups we approximate are countable and discrete. Write $\tr_k=k^{-1}\Tr$
for the normalized matrix trace and $\norm{a}^2=\tr_k(a^*a)$ for
$a\in M_k(\mathbb{C})$. We omit the subscript when the size is understood.
A group $G$ is \emph{hyperlinear} if it admits maps
$\ph_n:G\to U(k_n)$ with $\ph_n(1)=I$ and, for all $g,h\in G$,
\begin{equation}\label{eq:1.1}
 \norm{\ph_n(gh)-\ph_n(g)\ph_n(h)}\longrightarrow0,\qquad
 \tr(\ph_n(g))\longrightarrow\delta_{g,1}.
\end{equation}
If the $\ph_n$ can be taken to have values in permutation matrices,
$G$ is \emph{sofic} and $(\ph_n)$ is a sofic approximation. We write
$\Sof$ for the class of sofic groups and $\Hyp$ for the class of
hyperlinear groups. Thus $\Sof\subseteq\Hyp$.
For soficity see Gromov \cite{10} and Weiss \cite{24}, and for
hyperlinearity see R\u{a}dulescu~\cite{19} (see also Capraro and
Lupini~\cite{6}).

Our starting point is the dyadic de Cornulier--Thom group $W$.
It is a central quotient of a group of $8\times8$ matrices over
$\Z[1/2]$ in the family of de Cornulier \cite{7}. Its center is the
Pr\"ufer $2$-group $C\simeq\Z[1/2]/\Z$ (Section~\ref{sec:3}).

\begin{thm}[{Thom \cite[Proposition~3.3]{22}, Burton--Juschenko \cite[Theorem A]{5}}]\label{thm:1.1}
The group $W$ is hyperlinear and nonsofic.
\end{thm}

We prove that $\res(W)=C$. This suggests two ways of
distinguishing hyperlinear groups. We can examine the group structure
of the residual or ask how many iterations of the operation $G\mapsto
\res(G)$ are required to reach the trivial group. For the latter
purpose put
\begin{equation}\label{eq:1.2}
\begin{aligned}
 \res^0(G)&=G,\qquad \res^{\alpha+1}(G)=\res\big(\res^\alpha(G)\big)
      &&\text{for every ordinal }\alpha,\\
 \res^\alpha(G)&=\bigcap_{\beta<\alpha}\res^\beta(G)
      &&\text{for a limit ordinal }\alpha .
\end{aligned}
\end{equation}

\begin{main}\label{thm:A}
There are uncountably many different classes of countable groups between
$\Sof$ and $\Hyp$ that are closed under subgroups and finite direct products.
Two families of such classes are the following.
\begin{enumerate}
\item For a set $S$ of prime numbers let $\Hyp_S$ be the class of all
hyperlinear groups $G$ such that the commutator subgroup of $\res(G)$ is a
torsion group and the orders of its elements have prime factors only in $S$.
Then $\Sof\subsetneq\Hyp_S\subsetneq\Hyp$, and
$\Hyp_S\subseteq\Hyp_{S'}$ if and only if $S\subseteq S'$.
\item For a countable ordinal $\alpha\geq1$ let $\Hyp^{(\alpha)}$ be the class
of all hyperlinear groups $G$ with $\res^\alpha(G)=\{1\}$.
Then $\Hyp^{(1)}=\Sof$, and
$\Hyp^{(\alpha)}\subsetneq\Hyp^{(\beta)}\subsetneq\Hyp$ for all countable ordinals
$1\leq\alpha<\beta$.
\end{enumerate}
\end{main}

The smallest class in (1), $\Hyp_\varnothing$, consists of the
hyperlinear groups with abelian sofic residual. In particular it
contains $W$. Passing to the commutator subgroup in (1) allows us
to detect any prescribed prime $p$, including $2$, in groups whose
residuals already contain $C$. Indeed, $(\Z/p\Z)\wr W$ belongs to
$\Hyp_S$ precisely when $p\in S$.

Throughout, $H\wr G=(\bigoplus_G H)\rtimes G$ denotes the restricted
wreath product for the left translation action. Hayes and Sale
\cite[Theorem~1.3(ii)]{12} proved that it is hyperlinear if $H$ is
hyperlinear and $G$ is sofic. The examples above require a nonsofic
acting group. We deduce the next result from
Proposition~\ref{thm:4.4} and Theorem~\ref{thm:4.5}.

\begin{thm}[Wreath products]\label{thm:1.2}
Let $G$ be a countable group. Suppose there exists an essentially free
probability measure preserving action $G\curvearrowright(\Omega,\mu)$
on a standard probability space for which the von Neumann crossed product
\[
  M_G=L^\infty(\Omega,\mu)\rtimes_\beta G,
  \qquad \beta_g(f)(x)=f(g^{-1}x),
\]
admits a unital trace-preserving $*$-embedding into $\RR^\omega$,
where $\RR$ is the hyperfinite $\II$ factor and $\omega$ is a free
ultrafilter on $\N$. The trace on $M_G$ is the canonical trace
\[
      \tau\Big(\sum_{g\in G} f_g u_g\Big)=\int_\Omega f_1\,d\mu
\]
on finite Fourier sums, with $u_g$ the canonical unitary implementing
$\beta_g$.

Then $H\wr G$ is hyperlinear for every countable hyperlinear group $H$.
In particular, $H\wr W$ is hyperlinear for every such $H$.
\end{thm}

We can also vary the von Neumann algebra of the group while keeping
both the residual and the quotient fixed up to isomorphism. Recall
that a nontrivial group is ICC if all its nonidentity conjugacy classes
are infinite. Its group von Neumann algebra is then a $\II$ factor
\cite[Proposition~1.3.9]{AP}. A factor $M$ of type $\II$ is McDuff
if $M\simeq M\ofactor\RR$.

\begin{main}\label{thm:B}
Let $\mathcal X$ and $\mathcal Y$ be two of the classes $\Hyp_S$ and
$\Hyp^{(\alpha)}$ in Theorem~\ref{thm:A}, and suppose that $\mathcal Y$ is not contained
in $\mathcal X$. Then $\mathcal Y\setminus\mathcal X$ contains a family of
$2^{\aleph_0}$ ICC groups with the following properties.
\begin{enumerate}
\item Their group von Neumann algebras are pairwise nonisomorphic
McDuff $\II$ factors.
\item Their sofic residuals $\res(G)$ are all isomorphic, and their
quotients $G/\res(G)$ are all isomorphic.
\end{enumerate}
\end{main}

Conversely, the ICC groups $(\bigoplus_{p\in S}\Z/p\Z)\wr W$, for
infinite sets $S$ of primes, are distinguished by the classes in
Theorem~\ref{thm:A}(1) and have isomorphic group factors
(Remark~\ref{thm:6.3}). Corollary~\ref{thm:6.4} combines the two
constructions.

\subsection{Approximations with a fixed block size}
A second question concerns the matrices in \eqref{eq:1.1}. In Thom's
approximation of $W$ they permute the coordinate lines. Allowing
arbitrary unitaries between subspaces of a fixed dimension $r$ leads
to the following classes.

For positive integers $r,s$ put $[s]=\{1,\ldots,s\}$, and let
$S_s=\Sym([s])$. We compose permutations from right to left. For a discrete
set $F$ let $\delta_j\in\ell^2(F)$ be the unit vector supported at $j\in F$.
Taking $F=[s]$, we call the subspace $\delta_j\otimes\mathbb{C}^r$ the $j$th block
of $\mathbb{C}^s\otimes\mathbb{C}^r$. A unitary permuting these subspaces has the form
\[
 u(\delta_j\otimes\xi)=\delta_{\sigma_u(j)}\otimes u_j\xi,\qquad
 \sigma_u\in S_s,\quad u_j\in U(r).
\]
These unitaries form the group $U(r)^s\rtimes S_s\subseteq U(rs)$, in
which $S_s$ permutes the $s$ factors $U(r)$. We call $\sigma_u$ the
\emph{block permutation} of $u$.

\begin{defn}\label{thm:1.3}
Let $r\geq1$. A countable group $G$ belongs to $\Cr$ if there are integers
$s_n\geq1$ and maps $\ph_n:G\to U(r)^{s_n}\rtimes S_{s_n}$ with
$\ph_n(1)=I$ that satisfy \eqref{eq:1.1}. We call $(\ph_n)$ a \emph{block model of
size $r$} and put $\Cb=\bigcup_{r\geq1}\Cr$.
\end{defn}

A matrix is \emph{monomial} if it has exactly one nonzero entry in each
row and each column. For a unitary matrix these entries have modulus one.
Equivalently, writing $P_\sigma\delta_j=\delta_{\sigma(j)}$, we have
\[
 u\delta_j=z_j\delta_{\sigma(j)},\qquad
 u=P_\sigma\diag(z_1,\ldots,z_s),\qquad |z_j|=1.
\]
We call a block model of size $1$ a \emph{monomial model}. Requiring
all the phases $z_j$ to be $1$ gives a sofic approximation.
For an integer $b\geq1$, tensoring with $I_b$ preserves the two conditions
in \eqref{eq:1.1} and multiplies the block size by $b$. Thus
\begin{equation}\label{eq:1.3}
 \Sof\subseteq\mathcal C_1\subseteq\Cr\subseteq\mathcal C_{rb}
       \subseteq\Cb\subseteq\Hyp .
\end{equation}
The trace alone does not determine the number of fixed blocks. Indeed,
\begin{equation}\label{eq:1.4}
 \tr_{rs}(u)=\frac1s\sum_{\sigma_u(j)=j}\tr_r(u_j).
\end{equation}
The individual traces on the right can cancel. The matrix
$\diag(I_r,-I_r)$ has trace zero and fixes both blocks. More
significantly, in the monomial model of $W$ each $c\in C$ fixes
every coordinate line, although the trace tends to zero for
$c\ne1$. Adjoining a free generator rules out this phenomenon.

\begin{main}\label{thm:C}
Let $G$ be countable and $r\geq1$.
\begin{enumerate}
\item For every block model $(\ph_n)$ of $G*\Z$ of size $r$, the block
permutations of the matrices $\ph_n(g)$ with $g\in G$ form a sofic
approximation of $G$. In particular,
\[
 G*\Z\in\Cr\quad\Longleftrightarrow\quad
 G*\Z\in\Cb\quad\Longleftrightarrow\quad G\in\Sof .
\]
\item $\Sof\subsetneq\Cr\subsetneq\Hyp$ and
$\Sof\subsetneq\Cb\subsetneq\Hyp$.
\end{enumerate}
\end{main}

Thus $W$ separates $\Sof$ from $\Cr$ for every $r$, whereas $W*\Z$
separates $\Cb$ from $\Hyp$. In particular neither $\Cr$ nor $\Cb$
is closed under free products. For the closure of $\Hyp$ we use
Brown, Dykema and Jung \cite[Corollary~4.5]{4}.

One can see the effect of a free generator in a particular approximation
as follows. Tensor Thom's matrices with $I_r$ and represent the generator
of $\Z$ by independent Haar unitaries $U_n$ of the resulting dimensions
$d_n\to\infty$. Asymptotic freeness in probability follows from
Voiculescu \cite{23}, or \cite[Theorem~3.7]{4} with scalar amalgamation.
Choosing a realization for successively larger finite sets of reduced
words gives a hyperlinear approximation. In the prescribed coordinates
these random unitaries have distance tending in probability to $\sqrt2$
from the group of block permutations with unitary entries. Indeed, the
squared moduli of a column in dimension $d$ have the distribution of
$d$ independent mean-one exponentials divided by their sum. Conditioning
on the last $d-1$ gives
$\Pr(|(U_n)_{11}|>\varepsilon)=(1-\varepsilon^2)^{d-1}$ for
$0<\varepsilon<1$ and $d=d_n$. A union bound over $d^2$ entries
shows that their maximum modulus tends to zero in probability. Each
row of a block unitary $u$ as above has at most $r$ nonzero entries,
so Cauchy--Schwarz gives
\[
  |\tr(u^*U_n)|\le\sqrt r\,\max_{i,j}|(U_n)_{ij}|,\qquad
  \norm{u-U_n}^2=2-2\Rea\tr(u^*U_n).
\]
Theorem~\ref{thm:C} excludes every possible block model for $W*\Z$,
regardless of the coordinates or the choice of approximating matrices.

For a general group the restriction on its sofic residual is as follows.

\begin{main}\label{thm:D}
Let $G$ be countable and $r\geq1$. If $G\in\Cr$, then $\res(G)$ is
abelian. Thus $G$ has an abelian normal subgroup $K$ with sofic quotient
$G/K$.
\end{main}

One may take $K=\res(G)$. The example in Corollary~\ref{thm:11.7}
shows that even in $\mathcal C_1$ this subgroup need not be central.
Combining Theorems~\ref{thm:A}, \ref{thm:C} and~\ref{thm:D} with
Corollaries~\ref{thm:5.5} and~\ref{thm:11.1} gives, for $S\ne\varnothing$,
\begin{equation}\label{eq:1.5}
\begin{gathered}
  \Sof\subsetneq\Cr\subseteq\Cb\subseteq\Hyp_\varnothing
       \subsetneq\Hyp_S\subsetneq\Hyp,\\
  \Sof\subsetneq\Cb\subseteq\Hyp_\varnothing
       \subsetneq\Hyp^{(2)}\subsetneq\Hyp^{(3)}\subsetneq\cdots\subsetneq\Hyp
\end{gathered}
\end{equation}
The uncountably many distinctions in Theorem~\ref{thm:A} come from
varying the condition on the residual. Theorems~\ref{thm:C}
and~\ref{thm:D} locate the classes defined by block size in this
hierarchy. In particular every $\Cr$ lies strictly between $\Sof$
and $\Hyp$. We do not know whether $\mathcal C_r\subseteq\mathcal C_q$
can be strict for $r\mid q$, or whether $\Cb=\Hyp_\varnothing$.

\subsection{Outline of the proofs}
The monomial matrices for $W$ have two indices, a coset and a character.
The coset permutations detect $W/C$. To detect $C$, adjoin to the coset
algebra the cyclic shift $y$ of the character index. The unique element
of order two in $C$ sends $y$ to $-y$. Every nontrivial subgroup of $C$
contains this element. Thus no nonidentity element of $C$ can act
trivially on a nonzero summand of the enlarged abelian algebra
(Proposition~\ref{thm:4.4}).

For Theorem~\ref{thm:1.2}, fix finitely many sites in $G$. A free
action provides a finite partition of unity $(q_i)$ such that
$\beta_u(q_i)\beta_v(q_i)=0$ whenever $u,v$ are distinct sites in this
set. On $\beta_u(q_i)$ represent the copy of $H$ at $u$ in the $i$th
tensor factor. The selected factors are distinct, so the copies
commute and their traces multiply. Translation covariance holds for
every partition. An ultraproduct over an exhaustion of $G$ realizes
these relations for all the sites at once.

The residual calculation is algebraic. If $R=\res(G)\ne1$, then every
homomorphism of $H\wr G$ into a sofic group identifies the copies of
$H$ at sites in the same $R$-orbit. Since distinct copies commute, each
such image factors through $H^{\mathrm{ab}}$. This gives the maximal
sofic quotient $H^{\mathrm{ab}}\wr(G/R)$
(Proposition~\ref{thm:4.7}). For perfect $H$ the entire base survives
in the residual. Iteration of this observation, with direct sums at
limit ordinals, gives the second family of Theorem~\ref{thm:A}.

For Theorem~\ref{thm:B} fix $H\in\mathcal Y\setminus\mathcal X$. For
$\gamma\in\Aut(C)$ form
\[
 Q_\gamma=(W\times W)/\{(c,\gamma(c)):c\in C\},\qquad
 H_\gamma=(H\times Q_\gamma)\wr\Z .
\]
The common image of the two centers is isomorphic to $C$ for every
$\gamma$. The residual formula shows that $H_\gamma$ remains in
$\mathcal Y\setminus\mathcal X$. If uncountably many of the factors
$L(H_\gamma)$ were isomorphic, separability would give two representations
of $W\times W$ into a single factor close on a Kazhdan set. Property
\textup{(T)} forces their kernels, the two graphs of automorphisms, to
agree. This is an application of Ozawa's argument
\cite[proof of Theorem~2]{16}.

To prove that each $L(H_\gamma)$ is McDuff, we construct two central
sequences with nonzero commutator in the ultrapower. Following Jiang
and Wu \cite{JW}, we place two noncommuting unitaries at the same
tensor site, chosen by the minimum of independent random variables
on a distant interval. The probability that a shift by one changes
the chosen site tends to zero. The two sequences are central and
retain the original commutator norm.

Both constructions use Lemma~\ref{tensor:choice}. In the wreath
product construction the prescribed sites select distinct factors.
In the proof of McDuffness an interval and its translate select the
same factor with probability tending to one.

Finally, a block model yields an abelian algebra $A$ of block scalars
in a matrix ultraproduct $M$ with $A'\cap M=M_r(A)$. No nonzero corner
of this commutant contains a $\II$ factor. In a model of $G*\langle
t\rangle$, a positive proportion of fixed blocks for $1\ne g\in G$
would give a common nonzero fixed projection for three conjugates
$t^igt^{-i}$. They generate an ICC group. Compression would put its
group factor in the commutant, proving the contradiction required for
Theorem~\ref{thm:C}.

For Theorem~\ref{thm:D}, the kernel $N$ of the action on $A$ is
virtually abelian. Choose a characteristic abelian subgroup $N_0$ of
finite index in $N$ and put $L=C_N(N_0)$. The groups
$\langle N_0,\ell\rangle$, $\ell\in L$, form a finite family of
abelian subgroups permuted by conjugation. In each block we record
the distinct characters occurring in the restriction to each subgroup.
The resulting action has kernel $C_N(L)=Z(L)$. The number of characters
over each index is bounded. We realize
the action by permutations of finite sets with this bounded number
of extra labels. Thus $G/Z(L)$ is sofic and $\res(G)\le Z(L)$.

\subsection{Organization}
Sections~\ref{sec:2}--\ref{sec:5} prove Theorem~\ref{thm:A}, and
Section~\ref{sec:6} proves Theorem~\ref{thm:B}.
Sections~\ref{blk:abstract} and~\ref{blk:transfer} treat the free product,
and Sections~\ref{blk:characters} and~\ref{blk:backfinite} prove
Theorem~\ref{thm:D}. Consequences and questions follow in
Sections~\ref{sec:11} and~\ref{sec:12}. Appendix~\ref{sec:A} gives
the monomial model of $W$. Appendix~\ref{app:bernoulli} computes the
commutator norm for the corresponding construction on a general
Bernoulli shift. Theorem~\ref{thm:C}(1),
Theorem~\ref{thm:D} and the Bernoulli construction are independent
of the nonsoficity of $W$. We use nonsoficity for the strict separations.

\section{Sofic groups and the sofic residual}\label{sec:2}

\subsection{Sofic approximations}\label{sec:2.1}
For permutations $\sigma,\eta$ of a nonempty finite set $F$ write
\[
  \Fix(\sigma)=\{j\in F:\sigma j=j\},\qquad
  \dH(\sigma,\eta)=\frac{|\{j\in F:\sigma j\ne\eta j\}|}{|F|}.
\]
The permutation matrices $P_\sigma\delta_j=\delta_{\sigma j}$ satisfy
$\norm{P_\sigma-P_\eta}^2=2\dH(\sigma,\eta)$ and
$\tr(P_\sigma)=|\Fix(\sigma)|/|F|$. Thus a countable group $G$ is sofic
if and only if it admits a \emph{sofic approximation}, a sequence of maps
$\sigma_n:G\to\Sym(X_n)$ into the permutation groups of nonempty finite
sets, with $\sigma_n(1)=1$ and
\begin{equation}\label{eq:2.1}
 \dH(\sigma_n(gh),\sigma_n(g)\sigma_n(h))\to0,\qquad
 \frac{|\Fix(\sigma_n(g))|}{|X_n|}\to0\quad(g\ne1).
\end{equation}
The first limit is required for every $g,h\in G$.

We use the permanence results of \cite[Theorem~1]{8}. Soficity passes to
subgroups, free products, finite direct products and extensions with
sofic kernel and amenable quotient. In particular, amenable groups are
sofic. Every countable subgroup of an arbitrary product of sofic groups
is sofic, since finitely many coordinates separate any given finite set
and one can exhaust the subgroup by such sets. This applies in particular
to residually finite groups, in which every nonidentity element survives
in some finite quotient.

\subsection{Group von Neumann algebras}\label{sec:2.2}
For a finite von Neumann algebra $M$ with faithful normal tracial
state $\tau$, write $\mathcal{U}(M)$ for the unitary group and
$\norm{x}^2=\tau(x^*x)$. Denote the von Neumann algebra generated by a
set $S$ by $W^*(S)$. For a countable group $F$ put
$L(F)=W^*(\lambda_F(F))$, where $\lambda_F(g)\delta_h=\delta_{gh}$
on $\ell^2(F)$. The canonical trace satisfies
$\tau(\lambda_F(g))=\delta_{g,1}$.

Suppose a homomorphism $\ph:G\to\mathcal{U}(M)$ satisfies
\begin{equation}\label{eq:2.2}
   \tau(\ph(g))=\delta_{g,1}\qquad(g\in G).
\end{equation}
Then $\ph$ is injective and for every $F\leq G$ the assignment
$\lambda_F(g)\mapsto\ph(g)$ extends to a trace-preserving isomorphism
\begin{equation}\label{eq:2.3}
   L(F)\simeq W^*(\ph(F)).
\end{equation}
Indeed, the $\ph(g)$, $g\in F$, form an orthonormal basis of
$L^2(W^*(\ph(F)),\tau)$ by \eqref{eq:2.2}, Kaplansky density
\cite[Theorem~2.3.1]{AP} and normality of $\tau$.
The unitary $\delta_g\mapsto\ph(g)$ intertwines the left actions.
For the general extension principle see \cite[Lemma~3.4]{HayesKE}.

Fix a free ultrafilter $\omega$ on $\N$. In the tracial ultraproduct
$\prod_\omega(M_n,\tau_n)$ of finite von Neumann algebras with faithful
normal tracial states, $[x_n]$ denotes the class of a uniformly bounded
sequence modulo sequences with $\ul\norm{x_n}=0$. The trace is
$\tau([x_n])=\ul\tau_n(x_n)$, where $\ul$ denotes the ultralimit
\cite[\S5.4]{AP}.

We call $(M,\tau)$ \emph{embeddable} if it embeds trace-preservingly
into an ultrapower of the hyperfinite $\II$ factor $\RR$.
In particular, tracial ultraproducts of matrix algebras are embeddable,
by unital inclusions into $\RR$ in each coordinate.
A countable group $G$ is hyperlinear if and only if $L(G)$ is embeddable.
For ICC groups see R\u{a}dulescu~\cite{19}. For the general case see
\cite[preprint, Exercise~III.2.1 and Theorem~III.2.2]{6}.
With our trace convention the forward implication follows directly
from \eqref{eq:1.1} and \eqref{eq:2.3}.

Embeddability passes to tracial ultraproducts. Indeed, after composing
the coordinate embeddings, combine the outer ultrafilter $\omega$ and
the inner ultrafilters $\omega_n$ by declaring $S\subseteq\N^2$ large if
$\{n:\{j:(n,j)\in S\}\in\omega_n\}\in\omega$. This ultrafilter computes
the iterated limits of traces and squared $2$-norms. See Capraro and
P\u{a}unescu \cite[Theorem~1.3 and Proposition~2.1]{CP} for ultrapowers
of $\RR$ and \cite[preprint, Proposition~III.2.6]{6} for a common inner
ultrafilter.

For two embeddable algebras use independent indices and send
$[x_i]\otimes[y_j]$ to $[x_i\otimes y_j]$ in the corresponding ultrapower
of $\RR\ofactor\RR\simeq\RR$ \cite[Theorem~11.2.2]{AP}. The images of
the two algebras commute and their traces multiply, giving a normal
embedding of the spatial tensor product by the tracial representation.
For countably many factors embed the union of the initial finite products
in their ultraproduct by tensoring with identities in later coordinates
and setting earlier coordinates to zero. This map preserves the trace
and extends by density.

For a nonzero corner lift its unit to projections $p_i$ in $\RR$.
A bounded self-adjoint lift $(a_i)$ satisfies $\norm{a_i^2-a_i}\to0$
along the ultrafilter, so $p_i=\one_{[1/2,\infty)}(a_i)$ gives the same
class by $|t-\one_{[1/2,\infty)}(t)|\le2|t^2-t|$. On a large set
$\tau(p_i)$ is bounded away from zero. Compression therefore embeds the
corner with its normalized trace into the ultraproduct of the normalized
corners $p_i\RR p_i\simeq\RR$ \cite[\S11.2]{AP}.

It follows that every countable subgroup of a product of hyperlinear
groups is hyperlinear. Tensor the models for finitely many coordinates
separating a given finite set, then exhaust the subgroup to obtain
\eqref{eq:1.1}. Free products also preserve hyperlinearity. For
hyperlinear $G_1,G_2$, apply Brown, Dykema and Jung
\cite[Corollary~4.5]{4} over $\mathbb{C}$ to the embeddable algebras $L(G_i)$
with separable preduals, using $L(G_1)*L(G_2)=L(G_1*G_2)$.

\subsection{The sofic residual}\label{sec:2.3}
Recall that $\res(G)$ is the intersection of the kernels of all
homomorphisms from $G$ to sofic groups.

\begin{lem}\label{thm:2.1}
For every countable group $G$, the quotient $G/\res(G)$ is sofic.
\end{lem}
\begin{proof}
For each $g\notin\res(G)$ choose a homomorphism to a sofic group
nontrivial on $g$. Their product has kernel $\res(G)$ and countable
sofic image by Section~\ref{sec:2.1}.
\end{proof}

\begin{prop}[General properties]\label{thm:2.2}
Let $G$ be a countable group.
\begin{enumerate}[label=\textup{(\alph*)}]
\item $\res(G)$ is the smallest normal subgroup with sofic quotient.
In particular $G$ is sofic if and only if $\res(G)=\{1\}$.
\item If $L\leq G$, then $\res(L)\leq\res(G)$. For a finite or countable
direct sum $G=\bigoplus_nG_n$ one has $\res(G)=\bigoplus_n\res(G_n)$.
\item If $F\le G$ has finite index, or if $F$ is normal with $G/F$
amenable, then $\res(F)=\res(G)$.
\item If $A$ is normal in $G$ and $G/C_G(A)$ is sofic, then
$\res(G)$ centralizes $A$.
\item If $\res(G)$ is finite, or finitely generated and residually
finite, then it is abelian.
\end{enumerate}
\end{prop}
\begin{proof}
(a) Lemma~\ref{thm:2.1} gives a sofic quotient. Conversely, if
$G/K$ is sofic then the quotient map kills $\res(G)$, so $\res(G)\le K$.

(b) Restriction to $L$ gives the inclusion. In particular the residual
of the direct sum contains $\bigoplus_n\res(G_n)$. The quotient is
$\bigoplus_n(G_n/\res(G_n))$, which is sofic, giving equality by (a).

(c) If $F$ is normal and $G/F$ amenable, then $\res(F)$ is characteristic
in $F$, hence normal in $G$. The extension $G/\res(F)$ of the sofic group
$F/\res(F)$ by $G/F$ is sofic. Now apply (a) and (b). For $F$ of finite
index take its normal core $F_0$ in $G$, also of finite index. Then
$\res(G)=\res(F_0)\leq\res(F)\leq\res(G)$.

(d) Since $A$ is normal, $C_G(A)$ is normal. By (a) the soficity
of $G/C_G(A)$ forces $\res(G)\le C_G(A)$.

(e) Put $A=\res(G)$. Conjugation embeds $G/C_G(A)$ in $\Aut(A)$,
which is finite for finite $A$ and residually finite for finitely
generated residually finite $A$ by Baumslag~\cite{2}. Indeed, given
$\alpha(a)\ne a$, take a finite-index normal subgroup $U$ missing
$\alpha(a)a^{-1}$. There are finitely many subgroups of index $[A:U]$,
since their coset actions are determined by the images of finitely many
generators and a base point. Their intersection is characteristic and
contained in $U$, so $\alpha$ acts nontrivially on the resulting finite
quotient. Thus $G/C_G(A)$ is residually finite, hence sofic. By (d),
$A$ centralizes itself.
\end{proof}

\subsection{Selecting a tensor factor}\label{tensor:section}
Two arguments below use a partition of unity to choose a tensor
factor. In the wreath product construction we want distinct sites
to choose different factors. In the construction of central sequences
we want a set and its translate to choose the same factor. Both
estimates follow from a single computation.

\begin{lem}\label{tensor:choice}
Let $P$ be an abelian von Neumann algebra and $A$ a von Neumann
algebra, both with faithful normal tracial states. In
\[
             P\ofactor\overline{\bigotimes}_{i\in I} A
\]
with its product trace, write $\iota_i$ for the inclusion of $A$
in the $i$th tensor factor, where $I$ is finite and nonempty.
For a partition of unity $p=(p_i)_{i\in I}$ by projections in $P$,
allowing zero projections, put
\[
                    \Phi_p(x)=\sum_{i\in I}p_i\,\iota_i(x).
\]
Then $\Phi_p$ is a normal unital trace-preserving $*$-embedding.
For two such partitions $p,q$ put $e=\sum_i p_iq_i$.
With $\tau$ denoting the respective traces, for $x,y\in A$ one has
\begin{align}
 \norm{[\Phi_p(x),\Phi_q(y)]}^2
   &=\tau(e)\,\norm{[x,y]}^2, \label{tensor:comm}\\
 \norm{\Phi_p(x)-\Phi_q(x)}^2
   &=2(1-\tau(e))\bigl(\norm{x}^2-|\tau(x)|^2\bigr).
                                  \label{tensor:diff}
\end{align}
Here $[x,y]=xy-yx$. For the partial trace $E_P$ over the copies of
$A$ we also have
\begin{equation}\label{tensor:trace}
 E_P\bigl(\Phi_p(x)\Phi_q(y)\bigr)
       =e\,\tau(xy)+(1-e)\,\tau(x)\tau(y).
\end{equation}
\end{lem}

\begin{proof}
Orthogonality of the $p_i$ gives
$\Phi_p(x)\Phi_p(y)=\sum_i p_i\iota_i(xy)$, and the product trace
gives $\tau(\Phi_p(x))=\sum_i\tau(p_i)\tau(x)=\tau(x)$.
The map is normal as a finite sum of normal maps, preserves adjoints
and the unit, and is injective by faithfulness of the trace.

The projections $p_iq_j$ partition $1$. On $p_iq_j$ the two maps use
the copies $\iota_i$ and $\iota_j$. For $i=j$ the commutator is
$p_iq_i\iota_i([x,y])$ on this projection and for $i\ne j$ it
vanishes. Summing the squared norms proves \eqref{tensor:comm}.
On $p_iq_i$ the partial trace of the product is $p_iq_i\,\tau(xy)$.
On $p_iq_j$ for $i\ne j$ it is $p_iq_j\,\tau(x)\tau(y)$ by the
product trace. This gives \eqref{tensor:trace}. Apply $\tau$ to
\eqref{tensor:trace} with $x^*,x$ in place of $x,y$ and expand
the square to obtain \eqref{tensor:diff}.
\end{proof}

We may use the lemma inside any tracial algebra in which $P$ and
the copies of $A$ commute with one another and the trace of a product
of one element from each of these algebras is the product of their
traces. No independence of the two partitions is required.

\Needspace{9\baselineskip}

\section{The dyadic de Cornulier--Thom group}\label{sec:3}

\subsection{Definition}\label{sec:3.1}
For a commutative ring $R$ with identity, let $K_0(R)$ be the subgroup of $\SL_8(R)$
consisting of the matrices
\[
  \begin{pmatrix}
  1& * & * & *\\
  0& P & * & *\\
  0& 0 & Q & *\\
  0& 0 & 0 & 1
  \end{pmatrix},
  \qquad P,Q\in\SL_3(R),
\]
with consecutive block sizes $1,3,3,1$ and arbitrary entries in the indicated upper
blocks \cite[Definition~2.4]{7}, \cite[Proposition~3.3]{22}.
For the dyadic specialization see also \cite[\S1]{5}. Let $E_{18}$ be the matrix unit
in row one, column eight. For $t\in R$, multiplication on either side by
$z(t)=I_8+tE_{18}$ adds $t$ to the upper right entry. Thus $z(R)=\{z(t):t\in R\}$
is central. Put
\begin{equation}\label{eq:3.1}
 \Lambda=\Z[1/2],\qquad W=K_0(\Lambda)/z(\Z),\qquad
 C=z(\Lambda)/z(\Z)\simeq\Z[1/2]/\Z .
\end{equation}
Theorem~\ref{thm:1.1} gives hyperlinearity and nonsoficity of $W$.
We shall use the monomial approximations of $W$ in Section~\ref{sec:4},
the identities $\res(W)=C$ and $[W,W]=W$ in Section~\ref{sec:5},
and property~(T) in Section~\ref{sec:6}.

\subsection{Monomial approximations}\label{sec:3.2}

\begin{prop}[After Thom]\label{thm:3.1}
The group $W$ in \eqref{eq:3.1} belongs to $\mathcal C_1$. There is a monomial model in
which each element of $C$ fixes every coordinate line and each element of
$W\setminus C$ eventually fixes none.
\end{prop}

This is the case $r=1$ of Definition~\ref{thm:1.3}. The construction
in Thom's second proof of hyperlinearity \cite[pp.~206--207]{22}
uses three observations, made explicit in Appendix~\ref{sec:A}.
\begin{enumerate}[label=\arabic*.]
\item Reduction modulo an odd integer $q>1$ has finite image $F$,
with $z(\Lambda)$ mapping onto a central cyclic subgroup $Z$.
\item In the representation of $F$ induced from a character of $Z$,
the coordinate lines are indexed by $F/Z$. Each matrix permutes the
lines and multiplies the basis vectors by phases. Elements of $Z$ fix
every line, and no other element fixes any.
\item For $q=4^n-1$, a direct sum over $2^n$ characters makes $z(1)$
converge to the identity in $2$-norm, giving a model of $W$.
On $z(t)$ with $t\notin\Z$ the phases average to zero in the limit.
\end{enumerate}

\subsection{The sofic residual and perfectness of \texorpdfstring{$W$}{W}}\label{sec:3.3}
\begin{prop}\label{thm:3.2}
The quotient $W/C$ is residually finite, and $\res(W)=C\simeq\Z[1/2]/\Z$, the
Pr\"ufer $2$-group. This is the center of $W$.
\end{prop}
\begin{proof}
For each odd prime $q$, reduction gives a homomorphism
\[
 W/C\simeq K_0(\Lambda)/z(\Lambda)\ \longrightarrow\
 K_0(\mathbb F_q)/z(\mathbb F_q).
\]
If a matrix represents a nontrivial coset, some entry outside $(1,8)$
differs from that of $I_8$. Any odd prime avoiding the numerator of this
difference detects the coset. Thus $W/C$ is residually finite, hence sofic, and $\res(W)\le C$.

For $d\ge0$ put $C_d=z(2^{-d}\Z)/z(\Z)$. These nested cyclic groups
have orders $2^d$ and union $C$. An element of order $2^d$ generates
$C_d$, so a subgroup with unbounded element orders equals $C$.
The proper subgroups are therefore exactly the $C_d$.
Conjugation by $\diag(2^d,1,\ldots,1)$ scales the off-diagonal entries
of the first row by $2^d$ and preserves the other rows. Since $2$ is a
unit in $\Lambda$, this dilation normalizes $K_0(\Lambda)$ and sends
$z(t)$ to $z(2^dt)$ \cite[discussion preceding Proposition~2.7]{7}.
It induces
\[
 W/C_d \simeq K_0(\Lambda)/z(2^{-d}\Z)
                  \simeq K_0(\Lambda)/z(\Z)=W .
\]
All the quotients $W/C_d$ are nonsofic by Theorem~\ref{thm:1.1}.
Since $W/\res(W)$ is sofic by Lemma~\ref{thm:2.1}, we must have $\res(W)=C$.

Let $a\in K_0(\Lambda)$ represent a central element of $W$.
Conjugation by $\diag(1,P',Q',1)$ with $P',Q'\in\SL_3(\Lambda)$
fixes the upper right entry, so it fixes $a$ itself, since the two
matrices differ by an element of $z(\Z)$. Commutation with the elementary
transvections forces each of $P,Q$ to be scalar, hence the identity
as $\lambda^3=1$ in $\Lambda$ implies $\lambda=1$. Varying $P'$ and
$Q'$ independently forces every off-diagonal block except the upper
right entry to vanish, since no nonzero row or column is invariant
under all transvections. Thus $a\in z(\Lambda)$.
\end{proof}

Consequently the residual is exactly the subgroup fixing all coordinate
lines in Proposition~\ref{thm:3.1}. Every other element eventually moves
all of them.

For the wreath products $W\wr G$ in Section~\ref{sec:5.3} we need
one further property of $W$. We write $[g,h]=ghg^{-1}h^{-1}$
for group commutators.

\begin{lem}\label{thm:3.3}
The group $W$ is perfect, that is, $[W,W]=W$.
\end{lem}
\begin{proof}
We first verify that the two diagonal copies of $\SL_3(\Lambda)$
are generated by elementary matrices. In the first column of a
matrix in $\SL_3(\Lambda)$ choose a nonzero entry $a/2^n$ with $|a|$
least among all entries obtainable by elementary row additions, allowing
all presentations with $n\ge0$. If another entry in the resulting
column is $c/2^m$, write $c=ta+b$ with $0\le b<|a|$. Subtracting
$t2^{n-m}$ times the pivot row replaces this entry by $b/2^m$.
Minimality gives $b=0$. Thus the pivot divides the column, whose
entries generate the unit ideal by expansion of the determinant.
The pivot is therefore a unit.

Write $e_{ij}(t)=I+tE_{ij}$. On two rows the product
\[
 w(u)=e_{12}(u)e_{21}(-u^{-1})e_{12}(u)
     =\begin{pmatrix}0&u\\-u^{-1}&0\end{pmatrix}
\]
gives a signed interchange for $u=1$, and
$w(u)w(-1)=\diag(u,u^{-1})$. We can now reduce the first column
to the first coordinate vector. Repeating the argument in the
remaining $2\times2$ block and using determinant one gives an
upper unitriangular matrix, which row additions reduce to the identity.

After reducing both diagonal blocks of an element of $K_0(\Lambda)$,
clear the upper off-diagonal entries in order of increasing distance
from the diagonal. Each row addition affects only the entry being
cleared and entries farther from the diagonal. Thus the transvections
allowed by the block form generate $K_0(\Lambda)$. Each is a commutator
\[
 I_8+tE_{ij}=[I_8+tE_{ik},I_8+E_{kj}].
\]
Here $k$ is distinct from $i,j$ and both transvections on the right
must be allowed. If $i$ or $j$ belongs to a block of size three,
choose $k$ in that block. For $(i,j)=(1,8)$ choose $k$ in either
middle block. Thus $K_0(\Lambda)$ is perfect, and so is its quotient $W$.
\end{proof}

\section{Free actions and wreath products}\label{sec:4}

Theorem~\ref{thm:A} requires wreath products with a nonsofic acting
group $G$. For hyperlinearity we replace a sofic approximation of $G$
by a free action with embeddable crossed product
(Sections~\ref{sec:4.1} and~\ref{sec:4.2}). The calculation of the
residual in Section~\ref{sec:4.3} requires no approximation hypothesis.

\subsection{Free actions on abelian algebras}\label{sec:4.1}
We first describe freeness using projections in the abelian algebra.
We then show how freeness determines the trace of a representation
implementing the action. Embeddability enters when we deduce
hyperlinearity from this trace. For a unitary $u$ we write
$(\Ad u)(a)=uau^*$.

\begin{defn}\label{thm:4.1}
Let $G$ be a countable group acting by trace-preserving automorphisms
$\beta_g$ on an abelian von Neumann algebra $A$ with a faithful
normal tracial state. We call the action \emph{free} if, for each
$g\ne1$, there is a countable partition of unity by projections
$p_i\in A$ such that
\begin{equation}\label{eq:4.1}
 \sum_i p_i=1,\qquad p_i\beta_g(p_i)=0\quad\text{for every }i .
\end{equation}

We write $G\in\mathcal F$ if there exist a finite von Neumann algebra
$(M,\tau)$ with a faithful normal tracial state, a unital abelian
von Neumann subalgebra $A\subseteq M$ and a homomorphism
$\ph:G\to\mathcal{U}(M)$ satisfying the following conditions.
\begin{enumerate}[label=\textup{(\roman*)}]
\item The unitaries $\ph(g)$ normalize $A$ and the action
$\beta_g(a)=\ph(g)a\ph(g)^*$ on $A$ is free.
\item There is a unital trace-preserving $*$-embedding
$M\hookrightarrow\RR^\omega$.
\end{enumerate}
\end{defn}

Condition (ii) concerns the ambient algebra $M$ with its given trace.
For example, $M$ may be a tracial ultraproduct of matrix algebras
or a von Neumann subalgebra of such an ultraproduct with the induced
trace (Section~\ref{sec:2.2}).

For a measure preserving action of $G$ on a standard probability
space $(\Omega,\mu)$, put $A=L^\infty(\Omega,\mu)$ and
$\beta_g(f)(x)=f(g^{-1}x)$. For fixed $g\ne1$, condition
\eqref{eq:4.1} is equivalent to $\mu(\{x:gx=x\})=0$.
Indeed, on an invariant conull standard Borel subset take a countable
family of measurable sets separating points and closed under complements.
The sets $E\setminus g^{-1}E$ for $E$ in this family cover the moved
points, and each is disjoint from its translate by $g$. Subtracting
the preceding sets in an enumeration gives the required partition
modulo null sets. Conversely a fixed point lying in a member of the
partition also lies in its translate, so the fixed set is null.

\Needspace{11\baselineskip}
\begin{lem}[Partitions for free actions]\label{thm:4.2}
Let $A$ be an abelian von Neumann algebra with a faithful normal
tracial state $\tau$.
\begin{enumerate}[label=\textup{(\alph*)}]
\item For a trace-preserving automorphism $\beta$ of $A$ the following
are equivalent.
\begin{enumerate}[label=\textup{(\roman*)}]
\item There is a countable partition of $1$ by projections $p$ with
$p\beta(p)=0$.
\item There is no nonzero projection $b$ for which $\beta$ fixes $Ab$
pointwise.
\item There is a partition as in (i) with at most three projections.
\end{enumerate}
\item If $G$ acts freely on $A$ by trace-preserving automorphisms
$\beta_g$, then for each finite $E\subseteq G\setminus\{1\}$ there is
a partition $q_1,\ldots,q_m$ of $1$ by projections in $A$ such that
\[
             q_i\beta_g(q_i)=0\quad (1\le i\le m,\ g\in E),
             \qquad m\le 3^{|E|}.
\]
\end{enumerate}
\end{lem}
\begin{proof}
(a) Assume (i). If $Ab$ is fixed pointwise, then $bp=\beta(bp)\le\beta(p)$
for every member $p$ of the partition in (i). Hence $bp=0$ for all
$p$, so $b=0$.

Assume (ii). We first show that every nonzero projection $b$ contains
a nonzero projection $a$ with $a\beta(a)=0$. Otherwise, for each
projection $p\le b$, the projection $p(1-\beta(p))$ must vanish,
since it is orthogonal to its translate. Thus $p\le\beta(p)$.
Equality of traces and faithfulness give $p=\beta(p)$. The projections
under $b$ generate $Ab$, contradicting (ii).

Choose a maximal projection $a$ with $a\beta(a)=0$. Such a projection
exists by Zorn's lemma. For any two members $p,q$ of a chain with
this property, $p\beta(q)=0$ by comparison with the larger member.
Normality of $\beta$ therefore gives the same property for the
supremum. Maximality implies
\[
                   a\vee\beta(a)\vee\beta^{-1}(a)=1.
\]
Indeed, if the complement were nonzero, it would contain a nonzero
projection $c$ with $c\beta(c)=0$. Since $c$ is orthogonal to
both $\beta(a)$ and $\beta^{-1}(a)$, we would have
$(a+c)\beta(a+c)=0$, contrary to maximality. Put $d=1-a-\beta(a)$.
Then $d\le\beta^{-1}(a)$, so $\beta(d)\le a$ and $d\beta(d)=0$.
Also $\beta(a)\beta^2(a)=0$. Thus $a,\beta(a),d$ give (iii) after
zero terms are discarded. The implication (iii) to (i) is immediate.

(b) Take the common refinement of the partitions in (a)(iii) for
$g\in E$. Each nonzero product of one projection from each partition
is orthogonal to all its translates by elements of $E$. There are at
most $3^{|E|}$ such products, and their sum is $1$. For $E=\varnothing$
take the partition consisting of $1$.
\end{proof}

\begin{prop}[Normalizing representations and the canonical trace]\label{thm:4.3}
Let $(M,\tau)$ be a finite von Neumann algebra with a faithful normal
tracial state, and let $A\subseteq M$ be a unital abelian von Neumann
subalgebra. Suppose that a homomorphism $\ph:G\to\mathcal{U}(M)$
of a countable group normalizes $A$ and that the action
$\beta_g=\Ad\ph(g)|_A$ is free in the sense of \eqref{eq:4.1}. Then
\[
             \tau(a\ph(g))=0\qquad (a\in A,\ g\ne1).
\]
Writing $u_g$ for the canonical unitaries of $A\rtimes_\beta G$,
we obtain normal trace-preserving isomorphisms
\[
\begin{aligned}
 L(G)&\ \simeq\ W^*(\ph(G)),&
            \lambda_G(g)&\longmapsto\ph(g),\\
 A\rtimes_\beta G&\ \simeq\ W^*(A,\ph(G)),&
            a u_g&\longmapsto a\ph(g).
\end{aligned}
\]
If, in addition, $M$ embeds trace-preservingly into $\RR^\omega$,
then both $L(G)$ and $A\rtimes_\beta G$ are embeddable.
In particular, $G$ is hyperlinear under this additional hypothesis.
\end{prop}
\begin{proof}
Fix $g\ne1$ and $a\in A$. By Lemma~\ref{thm:4.2}(a) we may choose a partition
in \eqref{eq:4.1} with at most three projections. For each of them,
\[
       p_i\ph(g)p_i=p_i\beta_g(p_i)\ph(g)=0 .
\]
Since $a\in A$ commutes with the $p_i$, traciality gives
\[
 \tau(a\ph(g))=\sum_i\tau(p_i a\ph(g)p_i)
               =\sum_i\tau(a p_i\ph(g)p_i)=0.
\]
Taking $a=1$ gives $\tau(\ph(g))=0$ for $g\ne1$. As $\ph(1)=1$,
we obtain \eqref{eq:2.2}. The first isomorphism follows from
\eqref{eq:2.3}.

\Needspace{7\baselineskip}
For the second isomorphism, let $x=\sum_g a_g u_g$ be a finite
Fourier sum. The covariance relation $\ph(g)a\ph(g)^*=\beta_g(a)$
makes the assignment
\[
              T(x)=\sum_g a_g\ph(g)
\]
a unital $*$-homomorphism. The trace calculation above gives
$\tau(T(x))=\tau(a_1)$, the canonical trace of $x$. Applying this
identity to $x^*x$ shows that $T$ is an isometry for the $2$-norm.
The finite Fourier sums and their images are dense in the respective
$L^2$-spaces by Kaplansky density. Thus $T$ extends to a unitary
between these spaces. It intertwines left multiplication by each
$a\in A$ and $u_g$ with left multiplication by $a$ and $\ph(g)$,
respectively. These operators generate the two von Neumann algebras,
which proves the asserted normal isomorphism
(see also \cite[Lemma~3.4]{HayesKE}).

Finally, if $M$ is embeddable, composition gives
\[
        L(G)\simeq W^*(\ph(G))\subseteq
             W^*(A,\ph(G))\subseteq M\hookrightarrow\RR^\omega .
\]
This also embeds the crossed product. By Section~\ref{sec:2.2}
the embedding of $L(G)$ gives hyperlinearity of $G$.
\end{proof}

\smallskip\noindent\emph{Equivalence with the hypothesis of Theorem~\ref{thm:1.2}.}
Given the action in that theorem, take $A=L^\infty(\Omega,\mu)$,
$M=A\rtimes_\beta G$ and $\ph(g)=u_g$. Essential freeness gives
condition (i) of Definition~\ref{thm:4.1}, and the assumed embedding
of the crossed product gives condition (ii). Hence
$G\in\mathcal F$.

Conversely, suppose $G\in\mathcal F$. To obtain a standard probability
space, choose one partition in \eqref{eq:4.1} for each $g\ne1$.
Let $A_0\subseteq A$ be the unital von Neumann algebra generated by
these projections and all their $G$-translates. It is invariant, and
the action on $A_0$ is still free. It has separable predual since the
$*$-polynomials in these countably many projections with coefficients
in $\mathbb Q+i\mathbb Q$ are dense in $L^2(A_0)$ by Kaplansky density.
Realize $A_0$ on a standard probability space and its automorphisms
by measure preserving transformations
\cite[Corollaries~3.2.2 and~3.3.3]{AP}. Countability of $G$ lets us
restrict to a common invariant conull set on which all group laws
hold. By \eqref{eq:4.1} the action is essentially free.
Proposition~\ref{thm:4.3} applied to $A_0\subseteq M$ gives
\[
        A_0\rtimes_\beta G\simeq W^*(A_0,\ph(G))\subseteq M .
\]
This crossed product is embeddable and has separable predual,
since the algebra on the right is countably generated. Thus we may
also take the ambient algebra in Definition~\ref{thm:4.1} to have
separable predual.

Restriction of $\ph$ gives closure of $\mathcal F$ under subgroups.
For a finite or countable family of groups $G_j\in\mathcal F$ take
models $A_j\subseteq M_j$, $\ph_j$ as in Definition~\ref{thm:4.1}.
The restricted direct product $\bigoplus_jG_j$ acts in
\[
  \overline{\bigotimes}_j A_j\ \subseteq\ \overline{\bigotimes}_j M_j,
  \qquad (g_j)_j\longmapsto\bigotimes_j\ph_j(g_j).
\]
Only finitely many unitaries differ from $1$. The ambient algebra
is embeddable by Section~\ref{sec:2.2}. For any nonidentity tuple,
a partition witnessing freeness at one coordinate $j$ with $g_j\ne1$
still witnesses freeness after tensoring with identities.

\begin{prop}\label{thm:4.4}
Every countable sofic group belongs to $\mathcal F$. The group $W$ belongs
to $\mathcal F$, although it is not sofic.
\end{prop}

\begin{proof}
Let $(\sigma_n)$ be a sofic approximation on $X_n$.
In $M=\prod_\omega M_{|X_n|}(\mathbb{C})$ the homomorphism
$\ph(g)=[P_{\sigma_n(g)}]$ normalizes $A=\prod_\omega\ell^\infty(X_n)$.
For fixed $g\ne1$ color each nontrivial cycle of $\sigma_n(g)$ with
three colors so consecutive points have different colors. The fixed
points have vanishing proportion, so the three color classes define
projections in $A$ satisfying \eqref{eq:4.1}.

For $W$ we keep the monomial model of Proposition~\ref{thm:3.1}
and change the abelian algebra on which it acts. The coset coordinate
detects $W/C$. The elements of $C$ fix every coordinate line, but
their phases vary with the character index $\ell$. To recover that
variation, consider the cyclic shift $S\delta_\ell=\delta_{\ell+1\bmod d}$
on $d$ indices.
If $D_\lambda\delta_\ell=\lambda^\ell\delta_\ell$ for $0\le\ell<d$
and $|\lambda|=1$, then
\[
 D_\lambda S D_\lambda^*\delta_\ell
 =\overline{\lambda}^{\,\ell}\lambda^{\ell+1}\delta_{\ell+1}
 =\lambda S\delta_\ell\qquad (0\le\ell<d-1).
\]
Only the last basis vector can give a different value. Thus a diagonal
unitary which acts trivially by conjugation on the diagonal algebra
can act by a nontrivial rotation on the shift in the ultraproduct.

Recall from Appendix~\ref{sec:A} that reduction modulo $4^n-1$
has image $F_n$ with central subgroup $Z_n=z(\Z/(4^n-1)\Z)$.
In \eqref{eq:A.2} the indices are $0\le\ell<2^n$ and $x\in F_n/Z_n$.
For representatives $t_x$ of these cosets put
$\zeta(\bar a,x)=t_{\bar a x}^{-1}\bar a t_x\in Z_n$.
Since $\chi_{n,\ell}=\chi_{n,1}^{\ell}$,
\begin{equation}\label{eq:4.2}
 u_n(a)\,\delta_{\ell,x}
   =\chi_{n,1}(\zeta(\bar a,x))^\ell\,\delta_{\ell,\bar a x}
       \qquad(a\in K_0(\Lambda)).
\end{equation}
Put $s_n=2^n[F_n:Z_n]$, $M=\prod_\omega M_{s_n}(\mathbb{C})$ and $\ph(w)=[u_n(a)]$ for any lift
$a$ of $w\in W$. This defines a homomorphism, since for another lift
$a'$ we have $a^{-1}a'\in z(\Z)$ and by \eqref{eq:A.1}
$\norm{u_n(a)-u_n(a')}^2=2-2\Rea\tr(u_n(a^{-1}a'))\to0$.
Let $A_0$ be the ultraproduct of the diagonal algebras of functions
of $x$ alone, and let $y=[y_n]$, where
$y_n\delta_{\ell,x}=\delta_{\ell+1,x}$ with indices modulo $2^n$.
Since $y$ commutes with $A_0$, the algebra $A=W^*(A_0,y)$ is abelian.

By \eqref{eq:4.2}, $\ph(w)$ normalizes $A_0$ and for $\ell<2^n-1$,
\[
 u_n(a)\,y_n\,u_n(a)^*\,\delta_{\ell,\bar a x}
   =\chi_{n,1}(\zeta(\bar a,x))\,\delta_{\ell+1,\bar a x}.
\]
Let $b_{w,n}$ be diagonal with value $\chi_{n,1}(\zeta(\bar a,x))$
at $(\ell,\bar a x)$, independent of $\ell$. The exceptional index
$\ell=2^n-1$ accounts for a fraction $2^{-n}$ of the basis, whence
\[
 \norm{u_n(a)\,y_n\,u_n(a)^*-b_{w,n}\,y_n}
 \leq 2\cdot 2^{-n/2}\longrightarrow0.
\]
Hence $\ph(w)\,y\,\ph(w)^*=b_w\,y$ with the unitary $b_w=[b_{w,n}]\in A_0$,
and therefore $\ph(w)A\ph(w)^*=A$.

If $w\notin C$, the permutation $x\mapsto\bar a x$ eventually has
no fixed points by Appendix~\ref{sec:A}. Three colors as above give
\eqref{eq:4.1} in $A_0$.

Write $\beta_w=\Ad\ph(w)|_A$. To handle $C$ we need only its unique involution
$c_*=z(1/2)\bmod z(\Z)$. Put $q_n=4^n-1$. The inverse of $2$
modulo $q_n$ is $(q_n+1)/2$. Since $z(1/2)$ is central, the phase
above is independent of $x$ and equals
\[
     \exp\!\big(\pi i(1+1/q_n)\big)\longrightarrow-1.
     \qquad\text{Thus}\qquad \beta_{c_*}(y)=-y .
\]
Every $1\ne c\in C$ has a power equal to $c_*$. If $\beta_c$
fixed $Ab$ pointwise for a projection $b\in A$, so would $\beta_{c_*}$.
In particular $b$ and $by$ would be fixed, giving
\[
                   by=\beta_{c_*}(by)=-by .
\]
Since $y$ is unitary, $b=0$. Lemma~\ref{thm:4.2}(a) supplies
\eqref{eq:4.1} for $c$. This proves $W\in\mathcal F$.
Nonsoficity is Theorem~\ref{thm:1.1}.
\end{proof}

The same matrices have two different actions. On the original diagonal
every element of $C$ fixes every coordinate line. On $W^*(A_0,y)$ the
coset projections detect $W\setminus C$ and the shift detects $C$.

\subsection{Wreath products}\label{sec:4.2}
In $H\wr G=(\bigoplus_G H)\rtimes G$ we write $(f,g)$ with
$f:G\to H$ finitely supported. The action $(gf)(u)=f(g^{-1}u)$ gives
$(f,g)(f',g')=(f\cdot gf',gg')$. Write $h_u$ for the function equal
to $h$ at $u$ and $1$ elsewhere. The subgroups $H_u=\{h_u:h\in H\}$
commute pairwise and $g h_u g^{-1}=h_{gu}$.

If $G$ is infinite and $H\ne\{1\}$, then $H\wr G$ is ICC
\cite[Proposition~1.3.10]{AP}. Indeed, let
$(f,g)\ne1$. If $g=1$, then the conjugates of $f$ by elements of $G$
have infinitely many different supports. If $g\ne1$, take $1\ne h\in H$
and conjugate $(f,g)$ by $h_u$. When $u$ and $gu$ are outside the support
of $f$, the first component of the result has the value $h$ at $u$, the
value $h^{-1}$ at $gu$, and the values of $f$ elsewhere. Choosing infinitely
many disjoint pairs $\{u,gu\}$ gives infinitely many conjugates.

If $G$ is sofic, then $H\wr G$ is hyperlinear for hyperlinear $H$ and sofic
for sofic $H$~\cite[Theorem~1.3(i),(ii)]{12}. For the first statement it is enough that
$G\in\mathcal F$.

\begin{thm}[Wreath products]\label{thm:4.5}
Let $G$ and $H$ be countable groups. Suppose $G\in\mathcal F$,
equivalently, that $G$ admits an essentially free probability measure
preserving action with embeddable crossed product as in Theorem~\ref{thm:1.2}.
\begin{enumerate}[label=\textup{(\alph*)}]
\item If $H$ is hyperlinear, then $H\wr G$ is hyperlinear.
\item If $H$ also belongs to $\mathcal F$, then $H\wr G\in\mathcal F$.
\end{enumerate}
\end{thm}

For each prescribed finite set of sites we shall realize commuting
copies of the algebra representing $H$ with product trace. The finite partition used to do
this depends on the set of sites. The ultraproduct will give a single
representation for all sites.

\begin{proof}
Let $A_G\subseteq M_G$, $\ph_G$ and $\beta$ be given by Definition~\ref{thm:4.1}
for $G$. In (a) put $M_H=L(H)$ and $\ph_H=\lambda_H$. In (b) let
$A_H\subseteq M_H$ and $\ph_H$ be given by Definition~\ref{thm:4.1} for $H$.
Only in (b) do we need an abelian algebra $A_H$ with a free action.
We may take $M_G$ and $M_H$ with separable preduals. Both algebras
are embeddable, so the finite tensor products below and their tracial
ultraproduct are embeddable by Section~\ref{sec:2.2}.

Fix a partition of unity $q_1,\ldots,q_m$ in $A_G$. For $x\in M_H$
write $x^{(i)}$ for the tensor with $x$ in position $i$ and $1$ elsewhere.
For $u\in G$ put
\begin{equation}\label{eq:4.3}
 \theta_u(x)=\sum_{i=1}^{m}\beta_u(q_i)\otimes x^{(i)}
   \in M_G\bar\otimes M_H^{\bar\otimes m}\qquad (x\in M_H).
\end{equation}
By Lemma~\ref{tensor:choice} each $\theta_u$ is a normal unital
trace-preserving embedding with range commuting with $A_G\otimes1$.
For every partition we have exact covariance,
\[
  (\ph_G(g)\otimes 1)\,\theta_u(x)\,(\ph_G(g)^*\otimes 1)=\theta_{gu}(x).
\]
It remains to arrange commutation and the product trace for distinct
sites. Both depend on how often the translated partitions select the
same tensor factor.

For $u\ne v$ the two copies select factors $i$ and $j$ on the
projection $\beta_u(q_i)\beta_v(q_j)$. They select the same factor on
\[
 e_{u,v}=\sum_i\beta_u(q_i)\beta_v(q_i),\qquad
 \tau(e_{u,v})=\sum_i\tau(\beta_{v^{-1}u}(q_i)q_i).
\]
By \eqref{tensor:comm} and \eqref{tensor:trace},
\begin{equation}\label{eq:4.4}
 \norm{[\theta_u(x),\theta_v(y)]}
        =\tau(e_{u,v})^{1/2}\,\norm{[x,y]},
\end{equation}
\[
 (\id\otimes\tau^{\otimes m})(\theta_u(x)\theta_v(y))
 = (1-e_{u,v})\tau(x)\tau(y)+e_{u,v}\tau(xy).
\]
Here the partial trace is over the $m$ copies of $M_H$. Thus the same
projection measures the possible failure of both properties.

Take increasing nonempty finite sets $F_k$ with union $G$. Apply
Lemma~\ref{thm:4.2}(b) to $E_k=F_k^{-1}F_k\setminus\{1\}$.
Write $q_{1,k},\ldots,q_{m_k,k}$ for the resulting partition and
$\theta_{u,k}$ for the map in \eqref{eq:4.3}. For distinct $u,v\in F_k$,
\[
  \beta_u(q_{i,k})\beta_v(q_{i,k})
   =\beta_v\big(\beta_{v^{-1}u}(q_{i,k})q_{i,k}\big)=0 .
\]
Thus the corresponding $e_{u,v}$ vanishes. By \eqref{eq:4.4} the
copies for these sites commute already at stage $k$.

Put $M=\prod_\omega(M_G\ofactor M_H^{\bar\otimes m_k})$, identify
$M_G$ with its constant copy and put $\theta_u(x)=[\theta_{u,k}(x)]$.
Each $\theta_u$ is a unital trace-preserving $*$-homomorphism, hence a
normal embedding. Indeed, for a bounded increasing net of positive
elements the supremum of their images is dominated by the image of
the supremum and has the same trace. The ranges commute pairwise,
since any two sites eventually belong to $F_k$. They also commute
with $A_G$.

For distinct $u_1,\ldots,u_s\in G$, $x_j\in M_H$ and $a\in A_G$ we have
\begin{equation}\label{eq:4.5}
 \tau\big(a\,\theta_{u_1}(x_1)\cdots\theta_{u_s}(x_s)\big)
 =\tau(a)\,\tau(x_1)\cdots\tau(x_s).
\end{equation}
To see this, take $k$ with all $u_j\in F_k$. In the expansion of the
product at stage $k$, the coefficient
$\prod_j\beta_{u_j}(q_{i_j,k})$ vanishes if two indices $i_j$ coincide.
For distinct indices the partial trace over the tensor factors gives
$\prod_j\tau(x_j)$ times this coefficient. The coefficients sum to
$1$. Multiplication by $a$ and application of the trace give
\eqref{eq:4.5} at every such stage, hence in the ultraproduct.

Define
\[
 \ph(f,g)=\Big(\prod_{u\in G}\theta_u\big(\ph_H(f(u))\big)\Big)\,\ph_G(g).
\]
Only finitely many factors differ from $1$, and they commute. Covariance
$\Ad\ph_G(g)\circ\theta_u=\theta_{gu}$ gives the multiplication law of
$H\wr G$.

(a) For $g=1$ the trace is $\delta_{f,1}$ by \eqref{eq:4.5} and the
regular trace of $H$. For $g\ne1$, expansion at each coordinate gives
a finite sum of terms $a\,\ph_G(g)\otimes x$ with $a\in A_G$.
Each has trace zero by Proposition~\ref{thm:4.3}. Thus \eqref{eq:2.3}
embeds $L(H\wr G)$ in $M$.

(b) The algebra $A=W^*(A_G,\theta_u(A_H):u\in G)$ is abelian.
The unitaries $\ph_G(g)$ permute the copies of $A_H$ and normalize
$A_G$. Each $\theta_u(\ph_H(h))$ normalizes its own copy of $A_H$
and centralizes the other copies and $A_G$. Hence $\ph$ normalizes
$A$. If $g\ne1$, the projections in \eqref{eq:4.1} for $g$ in $A_G$
also work for $(f,g)$. If $g=1$ and $f(u)\ne1$, take the projections
$p_i\in A_H$ for $f(u)$. Then $\Ad\ph(f,1)$ acts on $\theta_u(p_i)$
by $\theta_u(\Ad\ph_H(f(u))(p_i))$, proving \eqref{eq:4.1} again.
Thus $A\subseteq W^*(A,\ph(H\wr G))\subseteq M$ realizes (b).
\end{proof}

\begin{proof}[Proof of Theorem~\ref{thm:1.2}]
For the action in the statement, the data in Theorem~\ref{thm:4.5}(a) are
\[
 A_G=L^\infty(\Omega,\mu),\quad M_G=A_G\rtimes_\beta G,\quad
 \ph_G(g)=u_g,\qquad M_H=L(H),\quad \ph_H(h)=\lambda_H(h).
\]
For each measurable set $E$, the projection $p_E=\one_E\in A_G$
satisfies $u_gp_Eu_g^*=p_{gE}$. Essential freeness gives
\eqref{eq:4.1} for these projections, so Lemma~\ref{thm:4.2}(b)
provides the finite partitions. The canonical trace gives
$\tau(a u_g)=0$ for $a\in A_G$ and $g\ne1$.
We use the embedding of the whole crossed product $M_G$ because
it preserves the projections, the unitaries and their joint trace.
Hyperlinearity of $H$ gives embeddability of
$M_H$. Theorem~\ref{thm:4.5}(a) now applies, and
Proposition~\ref{thm:4.4} gives the assertion for $W$.
\end{proof}

\begin{rem}\label{thm:4.6}
For abelian $H$ and infinite $G$, Theorem~\ref{thm:4.5}(a) also follows from
Ab\'ert and Weiss \cite[Theorem~1]{1}. Indeed, take the free action
on a standard probability space $(X,\mu)$ furnished by
Definition~\ref{thm:4.1}. It weakly contains the Bernoulli shift on
$Y=\widehat H^G$ with product Haar measure. To see the implication,
enumerate a countable generating Boolean algebra of measurable subsets
of $Y$ closed under the action, and exhaust $G$ by finite sets. For the
partition generated by the first $n$ sets, choose a partition of $X$
approximating the measures of all intersections of an atom with a
translate of an atom for the first $n$ group elements, including $1$.
If there are $m_n$ atoms, use error less than $1/(n m_n^2)$ per pair.
Then the error for unions of atoms is at most $1/n$.

The corresponding indicator classes in $L^\infty(X)^\omega$ preserve
Boolean operations and measure. They also preserve translates, since
the measure of the symmetric difference is determined by the two
measures and the measure of the intersection. This gives an equivariant
trace-preserving embedding of $L^\infty(Y)$ by extension from simple
functions. With the constant implementing unitaries it gives an
embedding of $L^\infty(Y)\rtimes G=L(H\wr G)$ in
$(L^\infty(X)\rtimes G)^\omega$ by the same Fourier trace argument
and \cite[Lemma~3.4]{HayesKE}.
For finite $G$ apply \cite[Theorem~1.3(ii)]{12} directly.

Gao, Kunnawalkam Elayavalli and Patchell \cite[preprint, Theorem~3.8]{9}
prove that a generalized wreath product of two hyperlinear groups is
hyperlinear when the action of the second group on the index set is sofic. Their result does not apply to the
regular action of $W$, since soficity of the action of a group on
itself by left multiplication implies soficity of the group
\cite[preprint, Theorem~2.12]{9}.

For a countable group $G$ one has
\[
 G\in\mathcal F\quad\Longleftrightarrow\quad\Z\wr G\text{ is hyperlinear}.
\]
Thus a single base group $\Z$ suffices to test whether $H\wr G$ is
hyperlinear for every countable hyperlinear $H$. The forward implication
is Theorem~\ref{thm:4.5}(a). In $L(\Z\wr G)$ the group $G$
acts on $L(\bigoplus_G\Z)=L^\infty(\mathbb T^G)$ by the coordinate shift.
For $g\ne1$ the fixed points satisfy $z_1=z_g$, a set of product Haar
measure zero on the torus. Thus this inclusion satisfies
Definition~\ref{thm:4.1} whenever $\Z\wr G$ is hyperlinear.
\end{rem}

\subsection{The sofic residual of a wreath product}\label{sec:4.3}
For a group $H$ let $[H,H]$ be the commutator subgroup, and put
$H^{\mathrm{ab}}=H/[H,H]$.

\Needspace{9\baselineskip}

\begin{prop}\label{thm:4.7}
Let $G$ and $H$ be countable groups.
\begin{enumerate}[label=\textup{(\alph*)}]
\item If $G$ is sofic, then $\res(H\wr G)=\bigoplus_G\res(H)$.
\item If $G$ is not sofic, put $R=\res(G)$. Let $J$ be the set of all
$f\in\bigoplus_G H$ such that for every coset $uR$ the product of the
values $f(v)$, $v\in uR$, is trivial in $H^{\mathrm{ab}}$. Then
$\res(H\wr G)=J\rtimes R$.
\end{enumerate}
\end{prop}

\begin{proof}
(a) For each $u\in G$, Proposition~\ref{thm:2.2}(b) gives
$\res(H_u)\le\res(H\wr G)$. The residual thus contains the direct
sum of these subgroups. The quotient by the direct sum is
$(H/\res(H))\wr G$, which is sofic by \cite[Theorem~1.3(i)]{12}.

(b) For $f\in\bigoplus_G H$ let $\bar f(uR)\in H^{\mathrm{ab}}$
be the product of the values of $f$ on $uR$. The map
$(f,g)\mapsto(\bar f,gR)$ is a homomorphism from $H\wr G$ onto
$H^{\mathrm{ab}}\wr(G/R)$, and its kernel is $J\rtimes R$.
The groups $H^{\mathrm{ab}}$ and $G/R$ are sofic, so their wreath
product is sofic~\cite[Theorem~1.3(i)]{12}. Hence $\res(H\wr G)\leq J\rtimes R$.

Conversely, $T=\res(H\wr G)$ is a normal subgroup of $H\wr G$, and
it contains $R=\res(G)$. Let $h,k\in H$, $u\in G$ and $1\ne r\in R$.
Then $T$ contains the commutators
\begin{equation}\label{eq:4.6}
 [h_u,r]=h_u\,(h^{-1})_{ru}\qquad\text{and}\qquad
 [\,h_u\,(h^{-1})_{ru},k_u\,]=[h,k]_u.
\end{equation}
The second identity gives $\bigoplus_G[H,H]\le T$. By the first,
$h_u$ and $h_v$ agree modulo $T$ whenever $uR=vR$, since normality
gives $v=ru$ for some $r\in R$. Thus modulo $T$ one may collect the
values of $f\in J$ at a single representative of each coset meeting
its support. Each resulting product is in $[H,H]$ by definition of
$J$. Hence $J\rtimes R\le T$.
\end{proof}

\section{Uncountably many classes}\label{sec:5}

Two features of $\res(G)$ distinguish the classes in Theorem~\ref{thm:A}.
One is the order of elements of its commutator subgroup. The other
is the number of iterations of $\res$ needed to reach the trivial group.

\subsection{Hyperlinear groups with a large sofic residual}\label{sec:5.1}
Although $\res(W)=C$ is abelian (Proposition~\ref{thm:3.2}), adjoining
one free generator makes the residual nonamenable.

\begin{lem}\label{thm:5.1}
The group $W*\Z$ is hyperlinear. Its sofic residual is a free product of
infinitely many conjugates of $C$. So the residual is sofic, and it contains
a nonabelian free group.
\end{lem}

\begin{proof}
By Theorem~\ref{thm:1.1} and Section~\ref{sec:2.2}, $L(W)$ and $L(\Z)$
are embeddable with separable preduals. Brown, Dykema and Jung
\cite[Corollary~4.5]{4} over $\mathbb{C}$ give embeddability of
$L(W)*L(\Z)=L(W*\Z)$, where the identification follows from reduced
words and the canonical traces. Thus $P=W*\Z$ is hyperlinear.

The subgroup $N=\res(P)$ contains the normal closure of $C=\res(W)$.
The quotient by that closure is $(W/C)*\Z$, sofic by
Proposition~\ref{thm:3.2} and Elek and Szab\'o \cite[Theorem~1]{8}.
Hence $N$ is exactly the normal closure. In particular
$N\cap W=C$ and $N\cap\Z=\{1\}$. The Kurosh subgroup theorem \cite[Theorem~6.3.1]{Rob}
expresses $N$ as a free product of a free group and one conjugate of
$C$ for each double coset in
\[
  N\backslash P/W\ \simeq\ (P/N)/(W/C)
     =\big((W/C)*\Z\big)/(W/C),
\]
where the right-hand side is a coset space. The auxiliary free group
is trivial, since the projection onto it kills all conjugates of the
torsion group $C$, which generate $N$. The powers of the generator of
$\Z$ represent distinct cosets, so there are infinitely many factors.
Taking nonidentity elements
$a,b,c,d$ from four distinct factors, we see by the reduced word theorem
that $ab$ and $cd$ freely generate a free group of rank two. Finally, the
group $C$ is abelian, so its finite free products are sofic. Their
increasing union is sofic by \cite[Theorem~1]{8}.
\end{proof}

Wreath products give finer control of the derived series and the
orders of commutators. We use (a) and (d) below for Theorem~\ref{thm:A}(1)
and (a)--(c) in Table~\ref{tbl:classes}.

\Needspace{10\baselineskip}

\begin{cor}\label{thm:5.2}
Put $W_1=W$ and $W_{n+1}=\Z\wr W_n$ for $n\geq1$. Let
$\operatorname{Alt}(5)$ be the alternating group on five letters, and let
$p$ be a prime number. The groups $W_n$, $\operatorname{Alt}(5)\wr W$
and $(\Z/p\Z)\wr W$ are hyperlinear, and their sofic residuals have the
following properties.
\begin{enumerate}[label=\textup{(\alph*)}]
\item $\res(\Z\wr W)=I\rtimes C$, where $I$ is the kernel of the homomorphism
$\Z[W]\to\Z[W/C]$ of group rings. This group is solvable, and its commutator
subgroup contains elements of infinite order.
\item $\res(W_n)$ is solvable of derived length $n$.
\item $\res(\operatorname{Alt}(5)\wr W)=
\big(\bigoplus_W\operatorname{Alt}(5)\big)\rtimes C$.
This group is amenable, but it is not solvable.
\item The residual $\res((\Z/p\Z)\wr W)$ is metabelian. Its commutator
subgroup is nontrivial and all its nonidentity elements have order $p$.
\end{enumerate}
\end{cor}

\begin{proof}
Both $W$ and $\Z$ belong to $\mathcal F$ by Proposition~\ref{thm:4.4},
hence so does each $W_n$ by Theorem~\ref{thm:4.5}(b).
Hyperlinearity follows from Theorem~\ref{thm:4.5}(a) and
Proposition~\ref{thm:4.3}. Apply Proposition~\ref{thm:4.7}(b) with
$\res(W)=C$ (Proposition~\ref{thm:3.2}).

(a) The additive group of $\Z[W]$ is $\bigoplus_W\Z$, and $J=I$.
The groups $I$ and $C$ are abelian, so $I\rtimes C$ is solvable.
Choose $c\in C$ with $c^2\ne1$. Then $1-c\in I$, and the commutator of
$1-c$ and $c$ is
\begin{equation}\label{eq:5.1}
  (1-c)-c(1-c)=1-2c+c^2.
\end{equation}
This has infinite order, since $1,c,c^2$ are distinct basis elements
of the free abelian group $\Z[W]$.

(b) Write $R_n=\res(W_n)$ and $R^{(j)}$ for the derived series starting at
$R^{(0)}=R$. We prove simultaneously that $R_n$ has derived length $n$
and that $R_n^{(n-1)}$ is infinite. This holds for $R_1=C$. Assuming it
for $R_n$, write $R_{n+1}=I_n\rtimes R_n$ as in (a), where
$I_n=\ker(\Z[W_n]\to\Z[W_n/R_n])$. The abelian kernel gives the upper
bound $n+1$ on derived length.

Choose $1\ne r_0\in R_n$ and put $x_0=1-r_0\in I_n$. Suppose that $j<n$
and $0\ne x_j\in I_n\cap R_{n+1}^{(j)}$. Put $F=\operatorname{supp}x_j$.
Since $R_n^{(j)}$ is infinite and $F$ is finite, choose
$r\in R_n^{(j)}\setminus FF^{-1}$. Then $rF\cap F=\varnothing$, so
$x_{j+1}=x_j-rx_j\ne0$. This is the commutator $[x_j,r]$, hence lies in
$I_n\cap R_{n+1}^{(j+1)}$. Since $I_n$ is
torsion-free, the resulting $x_n$ has infinite order.

(c) Perfectness of $\operatorname{Alt}(5)$ gives
$J=\bigoplus_W\operatorname{Alt}(5)$. The extension of this locally
finite group by $C$ is amenable and contains a nonsolvable subgroup
$\operatorname{Alt}(5)$.

(d) Here $J=\ker(\mathbb F_p[W]\to\mathbb F_p[W/C])$. Since $C$ is
abelian, the commutator subgroup of $J\rtimes C$ lies in the abelian
group $J$, proving metabelianity. Every
nonzero element of $J$ has order $p$, and \eqref{eq:5.1} remains
nonzero even for $p=2$, since $1,c,c^2$ are distinct.
\end{proof}

At the other extreme the residual can be the whole group.

\begin{prop}[A simple hyperlinear group]\label{thm:5.3}
Let $G$ be a countable hyperlinear group that is not sofic. Then $G$ is contained in
a countable simple hyperlinear group $\Gamma$. This group satisfies
$\res(\Gamma)=\Gamma$.
\end{prop}

\begin{proof}
Put $K=G\wr\Z$ and identify $G$ with the copy at $0$ in the
base of $K$. Since $G$ is nontrivial and $\Z$ is infinite, $K$ is
ICC by Section~\ref{sec:4.2}. It is hyperlinear by
Proposition~\ref{thm:4.4} and Theorem~\ref{thm:4.5}(a).
Let $U=\mathcal{U}(L(K))$ and let $\mathbb T$ be its scalar subgroup.
As $L(K)$ is a $\II$ factor, the theorem of de la Harpe~\cite[p.~335]{11}
gives simplicity of $U/\mathbb T$. The composite
\[
            G\ \longrightarrow\ K
              \xrightarrow{\lambda_K}U\ \longrightarrow\ U/\mathbb T
\]
is injective. For $g\ne1$, the unitary $\lambda_K(g)$ has trace zero,
so it cannot be scalar.

Starting with $\Gamma_0=G$, construct countable subgroups
$\Gamma_j\le U/\mathbb T$ as follows. For each $1\ne g\in\Gamma_j$
and $h\in\Gamma_j$, simplicity expresses $h$ as a finite product
of conjugates of $g^{\pm1}$. Adjoin all conjugating elements so chosen
to generate $\Gamma_{j+1}$. Their union $\Gamma=\bigcup_j\Gamma_j$
is countable, and each nonidentity element normally generates it.

For $s\in\Gamma$ choose a unitary $u_s\in U$ that represents $s$, and let
$\bar u_s$ be the corresponding unitary in the conjugate algebra. Then
$u_s\otimes\bar u_s$ does not depend on the choice of $u_s$, so
$s\mapsto u_s\otimes\bar u_s$ is a homomorphism. Its trace is $|\tau(u_s)|^2$.
For $s\ne1$ this is smaller than one, because $u_s$ is not a scalar.
In the $k$-fold tensor power of this representation the trace is
$|\tau(u_s)|^{2k}$, and for $s\ne1$ it tends to zero as $k\to\infty$.
The factor
$L(K)$ and its conjugate are embeddable, the latter by conjugating
matrix models. By Section~\ref{sec:2.2} the tracial ultraproduct of
these tensor powers is embeddable. The resulting representation has trace
$\delta_{s,1}$, so \eqref{eq:2.3} gives hyperlinearity of $\Gamma$.

Finally $\Gamma$ contains $G$ and thus cannot embed in a sofic group.
Simplicity forces every homomorphism to a sofic group to be trivial.
Hence $\res(\Gamma)=\Gamma$, which is nonabelian since abelian groups
are sofic.
\end{proof}

Henceforth $\Gamma$ denotes a simple group obtained in this way from
$G=W$ (Theorem~\ref{thm:1.1}).

\subsection{Classes that are defined by a property of the residual}\label{sec:5.2}
For a property $\mathcal P$ inherited by subgroups, such as being
abelian, solvable, amenable or sofic, let $\Hyp(\mathcal P)$ consist
of hyperlinear $G$ with $\res(G)$ satisfying $\mathcal P$.
For hyperlinear $G$, Proposition~\ref{thm:2.2}(a) identifies this
condition with the existence
of a normal subgroup $K$ with property $\mathcal P$ and sofic quotient
$G/K$. Since $\res(L)\leq\res(G)$ for $L\leq G$, the class is closed
under subgroups.

Weakening $\mathcal P$ gives the increasing chain in
Table~\ref{tbl:classes}. Each inclusion is strict. In particular
$\res(W*\Z)$ is sofic and contains a nonabelian free group by
Lemma~\ref{thm:5.1}, so it is nonamenable. Section~\ref{sec:11} places
all groups admitting a block model in the second class.

\begin{table}[htbp]
\centering\small
\renewcommand{\arraystretch}{1.16}
\begin{tabular}{@{}p{0.485\linewidth}p{0.47\linewidth}@{}}
\toprule
Sofic residual & Example separating successive classes\\
\midrule
trivial (the sofic groups) & \\
abelian & $W$ (Proposition~\ref{thm:3.2})\\
solvable of derived length at most $n$ ($n\geq2$) &
$W_n$, for example $W_2=\Z\wr W$ (Corollary~\ref{thm:5.2})\\
amenable & $\operatorname{Alt}(5)\wr W$ (Corollary~\ref{thm:5.2})\\
sofic & $W*\Z$ (Lemma~\ref{thm:5.1})\\
arbitrary (all hyperlinear groups) & the simple group $\Gamma$ (Proposition~\ref{thm:5.3})\\
\bottomrule
\end{tabular}
\caption{Hyperlinear groups classified by their sofic residual.}\label{tbl:classes}
\end{table}

A finite sofic residual is always abelian by Proposition~\ref{thm:2.2}(e).
To distinguish uncountably many classes we use the exponent of the
derived subgroup in Corollary~\ref{thm:5.2}(d).

\begin{proof}[Proof of Theorem~\ref{thm:A}(1)]
For every set $S$ of primes, $\Hyp_S$ contains all sofic groups
and also $W$, since $C=\res(W)$ is abelian. Hence
$\Sof\subsetneq\Hyp_S$ by Theorem~\ref{thm:1.1}.
The derived subgroup of $\res(\Z\wr W)$ has an element of infinite
order by Corollary~\ref{thm:5.2}(a), giving $\Hyp_S\subsetneq\Hyp$.

Inclusion $S\subseteq S'$ gives $\Hyp_S\subseteq\Hyp_{S'}$.
Conversely, for each $p\in S\setminus S'$ the group
$(\Z/p\Z)\wr W$ belongs to $\Hyp_S\setminus\Hyp_{S'}$ by
Corollary~\ref{thm:5.2}(d).

Closure under subgroups and finite direct products follows from
Proposition~\ref{thm:2.2}(b), since the order of a tuple of torsion
elements in a finite product is the least common multiple of their orders.
\end{proof}

For a chain indexed by $\mathbb R$, fix a bijection $p\mapsto t_p$
from the primes onto the rationals. With $S_t=\{p:t_p<t\}$ one has
$\Hyp_{S_s}\subsetneq\Hyp_{S_t}$ for $s<t$.

Let $\mathcal M$ denote the class of hyperlinear groups with metabelian
residual, the third row of Table~\ref{tbl:classes} for $n=2$. Even after
intersecting with $\mathcal M$ we have, for $s<t$,
\[
 \Hyp_\varnothing
 \subsetneq \Hyp_{S_s}\cap\mathcal M
 \subsetneq \Hyp_{S_t}\cap\mathcal M
 \subsetneq \mathcal M .
\]
Indeed, $(\Z/p\Z)\wr W$ has metabelian residual by
Corollary~\ref{thm:5.2}(d). Taking $t_p<s$ and $s<t_p<t$ gives
witnesses for the first two strict inclusions, respectively.
For the last one use $\Z\wr W$, whose residual is metabelian but has
a commutator of infinite order by Corollary~\ref{thm:5.2}(a).

\subsection{The residual of the residual}\label{sec:5.3}
By Proposition~\ref{thm:2.2}(a), $\res(G)$ is sofic precisely when
$\res^2(G)=\{1\}$, the fifth row of Table~\ref{tbl:classes}. More generally
we consider the first ordinal $\alpha$ with $\res^\alpha(G)=\{1\}$ in
\eqref{eq:1.2}. Such an ordinal need not exist. The simple group of
Proposition~\ref{thm:5.3} satisfies $\res^\alpha(\Gamma)=\Gamma$ for all
$\alpha$.

The series is decreasing and functorial. Indeed, composition with
homomorphisms to sofic groups gives functoriality at the first step,
and transfinite induction gives it for every $\alpha$. Thus
$\res^\alpha(G)$ is characteristic and $\res^\alpha(L)\leq\res^\alpha(G)$
for $L\leq G$. For finite and countable direct sums,
$\res^\alpha(\bigoplus_nG_n)=\bigoplus_n\res^\alpha(G_n)$ by
Proposition~\ref{thm:2.2}(b) at successor stages and coordinatewise
intersection at limits.

To increase the number of iterations by one we shall form $H\wr G$
with $H$ perfect. As long as $\res^\alpha(G)$ is nontrivial,
the commutator identity \eqref{eq:4.6} forces the entire base
$\bigoplus_G H$ to lie in $\res^\alpha(H\wr G)$. At the first
$\alpha$ with $\res^\alpha(G)=\{1\}$, the distinction between a
successor and a limit matters. At a successor we apply $\res$ to
the preceding group. At a limit we intersect groups that all contain
the base.

\begin{lem}\label{thm:5.4}
Let $G\ne\{1\}$ and $H$ be countable groups, and let $H$ be perfect.
\begin{enumerate}[label=\textup{(\alph*)}]
\item If $\res^\alpha(G)\ne\{1\}$, then
$\res^\alpha(H\wr G)=\big(\bigoplus_G H\big)\rtimes\res^\alpha(G)$.
\item Let $\alpha$ be the first ordinal with $\res^\alpha(G)=\{1\}$.
Then $\res^\alpha(H\wr G)=\bigoplus_G\res(H)$ if $\alpha$ is a successor,
and $\res^\alpha(H\wr G)=\bigoplus_G H$ if $\alpha$ is a limit ordinal.
\end{enumerate}
\end{lem}

\begin{proof}
(a) Put $T=\res^\alpha(H\wr G)$. Apply functoriality to the projection
$H\wr G\to G$ and to the inclusion $G\to H\wr G$. We obtain
\[
 \res^\alpha(G)\ \leq\ T\ \leq\
 \Big(\bigoplus_G H\Big)\rtimes\res^\alpha(G).
\]
Choose $1\ne r\in\res^\alpha(G)$. Since $T$ is normal in $H\wr G$,
it contains $[h_u,r]$ and hence $[[h_u,r],k_u]=[h,k]_u$ for every
$u\in G$ and $h,k\in H$ by \eqref{eq:4.6}. Thus $T$ contains
$\bigoplus_G[H,H]=\bigoplus_G H$.

(b) Let $\alpha=\beta+1$. By (a) we have
$\res^\beta(H\wr G)=\big(\bigoplus_G H\big)\rtimes L$ with $L=\res^\beta(G)$.
This $L$ is sofic because $\res(L)=\{1\}$. Choose one representative
$v$ of each orbit $Lv$ of $L$ on $G$, and write $V$ for the set of
representatives. Each $u\in G$ has a unique expression $\ell v$ with
$\ell\in L$, $v\in V$. Left multiplication by $L$ changes only $\ell$.
Grouping the coordinates $\ell v$ for fixed $\ell$ therefore identifies
$\big(\bigoplus_G H\big)\rtimes L$ with $H'\wr L$, where
$H'=\bigoplus_{v\in V}H$. By Propositions~\ref{thm:4.7}(a)
and~\ref{thm:2.2}(b), its sofic residual is
$\bigoplus_L\res(H')=\bigoplus_G\res(H)$.

If $\alpha$ is a limit ordinal, all the groups in (a) for smaller
ordinals contain the same base. Their intersection is precisely this
base, since the intersection of their images in $G$ is trivial.
\end{proof}

For $G\ne\{1\}$, suppose that $\beta$ is the first ordinal with
$\res^\beta(G)=\{1\}$.
Then $H\wr G$ requires exactly one more iteration if and only if
$\res^\beta(H\wr G)$ is nontrivial and sofic. Lemma~\ref{thm:5.4}(b) tells
us how to choose the perfect group $H$. At a successor $\beta$ we
need $\res(H)$ to be nontrivial and sofic, so we take $W$, whose
residual is $C$. At a limit $\beta$ we need $H$ itself to be
nontrivial and sofic, so we take $W/C$. It is perfect as a quotient
of $W$ and residually finite by Proposition~\ref{thm:3.2}. The image
of $I_8+E_{12}$ in $W/C$ is nontrivial.

Already at the third step one can see the difference between the two
iterations in this section. In Corollary~\ref{thm:5.2}(b) we took
$W_1=W$ and $W_{n+1}=\Z\wr W_n$. Every $\res(W_n)$ is solvable,
hence sofic. In particular
\[
 W_3=\Z\wr(\Z\wr W),\qquad
 \res(W_3)\ \text{has derived length three},\qquad
 \res^2(W_3)=\{1\}.
\]
Now start with $G_1=\Z$ and put $G_{n+1}=W\wr G_n$ for finite $n$.
Since $W$ is perfect by Lemma~\ref{thm:3.3}, Lemma~\ref{thm:5.4}(b)
gives $\res(G_2)=\bigoplus_{\Z} C$, which is nontrivial and abelian.
Thus $G_2$ first reaches the trivial group at the second step.
Applying the lemma again gives
\[
 G_3=W\wr(W\wr\Z),\qquad
 \res^2(G_3)=\bigoplus_{G_2} C\ne\{1\},\qquad
 \res^3(G_3)=\{1\}.
\]

\begin{proof}[Proof of Theorem~\ref{thm:A}(2)]
By Proposition~\ref{thm:2.2}(a) we have $\Hyp^{(1)}=\Sof$. If $\alpha<\beta$, then
$\Hyp^{(\alpha)}\subseteq\Hyp^{(\beta)}$, because the groups $\res^\alpha(G)$
decrease. Functoriality
and the direct sum formula give closure under subgroups and finite
direct products.

For each positive countable ordinal $\alpha$ we construct
$G_\alpha\in\mathcal F$ whose series first reaches $\{1\}$ at $\alpha$.
Then $G_\beta\in\Hyp^{(\beta)}\setminus\Hyp^{(\alpha)}$ for $\alpha<\beta$.
Also $G_{\beta+1}\in\Hyp\setminus\Hyp^{(\beta)}$, so every countable
stage is properly contained in $\Hyp$.
Start with $G_1=\Z$, a nontrivial sofic group in $\mathcal F$ by
Proposition~\ref{thm:4.4}, and proceed by transfinite induction.
\begin{enumerate}[label=\textup{(\roman*)}]
\item Let $\alpha=\beta+1$, where $\beta$ is a successor. Put
$G_\alpha=W\wr G_\beta$. By Lemmas~\ref{thm:3.3} and~\ref{thm:5.4}(b)
we obtain $\res^\beta(G_\alpha)=\bigoplus_{G_\beta}C$.
This group is nontrivial and abelian, whence $\res^\alpha(G_\alpha)=\{1\}$.
\item Let $\alpha=\beta+1$, where $\beta$ is a limit ordinal. Put
$G_\alpha=(W/C)\wr G_\beta$. Since $W/C$ is perfect,
Lemma~\ref{thm:5.4}(b) gives
$\res^\beta(G_\alpha)=\bigoplus_{G_\beta}(W/C)$. This group is
nontrivial and sofic by Proposition~\ref{thm:2.2}(b).
Again $\res^\alpha(G_\alpha)=\{1\}$.
\item Let $\alpha$ be a limit ordinal. Choose ordinals
$1\leq\alpha_1<\alpha_2<\cdots$ with supremum $\alpha$, and put
$G_\alpha=\bigoplus_nG_{\alpha_n}$. If $\beta<\alpha$, then
$\res^\beta(G_\alpha)=\bigoplus_n\res^\beta(G_{\alpha_n})$ is not trivial,
because $\beta<\alpha_n$ for some $n$. An element of $\res^\alpha(G_\alpha)$
has all its components in the groups $\res^{\alpha_n}(G_{\alpha_n})=\{1\}$.
Thus $\res^\alpha(G_\alpha)=\{1\}$.
\end{enumerate}
In (i) and (ii) we have $G_\alpha\in\mathcal F$ by Proposition~\ref{thm:4.4} and
Theorem~\ref{thm:4.5}(b). In (iii) the group $G_\alpha$ is a direct sum of groups in
$\mathcal F$, so it belongs to $\mathcal F$ (Section~\ref{sec:4.1}). By Proposition~\ref{thm:4.3}
all these groups are hyperlinear.
\end{proof}

For instance $\bigoplus_{n\ge1}G_n$ first reaches $\{1\}$ at the first
infinite ordinal. On any countable
group the series stabilizes at a countable ordinal, since each strict
successor step removes a distinct element and equality persists.
Thus all uncountable ordinals give the same additional class, the union
of the countable stages, still excluding $\Gamma$. One may also combine
the two parts of Theorem~\ref{thm:A} by imposing conditions on
$\res^\alpha(G)$.

\begin{cor}[The two families of classes]\label{thm:5.5}
We have $\Hyp_\varnothing\subsetneq\Hyp^{(2)}$. The group $\Z\wr W$
belongs to $\Hyp^{(2)}$, but to none of the classes $\Hyp_S$.
\end{cor}

\begin{proof}
If $G\in\Hyp_\varnothing$, then $\res(G)$ is abelian and hence sofic.
So $\res^2(G)=\{1\}$, and $G\in\Hyp^{(2)}$. By Corollary~\ref{thm:5.2}(a),
$R=\res(\Z\wr W)$ is solvable and hence sofic. It follows that
$\Z\wr W\in\Hyp^{(2)}$. By \eqref{eq:5.1}, $[R,R]$ contains an element of infinite
order, so $\Z\wr W\notin\Hyp_S$ for every set $S$ of prime numbers.
For $S=\varnothing$ this shows that the inclusion is strict.
\end{proof}

\section{Uncountably many \texorpdfstring{$\II$}{II-1} factors}\label{sec:6}

Fix a countable group $H$. We shall vary the way in which the
centers of two copies of $W$ are identified. The resulting group
$Q_\gamma$ depends on an automorphism $\gamma$ of $C=Z(W)$.
We study the groups and factors
\[
  H_\gamma=(H\times Q_\gamma)\wr\Z,\qquad M_\gamma=L(H_\gamma).
\]
When $H$ is hyperlinear, Lemma~\ref{thm:6.1} determines the residual
and the quotient of $H_\gamma$. Neither isomorphism type depends on
$\gamma$. Proposition~\ref{thm:6.2} shows that at most
countably many parameters give the same factor. The proof uses
property \textup{(T)} of $W\times W$ and follows Ozawa
\cite[proof of Theorem~2]{16}. For a related argument with projective
representations see Nicoara, Popa and Sasyk
\cite[preprint, proof of Theorem~1.2]{15}.

For McDuffness we use the shift, a diffuse central algebra at a
single site and two noncommuting unitaries at that site. These are
available for every countable $H$.

\subsection{Two copies of \texorpdfstring{$W$}{W} with a common residual}\label{sec:6.1}
For $\gamma\in\Aut(C)$ put
\begin{equation}\label{eq:6.1}
 D_\gamma=\{(c,\gamma(c)):c\in C\},\qquad Q_\gamma=(W\times W)/D_\gamma .
\end{equation}
The central subgroup $D_\gamma$ meets each coordinate copy of $W$
trivially. Thus $Q_\gamma$ is generated by two commuting copies of
$W$. In the quotient $(c,1)$ and $(1,\gamma(c)^{-1})$ have the same
image for $c\in C$, so the images of their centers coincide. Denote
this common subgroup by $C_\gamma\simeq C$.

The group $C\simeq\Z[1/2]/\Z$ has $2^{\aleph_0}$ automorphisms. Write
$C$ additively. For every sequence $\varepsilon=(\varepsilon_1,\varepsilon_2,\ldots)$
of zeros and ones put
\[
  \gamma_\varepsilon(c)=c+\sum_{k\geq1}\varepsilon_k(2^k c)\qquad(c\in C).
\]
The sum is finite for each $c$. On the cyclic subgroup of order $2^m$
this map is multiplication by the odd integer
$1+\sum_{k=1}^{m-1}2^k\varepsilon_k$. Hence it is an automorphism there.
The subgroups increase to $C$, so $\gamma_\varepsilon$ is an automorphism
of $C$. If two sequences first differ at $k$, the images of
$2^{-k-1}+\Z$ differ by $1/2+\Z$. This proves the lower bound. A countable
group has at most $2^{\aleph_0}$ automorphisms.

Write $K_\gamma=H\times Q_\gamma$ for the group at a single site in
$H_\gamma=K_\gamma\wr\Z$. Since $K_\gamma$ contains $W$ and $\Z$ is
infinite, $H_\gamma$ is ICC by Section~\ref{sec:4.2}. Thus $M_\gamma$
is a $\II$ factor with separable predual for every countable $H$.

\Needspace{8\baselineskip}

\begin{lem}[The residual and the quotient]\label{thm:6.1}
Fix a countable hyperlinear group $H$. For $\gamma\in\Aut(C)$ let
$Q_\gamma$ be the quotient in \eqref{eq:6.1}, $C_\gamma$ the common
image of the two centers, and $H_\gamma=(H\times Q_\gamma)\wr\Z$.
\begin{enumerate}[label=\textup{(\alph*)}]
\item The group $Q_\gamma$ is hyperlinear. Its sofic residual is
$C_\gamma$, and $Q_\gamma/C_\gamma\simeq(W/C)\times(W/C)$.
\item The group $H_\gamma$ is ICC, hyperlinear and nonsofic.
\item Up to isomorphism the residual of $H_\gamma$ and the quotient by it
are independent of $\gamma$. More precisely,
\[
\begin{aligned}
 \res(H_\gamma)&\simeq\bigoplus_{\Z}\big(\res(H)\times C\big),\\
 H_\gamma/\res(H_\gamma)&\simeq
 \big((H/\res(H))\times(W/C)\times(W/C)\big)\wr\Z .
\end{aligned}
\]
\item For every set $S$ of primes, $H_\gamma\in\Hyp_S$ if and only if
$H\in\Hyp_S$. For every countable ordinal $\alpha\geq2$,
$H_\gamma\in\Hyp^{(\alpha)}$ if and only if $H\in\Hyp^{(\alpha)}$.
\end{enumerate}
\end{lem}

\begin{proof}
(a) Hyperlinearity of $Q_\gamma$ follows already from Thom's observation
on central quotients \cite[Remark~3.5]{22}. We include a direct proof
using the local finiteness of $D_\gamma$. The group $P=W\times W$ is hyperlinear. The subgroup $D_\gamma\simeq C$
is the increasing union of its finite central subgroups
$D_{\gamma,n}=\{d\in D_\gamma:d^{2^n}=1\}$, of order $2^n$. Put
\[
       p_n=2^{-n}\sum_{d\in D_{\gamma,n}}\lambda_P(d).
\]
Averaging over the subgroup gives $p_n^2=p_n=p_n^*$, and
centrality of the subgroup makes $p_n$ central. The regular trace gives
\[
   \tau(\lambda_P(g)p_n)=2^{-n}\one_{D_{\gamma,n}}(g).
\]
In particular $\tau(p_n)=2^{-n}$. With the normalized trace on
$L(P)p_n$, the representation $g\mapsto\lambda_P(g)p_n$ therefore
has character $\one_{D_{\gamma,n}}$. Taking the tracial ultraproduct
of these corners yields the character $\one_{D_\gamma}$.

One can obtain the same character inside an ultraproduct of tensor
powers, without passing to corners. Since $p_n$ is central,
\[
       v_n(g)=\lambda_P(g)p_n+(1-p_n)
\]
is a unitary representation in $L(P)$. On $D_{\gamma,n}$ it equals
$1$, since left multiplication permutes the terms of the average.
Off $D_{\gamma,n}$ its trace is $1-2^{-n}$. This tends to one, so
we increase the tensor exponent with $n$. As in
Proposition~\ref{thm:5.3}, put
\[
       k_n=n2^n,\qquad
       V_n(g)=\big(v_n(g)\otimes\overline{v_n(g)}\big)^{\otimes k_n}.
\]
For $g\notin D_\gamma$ the trace is $(1-2^{-n})^{2k_n}\le e^{-2n}$
by $1-t\le e^{-t}$.
For $g\in D_\gamma$ we have $V_n(g)=1$ eventually.

In either construction the ultraproduct representation is trivial
on $D_\gamma$ and has trace zero off $D_\gamma$. The algebras used
are embeddable by Section~\ref{sec:2.2}, since $L(P)$ is embeddable
and complex conjugation preserves matrix models. Thus the induced
representation of $Q_\gamma$ satisfies \eqref{eq:2.2}, and
\eqref{eq:2.3} gives hyperlinearity of $Q_\gamma$.

By Proposition~\ref{thm:2.2}(b) the residual of $Q_\gamma$ contains the residuals
of both copies of $W$, hence contains $C_\gamma$. The inverse image of
$C_\gamma$ in $P$ is generated by $D_\gamma$ and $C\times\{1\}$, so it
is $C\times C$. It follows that $Q_\gamma/C_\gamma\simeq(W/C)\times(W/C)$.
This quotient is residually finite by Proposition~\ref{thm:3.2} and hence sofic,
which proves $\res(Q_\gamma)=C_\gamma$.

(b) Since $\Z$ is sofic and $H\times Q_\gamma$ is hyperlinear, $H_\gamma$
is hyperlinear by Proposition~\ref{thm:4.4} and
Theorem~\ref{thm:4.5}(a) (see also \cite[Theorem~1.3(ii)]{12}).
We have already proved that it is ICC.
It contains $W$, so it is nonsofic.

(c) By (a) and Proposition~\ref{thm:2.2}(b), $\res(K_\gamma)=\res(H)\times C_\gamma$.
Proposition~\ref{thm:4.7}(a) gives
\begin{equation}\label{eq:6.2}
    \res(H_\gamma)=\bigoplus_{\Z}\big(\res(H)\times C_\gamma\big).
\end{equation}
Since $C_\gamma\simeq C$, this proves the first formula. Taking the quotient
by $\res(H)\times C_\gamma$ in each coordinate of the base gives a
surjective homomorphism onto
$\big((H/\res(H))\times(Q_\gamma/C_\gamma)\big)\wr\Z$ with kernel \eqref{eq:6.2}.
Part (a) gives the second formula.

(d) Since $C_\gamma$ is abelian, the commutator subgroup in \eqref{eq:6.2} is
a direct sum of copies of $[\res(H),\res(H)]$. Every element has finite
support. This proves the claim about $\Hyp_S$. Since $C_\gamma$ is sofic,
$\res^2(H_\gamma)=\bigoplus_{\Z}\res^2(H)$. By transfinite induction,
\[
   \res^\alpha(H_\gamma)=\bigoplus_{\Z}\res^\alpha(H)
             \qquad(\alpha\geq2).
\]
At a successor step use the residual formula for direct sums, and at a
limit step take intersections coordinate by coordinate. This proves the
claim about $\Hyp^{(\alpha)}$.
\end{proof}

\subsection{Property (T) and comparison of the factors}\label{sec:6.2}
Lemma~\ref{thm:6.1} shows that the isomorphism types of the residual
and the quotient do not detect $\gamma$. What varies is the
identification of the two copies of $C$. In $Q_\gamma$ we have
$(c,1)D_\gamma=(1,\gamma(c)^{-1})D_\gamma$. The graph $D_\gamma$
of $\gamma$ is the kernel of the quotient map from the fixed group
$P=W\times W$. This allows us to compare the kernels using property
\textup{(T)} in the following form \cite[Section~1.1]{3}.
There exist a finite set $E\subseteq P$ and a number $\delta>0$ such that
for every unitary representation $\rho$ of $P$ and every unit vector $\xi$,
\[
 \|\rho(g)\xi-\xi\|\leq\delta\quad(g\in E)
 \quad\Longrightarrow\quad
 \|\rho(g)\xi-\xi\|\leq1\quad(g\in P).
\]
De Cornulier proved that $W$ has property (T) \cite[Proposition 2.7]{7}.
Hence $P=W\times W$ has property (T) by
\cite[Proposition~1.7.8]{3}. To obtain the stated uniform
bound, let $(E,\kappa)$ be a Kazhdan pair and write $\xi$ as the sum of
its invariant component and an orthogonal component $\eta$. The
representation on the orthogonal complement has no nonzero invariant
vector, so $\kappa\|\eta\|\le\max_{g\in E}\|\rho(g)\xi-\xi\|$.
Take $\delta=\kappa/2$. Then $\|\rho(g)\xi-\xi\|\le2\|\eta\|\le1$
for every $g\in P$.

\begin{prop}[Countability of the parameters]\label{thm:6.2}
Fix a countable group $H$ and put
$M_\gamma=L((H\times Q_\gamma)\wr\Z)$ for $\gamma\in\Aut(C)$.
If $M$ is a $\II$ factor with separable predual, then at most
countably many $\gamma$ admit a normal unital $*$-embedding
$M_\gamma\hookrightarrow M$. In particular, each isomorphism class
among the $M_\gamma$ occurs for at most countably many $\gamma$.
\end{prop}

\begin{proof}
Suppose that for every $\gamma$ in an uncountable set
$\mathcal A\subseteq\Aut(C)$ we have such an embedding
$\iota_\gamma:M_\gamma\to M$. Write $\tau$
for the normalized trace on $M$. Its pullback by $\iota_\gamma$
is the normalized trace of $M_\gamma$ by uniqueness. Consider the
representations of the same group $P=W\times W$ given by
\[
 \pi_\gamma:P\longrightarrow Q_\gamma\lhook\joinrel\longrightarrow H_\gamma
      \xrightarrow{\lambda_{H_\gamma}}\mathcal{U}(M_\gamma)
      \xrightarrow{\iota_\gamma}\mathcal{U}(M).
\]
We embed $Q_\gamma$ at coordinate $0\in\Z$ of the base of $H_\gamma$.
Thus $\pi_\gamma(g)=1$ on $D_\gamma$, and $\tau(\pi_\gamma(g))=0$
off $D_\gamma$.

Let $E,\delta$ be as above. The space $\mathcal{U}(M)^E$ is separable for the
maximum of the $2$-norm distances. We can therefore find distinct
$\gamma,\gamma'\in\mathcal A$ such that
$\norm{\pi_\gamma(g)-\pi_{\gamma'}(g)}\leq\delta$ for $g\in E$.
On $L^2(M,\tau)$ define
$\rho(g)\xi=\pi_\gamma(g)\xi\pi_{\gamma'}(g)^*$.
This is a unitary representation, and for its unit vector $1$,
\[
  \norm{\rho(g)1-1}
  =\norm{\pi_\gamma(g)\pi_{\gamma'}(g)^*-1}
  =\norm{\pi_\gamma(g)-\pi_{\gamma'}(g)}.
\]
Property (T) bounds the last expression by $1$ for all $g\in P$.

If $g\in D_\gamma\setminus D_{\gamma'}$, the zero trace of
$\pi_{\gamma'}(g)$ gives $\norm{1-\pi_{\gamma'}(g)}^2=2$, a contradiction.
Thus $D_\gamma\subseteq D_{\gamma'}$. As these are graphs of maps with
the same domain, $\gamma=\gamma'$, contrary to our choice. Taking
$M$ to be any one of the $M_\gamma$ proves the final assertion.
\end{proof}

The parameter need not determine the isomorphism class injectively.
Interchanging the two factors of $W\times W$ carries $D_\gamma$ onto
$D_{\gamma^{-1}}$. Thus $Q_\gamma\simeq Q_{\gamma^{-1}}$ and
$M_\gamma\simeq M_{\gamma^{-1}}$. The countability assertion of
Proposition~\ref{thm:6.2} suffices for our purpose.

\begin{proof}[Proof of Theorem~\ref{thm:B}]
Choose $H\in\mathcal Y\setminus\mathcal X$. The class $\Hyp^{(1)}=\Sof$
is contained in all the others, so $\mathcal Y\ne\Sof$. Lemma~\ref{thm:6.1}(d)
gives $H_\gamma\in\mathcal Y$ for every $\gamma$. If $\mathcal X=\Sof$,
then $H_\gamma\notin\mathcal X$ by Lemma~\ref{thm:6.1}(b). Otherwise the same
conclusion follows from Lemma~\ref{thm:6.1}(d).

\smallskip\noindent\emph{McDuffness.}
Fix $\gamma$ and put $A=L(K_\gamma)$, where $K_\gamma=H\times Q_\gamma$.
Write $a_j$ for the copy of $a\in A$ at $j\in\Z$. We have
\[
  B=L\Big(\bigoplus_{\Z}K_\gamma\Big)
      =\overline{\bigotimes}_{j\in\Z}(A,\tau),\qquad
  M_\gamma=B\rtimes\Z,\qquad sa_js^*=a_{j+1},
\]
where $s$ implements the shift. Indeed the coordinate groups commute,
their traces multiply, and terms with nonzero shift have trace zero.

The central algebra $L(C_\gamma)\subseteq A$ is diffuse, since Haar
measure on the infinite compact dual of $C_\gamma$ is atomless.
Choose a self-adjoint $X$ there with uniform law on $[0,1]$.
Its copies $X_i$ are independent. We use the minimum construction of
Jiang and Wu \cite[Lemma~3.4 and Proposition~4.1]{JW}. For
$I_n=\{n,\ldots,2n-1\}$ let $p_{n,j}$ be the projection of the event
that $X_j$ is the unique minimum of $(X_i)_{i\in I_n}$. Put
\[
                  \Psi_n(a)=\sum_{j\in I_n}p_{n,j}\,a_{j+3n}.
\]
Ties have probability zero, so the projections sum to $1$.
The selected sites are disjoint from the sites of the variables. By Lemma~\ref{tensor:choice},
$\Psi_n:A\to B$ is a trace-preserving $*$-embedding. Reindexing the shifted sum gives
\[
 s\Psi_n(a)s^*=\sum_{j\in I_n+1}(s p_{n,j-1}s^*)\,a_{j+3n}.
\]
Apply Lemma~\ref{tensor:choice} on $J_n=I_n\cup(I_n+1)$, extending
each partition by zero outside its own interval. The tensor sites
$J_n+3n$ are disjoint from $J_n$, so the copies of $A$ in both sums
are independent of both partitions. The two minimizing indices
differ exactly when the least of
$X_n,\ldots,X_{2n}$ occurs at an endpoint. By symmetry this event
has probability $2/(n+1)$. Thus
\eqref{tensor:diff} gives
\[
 \norm{[s,\Psi_n(a)]}^2
       =\frac4{n+1}\bigl(\norm{a}^2-|\tau(a)|^2\bigr).
\]
Each fixed finite tensor commutes with $\Psi_n(A)$ for large $n$.
Telescoping gives the bound $|k|\norm{[s,\Psi_n(a)]}$ for the
commutator norm with $s^k$. Finite Fourier sums with local tensor
coefficients are dense in $2$-norm, and
$\norm{[T,\Psi_n(a)]}\le2\|a\|\norm{T}$. Hence $(\Psi_n(a))_n$ is
central in $M_\gamma$.

Take the group unitaries $v,w$ of two noncommuting elements of
$W\le K_\gamma$. The products $vw$ and $wv$ are orthogonal, so
$\norm{[\Psi_n(v),\Psi_n(w)]}=\sqrt2$ for every $n$. McDuff's
criterion \cite{McDuff70} applies since $M_\gamma$ is a $\II$ factor
with separable predual. We obtain $M_\gamma\simeq M_\gamma\ofactor\RR$.

\Needspace{7\baselineskip}
\smallskip\noindent\emph{Choice of the family.}
By Proposition~\ref{thm:6.2} each isomorphism class of $M_\gamma$
occurs for at most countably many of the $2^{\aleph_0}$ parameters.
Choose one $\gamma$ from each class. This gives $2^{\aleph_0}$ ICC
groups $H_\gamma$ by Lemma~\ref{thm:6.1}(b). Their group factors
are pairwise nonisomorphic and McDuff, proving (1).
The formulas for the residual and the quotient in
Lemma~\ref{thm:6.1}(c) are independent of $\gamma$, proving (2).
\end{proof}

\smallskip\noindent\emph{A consequence of McDuffness.}
No two of the factors in Theorem~\ref{thm:B} are stably isomorphic.
Recall that two factors are stably isomorphic if one is isomorphic
to an amplification of the other. Every McDuff factor $M$ has full
fundamental group. Indeed, for $t>0$ take an integer $k\ge t$ and a projection
$p\in M_k(\RR)$ of trace $t$ for $\Tr_k\otimes\tau_{\RR}$, where
$\Tr_k$ is unnormalized. We can compute the amplification of
$M\ofactor\RR$ using $1\otimes p$, since projections of equal
trace in a finite factor are unitarily equivalent. With normalized
corner traces this gives
\[
 M^t\simeq (M\ofactor\RR)^t
     \simeq M\ofactor\RR^t \simeq M\ofactor\RR \simeq M ,
\]
where $\RR^t\simeq\RR$ by \cite[Remark~11.2.3]{AP}.
Thus stable isomorphism and isomorphism coincide for these factors.

Taking $H=\{1\}$ in the construction and using Proposition~\ref{thm:6.2} already
gives McDuff's cardinality theorem \cite{14}. This argument uses property
(T) of $W$ and its central subgroup $C$ with $2^{\aleph_0}$ automorphisms.
We use the theorem of Burton and Juschenko to identify $\res(W)=C$ and
to locate $H_\gamma$ in the classes of Theorem~\ref{thm:A}. By Proposition~\ref{thm:6.2} no $\II$ factor with separable
predual contains all these factors as unital von Neumann subalgebras,
as in \cite{16}.

\subsection{Different groups with the same factor}\label{sec:6.3}
\begin{rem}\label{thm:6.3}
For an infinite set $S$ of primes put $V_S=\bigoplus_{p\in S}\Z/p\Z$.
Write $R=\res(V_S\wr W)$. The group $V_S\wr W$ is ICC and hyperlinear by
Section~\ref{sec:4.2} and Theorem~\ref{thm:4.5}(a). By Proposition~\ref{thm:4.7}(b),
$[R,R]\leq\bigoplus_W V_S$ since $C$ is abelian. Each element uses only
finitely many primes in $S$. Conversely, for $p\in S$ the subgroup
$(\Z/p\Z)\wr W$ gives an element of order $p$ in $[R,R]$ by
Corollary~\ref{thm:5.2}(d) and monotonicity of the residual. Hence
$V_S\wr W\in\Hyp_T$ exactly when $S\subseteq T$.

Since $V_S$ is infinite countable abelian, its dual with Haar measure
is a nonatomic standard probability space. Thus $L(V_S)\simeq L(\Z)$
as tracial algebras by \cite[Theorem~3.2.4]{AP}. Tensoring this isomorphism over $W$ intertwines the
shifts. Taking crossed products gives $L(V_S\wr W)\simeq L(\Z\wr W)$
for every infinite $S$.
\end{rem}

The two parameters $S$ and $\gamma$ can be varied independently.

\begin{cor}\label{thm:6.4}
There are $2^{\aleph_0}$ pairwise nonisomorphic McDuff $\II$ factors
$M$ with the following property. For each such $M$ and each infinite
set $S$ of primes there is a countable hyperlinear ICC group $G_S$ with
\[
       L(G_S)\simeq M,\qquad
       G_S\in\Hyp_T\ \Longleftrightarrow\ S\subseteq T
                  \quad\text{for every set of primes }T .
\]
Thus for each fixed $M$ the groups $G_S$ are pairwise nonisomorphic
and there are $2^{\aleph_0}$ of them.
\end{cor}

\begin{proof}
For an infinite set $S$ of primes and $\gamma\in\Aut(C)$ put
\[
 G_{S,\gamma}=\big((V_S\wr W)\times Q_\gamma\big)\wr\Z .
\]
This is the group $H_\gamma$ of Lemma~\ref{thm:6.1} for $H=V_S\wr W$.
By Lemma~\ref{thm:6.1}(d) and Remark~\ref{thm:6.3} it belongs to $\Hyp_T$ exactly when
$S\subseteq T$. For distinct $S,S'$ we may interchange the two sets so that $S'\not\subseteq S$. Then $\Hyp_S$ contains
$G_{S,\gamma}$ and excludes $G_{S',\gamma}$.

Fix $\gamma$. The algebra $L(G_{S,\gamma})$ is the crossed product by the
shift of the infinite tensor product over $\Z$ of copies of
$L(V_S\wr W)\ofactor L(Q_\gamma)$. By Remark~\ref{thm:6.3} the first tensor factor
is independent of $S$ up to trace-preserving isomorphism. Tensoring
the isomorphism over $\Z$ and taking crossed products proves the same
for $L(G_{S,\gamma})$. There are $2^{\aleph_0}$ infinite sets of primes.

Now fix one $S$. Proposition~\ref{thm:6.2} gives $2^{\aleph_0}$ choices of $\gamma$
with pairwise nonisomorphic factors. The proof of Theorem~\ref{thm:B}
shows that each is McDuff. For each of these factors keep
its parameter $\gamma$ fixed and take $G_S=G_{S,\gamma}$.
\end{proof}

\section{The action on the block scalars}\label{blk:abstract}

The obstruction to a block model of a free product comes from the
relative commutant of the block scalars. We isolate it in
Lemma~\ref{blk:obstruction} and Theorem~\ref{blk:free}.
Proposition~\ref{blk:dictionary} will supply the hypotheses
\eqref{blk:comm} and \eqref{blk:hyp} needed in the proof
of Theorem~\ref{thm:C}.

\subsection{The hypotheses}\label{sec:7.1}
Let $G$ be a countable group. Let $(M,\tau)$ be a finite von Neumann
algebra with a faithful normal tracial state and $A\subseteq M$ a
unital abelian von Neumann algebra.
Fix a normal $*$-isomorphism
\begin{equation}\label{blk:comm}
             D=A'\cap M=M_r(A),\qquad a\in A\ \longleftrightarrow\ aI_r .
\end{equation}
Suppose $\ph:G\to\mathcal{U}(M)$ is a homomorphism satisfying
\begin{equation}\label{blk:hyp}
 \tau(\ph(g))=\delta_{g,1},\qquad \ph(g)A\ph(g)^*=A\quad(g\in G).
\end{equation}
The trace condition \eqref{eq:2.2} gives \eqref{eq:2.3} and in
particular makes $\ph$ faithful. The second condition defines an
action on $A$ with kernel
\begin{equation}\label{blk:beta}
 \beta_g=\Ad\ph(g)|_A,\qquad
 N=\ker\beta=\{g\in G:\ph(g)\in D\}.
\end{equation}
The description of $N$ in \eqref{blk:beta} follows from \eqref{blk:comm},
since $\beta_g(a)=a$ precisely when $\ph(g)$ commutes with $a$.
For $M=M_{rs}(\mathbb{C})$ and $A=\{\diag(a_1I_r,\ldots,a_sI_r):a_j\in\mathbb{C}\}$,
$\beta_g$ records the permutation of the blocks by $\ph(g)$, and
$D$ consists of the block-diagonal matrices.

Let $X=\Spec A$ be the space of unital $*$-homomorphisms $x:A\to\mathbb{C}$
with the topology of pointwise convergence. These characters need
not be normal. We have $A=C(X)$ and $D=C(X,M_r(\mathbb{C}))$. In the matrix
coordinates fixed by \eqref{blk:comm}, $d=(d_{ij})\in D$ has value
$d(x)=(x(d_{ij}))_{i,j}$. Thus $\ph(g)(x)\in U(r)$ for $g\in N$.
For arbitrary $g\in G$ we have the action $gx=x\circ\beta_{g^{-1}}$
on $X$, with $\beta_g(a)(gx)=a(x)$.

\subsection{Groups acting inside the blocks}\label{sec:7.2}
An ICC subgroup cannot act inside the blocks even after compression
by a nonzero invariant projection in $A$.

\begin{lem}\label{blk:typeI}
Every von Neumann subalgebra of $M_r(A)$, even with a smaller unit,
is of type~I.
\end{lem}
\begin{proof}
Let $q_0,\ldots,q_r$ be pairwise orthogonal equivalent projections
in the subalgebra. Fix $x\in X$. Evaluating a partial isometry
from $q_0$ to $q_i$ at $x$ gives a partial isometry from $q_0(x)$
to $q_i(x)$. Thus the $r+1$ orthogonal ranges in $\mathbb{C}^r$
have the same dimension, necessarily zero. This holds for every
$x$, so all the $q_i$ vanish.

The subalgebra is finite. A nonzero type~II summand would admit a
decomposition of its unit into $2^k$ equivalent orthogonal projections
for every $k$ \cite[Proposition~5.5.8]{AP}. Taking $2^k>r$ gives a
contradiction. Hence the subalgebra is of type~I.
\end{proof}

\begin{lem}\label{blk:obstruction}
Under \eqref{blk:comm} and \eqref{blk:hyp} let $F\le G$ be ICC. If a
projection $p\in A$ commutes with $\ph(F)$ and $\ph(F)p\subseteq D$,
then $p=0$.
\end{lem}
\begin{proof}
Since $p$ commutes with $\ph(F)$, the map $a\mapsto ap$ is a normal
$*$-homomorphism on $W^*(\ph(F))$. Its range lies in $pD$ because
this holds on the generators and $pD$ is weakly closed. By
\eqref{eq:2.3} the domain is isomorphic to the $\II$ factor $L(F)$.
Decompose its unit into $2^k>r$ equivalent orthogonal projections.
Their images are again equivalent and orthogonal, and sum to $p$.
The rank argument in Lemma~\ref{blk:typeI} forces every image to
vanish. Hence $p=0$.
\end{proof}

\subsection{The fixed projection of an element}\label{sec:7.3}
For $g\in G$, let $e_g$ be the largest projection in $A$ such that
$\beta_g(ae_g)=ae_g$ for all $a\in A$. It exists because
\[
  \{b\in A:\ \beta_g(ab)=ab\ \text{for all }a\in A\}
\]
is a weakly closed ideal by normality of $\beta_g$, hence has the
form $Ae_g$. Since $C(X)$
separates points, $e_g$ is the indicator of the largest clopen set
fixed pointwise by $g$. Conjugating the ideal gives
\begin{equation}\label{blk:conjugate}
 \beta_h(e_g)=e_{hgh^{-1}},\qquad \tau(e_{hgh^{-1}})=\tau(e_g).
\end{equation}
Every projection $p\le e_g$ in $A$ satisfies
\begin{equation}\label{blk:fixedcorner}
            \ph(g)p=p\ph(g)\in D.
\end{equation}
Indeed, $\beta_g(p)=p$ and
$\ph(g)pa=\beta_g(pa)\ph(g)=pa\ph(g)$ for $a\in A$.
Section~\ref{blk:transfer} identifies $\tau(e_g)$ with the ultralimit
along $\omega$ of the fractions of blocks fixed by $\sigma_n(g)$.
The following vanishing result will therefore
give Theorem~\ref{thm:C}(1) in Section~\ref{blk:baseaction}.

\begin{thm}[Free product]\label{blk:free}
Suppose \eqref{blk:comm} and \eqref{blk:hyp} hold for a representation of
$G*\langle t\rangle$, where $\langle t\rangle\simeq\Z$.
Then $e_g=0$ for every $g\in G\setminus\{1\}$.
\end{thm}
\begin{proof}
Fix $1\ne g\in G$ and set $g_i=t^igt^{-i}$, $f_i=e_{g_i}$ for $i\ge1$.
By \eqref{blk:conjugate}, $\tau(f_i)=\tau(e_g)$. We show that
$f_i f_j f_k=0$ for distinct $i,j,k$.

The subgroup $F$ generated by $g_i,g_j,g_k$ is the free product
$\langle g_i\rangle*\langle g_j\rangle*\langle g_k\rangle$.
Indeed, successive syllables from different cyclic groups leave a
nonzero power of $t$ between their nontrivial $G$-letters. For any
nonempty reduced word $w$ in the three factors, choose a factor
different from both endpoint factors. For arbitrarily long reduced
words $u$ ending in that factor, $uwu^{-1}$ is reduced. Thus $F$ is ICC.

Put $p=f_i f_j f_k$. By \eqref{blk:fixedcorner}, $p$ commutes with
the generating unitaries and their compressions belong to $D$.
The same holds for products and adjoints, so $\ph(F)p\subseteq D$.
Lemma~\ref{blk:obstruction} gives $p=0$.

At each $x\in X$ at most two of $f_1,\ldots,f_\ell$ take the value $1$.
Thus $\sum_{i=1}^{\ell}f_i\le2\cdot1$, whence $\ell\,\tau(e_g)\le2$
for every $\ell$. Faithfulness gives $e_g=0$.
\end{proof}

\begin{rem}\label{thm:7.4}
Two conjugates give the infinite dihedral group when $g$ has order
two. Three work uniformly. Since only infinitely many distinct
conjugating elements from the second free factor are needed, any
infinite countable group can replace $\Z$ in Theorem~\ref{blk:free}.
\end{rem}

\section{Block models and free products}\label{blk:transfer}

In the tracial ultraproduct of a block model the fixed projection of
Section~\ref{blk:abstract} counts the fixed blocks
(Proposition~\ref{blk:dictionary}). This will allow us to apply
Theorem~\ref{blk:free} to prove Theorem~\ref{thm:C}(1).

\subsection{The algebras of a block model}\label{sec:8.1}
Fix a free ultrafilter $\omega$ on $\N$. A condition holds for
$\omega$-many $n$ if its index set belongs to $\omega$. For nonempty
finite sets $X_n$, the metric ultraproduct $\prod_\omega\Sym(X_n)$
consists of classes $[\sigma_n]$, where $[\sigma_n]=[\eta_n]$ if
$\ul\dH(\sigma_n,\eta_n)=0$. Bi-invariance of $\dH$ makes
coordinatewise multiplication well defined. In particular,
$[\sigma_n]=1$ precisely when the fraction of points moved by
$\sigma_n$ tends to zero along $\omega$.

Let $G\in\Cr$ and fix a model $(\ph_n)$ as in Definition~\ref{thm:1.3}. Put $X_n=[s_n]$.
In the decomposition
\[
 \mathbb{C}^{s_n}\otimes\mathbb{C}^r=\bigoplus_{j\in X_n}\delta_j\otimes\mathbb{C}^r
\]
the action of $\ph_n(g)$ is
\begin{equation}\label{blk:blockformula}
 \ph_n(g)(\delta_j\otimes\xi)
      =\delta_{\sigma_n(g)j}\otimes u_{g,n,j}\xi,
 \qquad \sigma_n(g)\in\Sym(X_n),\quad u_{g,n,j}\in U(r).
\end{equation}
If two block unitaries $u,v$ send block $j$ to different blocks,
each basis vector in it has orthogonal unit images. Such a block
contributes $2r$ to the squared Hilbert--Schmidt norm of $u-v$.
After normalization,
\begin{equation}\label{blk:estimate}
           2\dH(\sigma_u,\sigma_v)\le\norm{u-v}^2 .
\end{equation}
Since $u\mapsto\sigma_u$ preserves products, \eqref{eq:1.1} gives
the first limit of \eqref{eq:2.1}. Hence $\sigma(g)=[\sigma_n(g)]$
defines a homomorphism into $\prod_\omega\Sym(X_n)$.

We call
\begin{equation}\label{blk:Ndef}
 N=\ker\sigma
   =\left\{g\in G:
       \ul\frac{|\{j\in X_n:\sigma_n(g)j\ne j\}|}{s_n}=0\right\}
\end{equation}
the \emph{kernel of the block permutations} for $\omega$.
An element of $N$ may act nontrivially within every block it fixes.
The kernel is taken in the ultraproduct since the $\sigma_n$ need
not be homomorphisms. For the monomial model of $W$ in
Proposition~\ref{thm:3.1}, $N=C$. Dependence on $\omega$ occurs
already for $\Z/2\Z=\{1,g\}$ if $\ph_n(g)$ alternates between
$\diag(1,-1)$, fixing both coordinate lines, and
$\bigl(\begin{smallmatrix}0&1\\1&0\end{smallmatrix}\bigr)$,
interchanging them.

Using normalized traces, form the tracial ultraproducts
\begin{equation}\label{blk:ultra}
 A=\prod_\omega\ell^\infty(X_n)
 \ \subseteq\ D=\prod_\omega\ell^\infty(X_n,M_r(\mathbb{C}))
 \ \subseteq\ M=\prod_\omega M_{rs_n}(\mathbb{C}).
\end{equation}
Here $A$ consists of block scalars and $D$ of block-diagonal matrices.
As in Section~\ref{sec:2.2}, uniformly bounded sequences are identified
when their difference tends to zero in $2$-norm along $\omega$.
These are finite von Neumann algebras with faithful normal trace
$\tau([y_n])=\ul\tr_{rs_n}(y_n)$
\cite[\S5.4]{AP}, \cite[preprint, \S II.11, Exercise~II.11.3]{6}.
For $a_n:X_n\to\mathbb{C}$ we have $\norm{a_n}^2=s_n^{-1}\sum_j|a_n(j)|^2$.
For $b_n=(b_{ij,n})\in M_r(\ell^\infty(X_n))$,
$\norm{b_n}^2=r^{-1}\sum_{i,j}\norm{b_{ij,n}}^2$.
Since $r$ is fixed, bounded representatives of the entries assemble
to a bounded sequence. Thus $[b_n]\mapsto([b_{ij,n}])$ gives the
identification $D=M_r(A)$ in \eqref{blk:comm}.

Write $X=\Spec A$ and denote the indicator of a set $E$ by $\one_E$.
The next proposition identifies the two kernels of
\eqref{blk:beta} and \eqref{blk:Ndef}.

\begin{prop}\label{blk:dictionary}
In \eqref{blk:ultra}, $A'\cap M=D$ and $\ph(g)=[\ph_n(g)]$ is a
representation with the trace and normalizing properties of \eqref{blk:hyp}.
Write $\beta_g=\Ad\ph(g)|_A$, and let $e_g$ be the largest projection on
which $\beta_g$ fixes $A$ pointwise. Then for uniformly bounded
functions $a_n:X_n\to\mathbb{C}$,
\begin{align}
  \beta_g([a_n])&=[a_n\circ\sigma_n(g)^{-1}],\label{blk:pull}\\
  e_g&=[\one_{\Fix(\sigma_n(g))}],\label{blk:fixed}\\
  N=\ker\beta&=\ker\sigma .\label{blk:same}
\end{align}
Thus $\beta_g\mapsto\sigma(g)$ identifies $\beta(G)$ with $\sigma(G)$.
\end{prop}
\begin{proof}
Equation~\eqref{eq:1.1} gives the homomorphism and its trace.
Conjugation transfers the scalar on block $j$ to block $\sigma_n(g)j$,
proving \eqref{blk:pull} and the normalizer assertion in \eqref{blk:hyp}.

To compute $A'\cap M$, let $\mathsf E_n$ delete the off-diagonal blocks.
This is the average of $z\mapsto wzw^*$ over all sign matrices
$w=\diag(\epsilon_j I_r)_{j\in X_n}$, $\epsilon_j=\pm1$, since the
$(i,j)$ block acquires the factor $\epsilon_i\epsilon_j$.
Thus $\mathsf E_n$ is contractive in operator norm and in $2$-norm
and induces a $D$-bimodular trace-preserving conditional expectation
$\mathsf E_D([z_n])=[\mathsf E_n(z_n)]$. For $z=[z_n]\in A'\cap M$, choose $w_n$
maximizing $\norm{z_n-wz_nw^*}$ among these sign matrices. Then
\[
 \norm{z_n-\mathsf E_n(z_n)}
 \le \norm{z_n-w_nz_nw_n^*}
 =\norm{z_nw_n-w_nz_n}.
\]
As $[w_n]\in A$, the right side tends to zero along $\omega$.
Hence $z=\mathsf E_D(z)\in D$, and the reverse inclusion is immediate.

Put $f=[\one_{\Fix(\sigma_n(g))}]$. By \eqref{blk:pull},
$\beta_g(af)=af$ for all $a\in A$, so $f\le e_g$.
Deleting the off-diagonal blocks of $\ph_n(g)$ retains exactly
the fixed blocks. Thus $\mathsf E_D(\ph(g))=\ph(g)f$.
As $\ph(g)e_g\in D$ by \eqref{blk:fixedcorner},
\[
  \ph(g)e_g=\mathsf E_D(\ph(g)e_g)=\mathsf E_D(\ph(g))e_g=\ph(g)f .
\]
Cancel $\ph(g)$ to get \eqref{blk:fixed}. Thus
$\beta_g=\id_A\iff e_g=1\iff\sigma(g)=1$.
\end{proof}

\subsection{Block models of free products}\label{blk:baseaction}

\begin{proof}[Proof of Theorem~\ref{thm:C}(1)]
Take any block model of $G*\langle t\rangle$ and $1\ne g\in G$.
By Proposition~\ref{blk:dictionary} and Theorem~\ref{blk:free},
\[
        \ul\frac{|\Fix(\sigma_n(g))|}{s_n}=\tau(e_g)=0 .
\]
The ordinary limit must also vanish. Otherwise a free ultrafilter
containing the indices of a subsequence bounded away from zero would
contradict this equality. This proves the second limit of \eqref{eq:2.1}.
The first follows from \eqref{blk:estimate}. Conversely, for $G$ sofic,
$G*\Z$ is sofic by \cite[Theorem~1]{8}. Now apply \eqref{eq:1.3}.
\end{proof}

\subsection{The strict inclusions}\label{sec:8.3}
The following consequence of Theorem~\ref{thm:C}(1) is independent
of the theorem of Burton and Juschenko.

\begin{cor}\label{blk:strictcor}
Let $G$ be countable and $r\ge1$.
\begin{enumerate}[label=\textup{(\alph*)}]
\item If $G$ is hyperlinear and not sofic, then $G*\Z\in\Hyp\setminus\Cb$.
\item $\Cr=\Hyp\iff\Cb=\Hyp\iff\Sof=\Hyp$.
\end{enumerate}
\end{cor}
\begin{proof}
(a) By Theorem~\ref{thm:C}(1), $G*\Z\notin\Cb$. Hyperlinearity follows
from closure under free products (Section~\ref{sec:2.2}).

(b) By \eqref{eq:1.3}, $\Sof=\Hyp$ implies $\Cr=\Hyp$, which implies
$\Cb=\Hyp$. If $\Cb=\Hyp$, part~(a) forces every hyperlinear group to
be sofic.
\end{proof}

For Theorem~\ref{thm:C}(2) we use $W$ and $W*\Z$ to witness the two
strict inclusions.

\begin{proof}[Proof of Theorem~\ref{thm:C}(2)]
By Proposition~\ref{thm:3.1} and Theorem~\ref{thm:1.1},
$W\in\mathcal C_1\setminus\Sof$. Hence $W$ is hyperlinear by
\eqref{eq:1.3}, and Corollary~\ref{blk:strictcor}(a) gives
$W*\Z\in\Hyp\setminus\Cb$. Both assertions follow from \eqref{eq:1.3}.
\end{proof}

Thus none of the classes $\Cr$ and $\Cb$ is closed under free products
with $\Z$. For Theorem~\ref{thm:D} we return to the action of
Section~\ref{blk:abstract}.

\section{Finite coverings and lifted actions}\label{blk:characters}

Recall from Section~\ref{blk:abstract} that $\beta_g=\Ad\ph(g)|_A$
and $N=\ker\beta$. In a block model the block permutations give a
sofic quotient $G/N$ by Proposition~\ref{blk:dictionary} and
Lemma~\ref{blk:soficsub} below. Thus $\res(G)\le N$, but $N$ can be
nonabelian. To prove Theorem~\ref{thm:D} we shall find an abelian
normal subgroup $K\le N$ for which $G/K$ is still sofic.

Here is how we reduce the kernel. By Lemmas~\ref{blk:virtually}
and~\ref{blk:char}, $N$ has a characteristic abelian subgroup $N_0$
of finite index. As $N_0$ is normal in $G$ and $\ph(N_0)\subseteq A'\cap M$,
the algebra $W^*(A,\ph(N_0))$ is abelian and invariant under
conjugation by $\ph(G)$. An element of $N$
acts trivially on this algebra precisely when it commutes with
every element of $N_0$. The new kernel is therefore the centralizer
$L=C_N(N_0)$, which may still be nonabelian.

For each $\ell\in L$ we can adjoin $\ph(\ell)$ as well, since
$\langle N_0,\ell\rangle$ is abelian. Different elements of $L$
need not commute, so we take a separate summand for each distinct
subgroup $\langle N_0,\ell\rangle$. There are only finitely many,
since the subgroup depends only on $\ell N_0$. Conjugation permutes
the summands. An element acting trivially on their direct sum $B$
must lie in $L$ and commute with every $\ell\in L$. Conversely,
every element of $K=Z(L)$ fixes each summand pointwise. Thus the
successive kernels are
\[
           N=\ker\beta\ \supseteq\ L=C_N(N_0)\ \supseteq\ K=Z(L).
\]
It will suffice to prove $\res(G)\le K$. We do not need equality.

Sections~\ref{blk:applications} and~\ref{blk:howabelian} carry out
this construction. First we explain how any such inclusion
$A\subseteq B\subseteq M_m(A)$ gives a finite covering of $\Spec A$,
and how the action on $B$ carries the fiber over $x$ onto the fiber
over $gx$.
This description will give the soficity of $G/K$ in
Section~\ref{blk:backfinite}.

\subsection{Numbering the characters}\label{blk:numbering}
Let $m\ge1$ and fix unital normal inclusions of von Neumann algebras
\[
       A=C(X)\ \subseteq\ B=C(Y)\ \subseteq\ M_m(A),
       \qquad a\longmapsto a I_m\quad(a\in A),
\]
with $A$ and $B$ abelian. Restriction of characters gives a continuous map
\[
                   \pi:Y=\Spec B\longrightarrow X=\Spec A,
                   \qquad \pi(y)=y|_A .
\]
We distinguish the two evaluations of $b=(b_{ij})\in B$,
\[
 b(x)=(b_{ij}(x))_{i,j}\in M_m(\mathbb{C})\quad(x\in X),\qquad
 \widehat b(y)=y(b)\in\mathbb{C}\quad(y\in Y).
\]
For $a\in A$ these are $a(x)I_m$ and $a(\pi(y))$.

For example, take $A$ to be the block scalars in $M_{ms}(\mathbb{C})$.
Within each of the $s$ blocks of size $m$, number the joint
eigenspaces of $B$ in any order. Let $p_i$ project onto the sum
of the $i$th eigenspaces in those blocks where they occur.
Then $B=\sum_i Ap_i$. In general we must choose the eigenspaces
so that the projections vary continuously with $x$.

The unnormalized matrix trace $T:M_m(A)\to A$, $T(q)=\sum_j q_{jj}$,
is normal. For a projection $q$, the continuous
function $T(q)(x)=\rank q(x)$ is integer-valued. Its nonzero set
is clopen, and its indicator $c(q)$ is the least projection in $A$
satisfying $c(q)q=q$.

\begin{claimlem}[A projection with prescribed support]
For every projection $q\in B$ there is a projection $p\le q$ in
$B$ such that $c(p)=c(q)$ and $Bp=Ap$.
\end{claimlem}
\begin{proof}
Among projections $p\le q$ in $B$, the condition $c(p)=c(q)$ is
equivalent to $T(p)\ge c(q)$. By normality of $T$, this inequality
passes to infima of decreasing chains. Since $q$ itself qualifies,
Zorn's lemma gives a minimal such $p$.

For a projection $f\le p$ in $B$, the projection
\[
                   f+(1-c(f))p\le p
\]
agrees with $f$ on $c(f)$ and with $p$ on $1-c(f)$. Thus its
support in $A$ is still $c(p)$. Minimality gives equality, whence
$f=c(f)p$. Every projection of $Bp$ therefore belongs to $Ap$.
As $a\mapsto ap$ is isometric on $Ac(p)$, the space $Ap$ is norm
closed. Spectral approximation in $Bp$ yields $Bp=Ap$.
\end{proof}

\begin{thm}[Numbering the characters]\label{blk:number}
There are orthogonal projections $p_1,\ldots,p_m\in B$ with sum $1$ such that
the sets $V_i=\{x\in X:p_i(x)\ne0\}$ satisfy
\begin{equation}\label{blk:components}
 Bp_i=Ap_i\quad(1\le i\le m),\qquad
 X=V_1\supseteq V_2\supseteq\cdots\supseteq V_m .
\end{equation}
The sets $V_i$ are clopen. Each $b\in B$ has a unique expression
$b=\sum_ia_ip_i$ with $a_i\in A$ vanishing outside $V_i$, and the characters of
$B$ are the maps $(x,i):b\mapsto a_i(x)$ with $1\le i\le m$ and $x\in V_i$. Thus
\begin{equation}\label{blk:cover}
  Y=\bigsqcup_{i=1}^m V_i\times\{i\}\ \subseteq\ X\times[m],
       \qquad \pi(x,i)=x .
\end{equation}
\end{thm}
\begin{proof}
Starting with $q_1=1$, apply the lemma to $q_i$ to obtain $p_i$,
and put $q_{i+1}=q_i-p_i$. Wherever $q_i(x)\ne0$ we have
$p_i(x)\ne0$, so the rank drops by at least one. Thus $q_{m+1}=0$
and $\sum_i p_i=1$. The supports $c(p_i)=c(q_i)$ decrease from $1$,
which gives \eqref{blk:components}.

Put $z_i=c(p_i)=\one_{V_i}$. Multiplication by $p_i$ identifies
$Az_i=C(V_i)$ with $Ap_i=Bp_i$. Consequently $b=\sum_i bp_i$
has the asserted unique expression and $b\mapsto(a_1,\ldots,a_m)$
identifies $B$ with $\bigoplus_i C(V_i)$. Its spectrum is the
disjoint union in \eqref{blk:cover}. For $a\in A$ the coefficients
are $az_i$, so $(x,i)$ restricts to $x$ on $A$.
\end{proof}

Fix this numbering and call $i$ the \emph{label} of $(x,i)$.
The labels over $x$ run from $1$ to $k(x)=\max\{i:x\in V_i\}$.
On each clopen set $\{k=d\}$ the map $\pi$ is the projection
$\{k=d\}\times[d]\to\{k=d\}$. Thus $\pi$ is a finite covering
of locally constant degree. The two evaluations are related by
\begin{equation}\label{blk:decomp}
                  b(x)=\sum_{i=1}^{k(x)}\widehat b(x,i)\,p_i(x).
\end{equation}
The rank of $p_i(x)$ is the multiplicity of the character $(x,i)$
in the representation $b\mapsto b(x)$. The fiber of $\pi$ contains
this character just once, even when its joint eigenspace
$p_i(x)\mathbb{C}^m$ has dimension greater than one. Thus numbering
the characters requires no choice of bases in these eigenspaces.

Indeed, our aim is to detect when an automorphism of $B$ is trivial.
It suffices to know its action on the characters, since they separate
the elements of $B$. Thus we can recover the kernel of the action on $B$ without
recovering the matrix representation with its multiplicities.

\subsection{The permutation of the labels}\label{blk:perms}
Let $\alpha:G\to\Aut(B)$ be an action with $\alpha_g(A)=A$, and let
$\beta_g=\alpha_g|_A$. Then $G$ acts on the spectra by
\[
           gx=x\circ\beta_{g^{-1}}\quad(x\in X),\qquad
           T_g y=y\circ\alpha_{g^{-1}}\quad(y\in Y).
\]
Restriction to $A$ gives $\pi(T_g y)=g\pi(y)$, so $T_g$ lifts
the action on $X$ and maps the fiber over $x$ bijectively to the
fiber over $gx$. In particular $k(gx)=k(x)$, and we have a second
lift preserving every label,
\[
             S_g(x,i)=(gx,i)\qquad(x\in X,\ i\le k(x)).
\]
The homeomorphism $R_g=T_gS_g^{-1}$ preserves each fiber.
Denote its permutation over $x$ by $v_g(x)$, extended to $[m]$ by
fixing the labels $i>k(x)$. The factorization $T_g=R_gS_g$ shows
why the permutation is evaluated at the destination $gx$,
\[
 (x,i)\ \overset{S_g}{\longmapsto}\ (gx,i)\ \overset{R_g}{\longmapsto}\
 \big(gx,v_g(gx)(i)\big).
\]

The same formula extends the action from $Y$ to all of $X\times[m]$.
For $i>k(x)$ it sends $(x,i)$ to $(gx,i)$, still outside $Y$ since
$k(gx)=k(x)$. The extension has the same kernel. Indeed, any element
fixing $Y$ pointwise fixes $X$ pointwise by surjectivity of $\pi$,
and hence fixes the additional pairs. We can therefore use the same
set of $m$ labels over every point in Section~\ref{blk:backfinite}.

Write $\Pm(A)=C(X,S_m)$ with pointwise multiplication and $S_m$ discrete, and
put $\widetilde\beta_g(w)(x)=w(g^{-1}x)$ for $w\in\Pm(A)$.

\Needspace{8\baselineskip}

\begin{thm}[The permutation of the labels]\label{blk:cocycle}
For the numbering of Theorem~\ref{blk:number} the following hold.
\begin{enumerate}[label=\textup{(\alph*)}]
\item There is a unique $v_g\in C(X,S_m)$ for each $g\in G$ such that
\begin{equation}\label{blk:arrival}
 T_g(x,i)=(gx,v_g(gx)(i))\quad (i\le k(x)),\qquad
 v_g(gx)(i)=i\quad(i>k(x)).
\end{equation}
\item The functions $v_g$ satisfy
\begin{equation}\label{blk:coc}
       v_{gh}=v_g\,\widetilde\beta_g(v_h),\qquad
       v_{gh}(x)=v_g(x)v_h(g^{-1}x).
\end{equation}
\item The map $\alpha_g\mapsto(v_g,\beta_g)$ embeds $\alpha(G)$ into
$\Pm(A)\rtimes\beta(G)$. In particular,
\begin{equation}\label{blk:kerpair}
       \ker\alpha=\{g\in G:\beta_g=\id_A,\ v_g=1\}.
\end{equation}
\end{enumerate}
\end{thm}
\begin{proof}
(a) The preceding construction gives the unique permutations
satisfying \eqref{blk:arrival}. For $i,j\in[m]$, the set of $x\in V_i$
with $R_g(x,i)\in V_j\times\{j\}$ is clopen by continuity of $R_g$.
On the clopen complement of $V_i$, the label $i$ is fixed. Hence
$v_g$ is continuous.

(b) Since both $T$ and $S$ are actions,
\[
   R_{gh}=T_gT_hS_h^{-1}S_g^{-1}=R_g\,\big(S_gR_hS_g^{-1}\big).
\]
On the fiber over $x$, the conjugate $S_gR_hS_g^{-1}$ acts by
$v_h(g^{-1}x)$. All permutations fix the unused labels, giving
\eqref{blk:coc} on $[m]$.

(c) The multiplication in the semidirect product is
\begin{equation}\label{blk:product}
 (v,\beta_g)(w,\beta_h)
       =\big(v\,\widetilde\beta_g(w),\beta_{gh}\big).
\end{equation}
By (b), $g\mapsto(v_g,\beta_g)$ is a homomorphism. The pair
determines $T_g$ and conversely by \eqref{blk:arrival} and
surjectivity of $\pi$. As $\widehat{\alpha_g(b)}=\widehat b\circ T_g^{-1}$,
this proves the embedding and \eqref{blk:kerpair}.
\end{proof}

To see why both components matter, consider
$G=Q_8\times\Z/2\Z$ in $U(4)$ with generators
\[
  h=\diag(i,-i,i,-i),\quad
  u=\begin{pmatrix}\varepsilon&0\\0&\varepsilon\end{pmatrix},\quad
  t=\begin{pmatrix}0&I_2\\I_2&0\end{pmatrix},\qquad
  \varepsilon=\begin{pmatrix}0&1\\-1&0\end{pmatrix}.
\]
Let $A$ be the scalars on the two blocks of size two. Then
$B=W^*(A,h)$ is the full diagonal algebra, on which $G$ acts
by conjugation. In each block label the eigenvalues $i,-i$ of
$h$ by $1,2$. Now $\beta_t$ exchanges the blocks and $v_t=1$,
whereas $\beta_u=\id_A$ and $v_u=(1\,2)$ on both blocks.
Both components for $h$ are trivial. Thus the kernels on $A$
and $B$ are $\langle h,u\rangle=Q_8$ and $\langle h\rangle$,
respectively. Since $h^2=-I_4$, the trace condition in
\eqref{blk:hyp} fails here. Theorem~\ref{blk:cocycle} is independent
of that condition.

\subsection{Conjugation on an abelian subgroup}\label{blk:applications}
We return to \eqref{blk:comm}--\eqref{blk:beta}. Thus $\ph:G\to\mathcal{U}(M)$
normalizes $A$, $\beta_g=\Ad\ph(g)|_A$ and $N=\ker\beta$.
If $H\le N$ is abelian, then $\ph(H)$ lies in $A'\cap M=M_r(A)$, so
\[
                    B_H=W^*(A,\ph(H))\subseteq M_r(A)
\]
is abelian. Write $C_G(H)=\{g\in G:gh=hg\text{ for every }h\in H\}$.
An algebra character $y\in\Spec B_H$ restricts along $\ph$ to a
group character
\[
      \chi_y:H\to\mathbb T,\qquad \chi_y(h)=y(\ph(h)),\qquad
      \mathbb T=\{z\in\mathbb{C}:|z|=1\}.
\]
Indeed, $y$ is a unital $*$-homomorphism and $\ph(h)$ is unitary.
In finite dimensions the next assertion characterizes the elements
carrying each joint eigenspace of $\ph(H)$ in each block onto itself.
The unitary on an individual eigenspace need not be the identity.

\begin{thm}[The kernel of the lifted action]\label{blk:detect}
Under \eqref{blk:comm}--\eqref{blk:beta}, let $H\le N$ be abelian.
Then $\ph(g)$ commutes with $B_H$ exactly when $g\in N\cap C_G(H)$.
If $H$ is normal in $G$, conjugation by $\ph(g)$ gives an action
$\alpha$ on $B_H$. The homeomorphism $T_g$ of $\Spec B_H$ satisfies
\[
   \chi_{T_g y}(h)=\chi_y(g^{-1}hg),\qquad
   \ker\alpha=N\cap C_G(H).
\]
In this normal case $G/(N\cap C_G(H))$ embeds in $C(X,S_r)\rtimes\beta(G)$.
\end{thm}
\begin{proof}
The generators $A$ and $\ph(H)$ of $B_H$ commute with $\ph(g)$
precisely when $g\in N$ and $ghg^{-1}=h$ for every $h\in H$,
respectively. Here we use faithfulness of $\ph$ from \eqref{blk:hyp}.

Conjugation takes $B_H$ onto $B_{gHg^{-1}}$, hence preserves $B_H$
when $H$ is normal. In this case
\[
 \chi_{T_g y}(h)=y\big(\ph(g)^*\ph(h)\ph(g)\big)=y(\ph(g^{-1}hg)).
\]
Thus $\ker\alpha=N\cap C_G(H)$ by the first assertion.
Theorem~\ref{blk:cocycle} with $m=r$ gives the embedding.
\end{proof}

\subsection{An abelian kernel}\label{blk:howabelian}
The kernel in Theorem~\ref{blk:detect} may still be nonabelian.
In the regular representation of a nonabelian finite simple group
with $A=\mathbb{C}$, we have $N=G$ and the only normal abelian $H$ is
trivial. We use a finite family invariant under conjugation, allowing
its members to be permuted. In Section~\ref{blk:perms}, for instance,
$\langle h\rangle$ alone gives kernel $\langle h\rangle$, whereas
$\langle h\rangle$, $\langle u\rangle$ and $\langle hu\rangle$
together give the center $\{\pm1\}$ of $Q_8$.

Finiteness of the family will follow from a second application
of Lemma~\ref{blk:typeI}.

\begin{lem}\label{blk:virtually}
Under \eqref{blk:comm} and \eqref{blk:hyp} the kernel $N$ in \eqref{blk:beta} contains an abelian
subgroup of finite index.
\end{lem}
\begin{proof}
By \eqref{eq:2.3}, $L(N)$ is isomorphic to a von Neumann subalgebra
of $D$, hence of type~I by Lemma~\ref{blk:typeI}. For countable
discrete groups this is equivalent to virtual abelianness by the
Thoma--Kaniuth theorem, as stated by Bekka
\cite[preprint, Theorem~E, (ii)$\Leftrightarrow$(iii)]{Bekka}.
See also Kaniuth \cite{13} and Smith \cite[Theorem~2]{21}.
\end{proof}

A subgroup is \emph{characteristic} if every automorphism of the
ambient group preserves it. A characteristic subgroup of $N\lhd G$
is therefore normal in $G$.

\begin{lem}\label{blk:char}
Every virtually abelian group $N$ has a characteristic abelian subgroup
of finite index.
\end{lem}
\begin{proof}
Following \cite[Lemma~10(i)]{18}, let $F$ be generated by all abelian
subgroups of finite index in $N$. Choose one, $F_1$. Since
$[F:F_1]<\infty$, expressing a set of coset representatives as
products of elements of the defining family uses only finitely
many subgroups. Together with $F_1$ they generate $F$, say
$F=\langle F_1,\ldots,F_d\rangle$. Each element of $\bigcap_i F_i$
commutes with every $F_i$, hence with $F$. Thus $Z(F)$ contains
$\bigcap_i F_i$, of finite index in $N$. Every automorphism of $N$
preserves $F$ and therefore $Z(F)$.
\end{proof}

\begin{thm}[The abelian kernel]\label{blk:kernel}
Let $\ph:G\to\mathcal{U}(M)$ and $A$ satisfy \eqref{blk:comm} and \eqref{blk:hyp}.
Write $\beta_g=\Ad\ph(g)|_A$, $N=\ker\beta$ and choose a characteristic
abelian subgroup $N_0$ of finite index in $N$. Put
\[
             L=C_N(N_0),\qquad K=Z(L).
\]
Here $Z(L)$ denotes the center of $L$. Then $N_0\le K\le N$ and $K$ is
normal in $G$. For some $m\le r[N:N_0]$ there are an abelian von Neumann algebra
$B$ with $A\subseteq B\subseteq M_m(A)$ and an action $\alpha$ of $G$ on $B$ such that
\[
   \alpha_g|_A=\beta_g\quad(g\in G),\qquad \ker\alpha=K .
\]
Consequently $gK\mapsto(v_g,\beta_g)$, with $v_g$ from Theorem~\ref{blk:cocycle}, is an embedding
\[
            G/K\ \lhook\joinrel\longrightarrow\ \Pm(A)\rtimes\beta(G).
\]
\end{thm}
\begin{proof}
The choice of $N_0$ is possible by Lemmas~\ref{blk:virtually}
and~\ref{blk:char}. Since $N\lhd G$ and $N_0$ is characteristic in $N$,
conjugation by $G$ preserves $N_0$, $L$ and $K$. As $N_0$ is abelian,
$N_0\le L$, and by definition of $L$ we have $N_0\le Z(L)$.

For $\ell\in L$ put $H_\ell=\langle N_0,\ell\rangle$, an abelian
subgroup since $\ell$ commutes with $N_0$. Set
$\HH=\{H_\ell:\ell\in L\}$. If $\ell'=\ell a$ with $a\in N_0$,
then $\ell'\in H_\ell$ and $\ell=\ell'a^{-1}\in H_{\ell'}$.
Hence $H_\ell$ depends only on the coset $\ell N_0$, giving
\begin{equation}\label{blk:boundm}
     1\le|\HH|\le[L:N_0]\le[N:N_0]<\infty,
     \qquad m:=r|\HH|\le r[N:N_0].
\end{equation}
The subgroups $H_\ell$ themselves may be infinite. Their union is $L$,
and $gH_\ell g^{-1}=H_{g\ell g^{-1}}$, so conjugation permutes this finite family.

Take the external direct sum
\begin{equation}\label{blk:bigB}
  B=\bigoplus_{H\in\HH} B_H
   \ \subseteq\ \bigoplus_{H\in\HH}M_r(A)
   \ \subseteq\ M_m(A),\qquad m=r|\HH|.
\end{equation}
Each $H$ contributes one diagonal block of size $r$. We embed
$a\in A$ as $(aI_r)_{H\in\HH}$. The summands are separate copies,
so different subgroups need not commute. Each character of $B$
takes value $1$ on exactly one summand unit. By Theorem~\ref{blk:number},
each summand contributes at most $r$ characters over $x$. Thus
$m$ bounds the number of labels uniformly over $X$ and will remain
fixed in Section~\ref{blk:backfinite}.

For $b=(b_H)_{H\in\HH}$ define
\[
          (\alpha_g b)_{gHg^{-1}}=\ph(g)b_H\ph(g)^* .
\]
This is an action, since conjugation takes $B_H$ onto $B_{gHg^{-1}}$
and $\ph$ is a homomorphism. It restricts to $\beta$ on $A$.
On $\bigsqcup_{H\in\HH}\Spec B_H$ the induced action sends $(H,y)$ to
\[
  \big(gHg^{-1},\, b\mapsto y(\ph(g)^*b\ph(g))\big),
                       \qquad b\in B_{gHg^{-1}} .
\]

If $\alpha_g=\id_B$, then the unit of each summand is fixed, so $g$
preserves every $H$ and $\ph(g)$ commutes with every $B_H$.
Conversely an element of $N$ centralizing every $H$ fixes every summand
pointwise. Theorem~\ref{blk:detect} thus gives
\[
              \ker\alpha=N\cap\bigcap_{H\in\HH}C_G(H)=C_N(L).
\]
Since $N_0\le L$, each element of $C_N(L)$ lies in $C_N(N_0)=L$.
Hence $C_N(L)=Z(L)=K$. Theorem~\ref{blk:cocycle} applied to \eqref{blk:bigB}
gives the embedding.
\end{proof}

For a block model we now have an exact sequence
\[
           1\longrightarrow N/K\longrightarrow G/K
           \longrightarrow G/N\longrightarrow 1
\]
with finite kernel (since $N_0\le K$) and sofic quotient.
The extension result used in Proposition~\ref{thm:2.2}(c) requires
a sofic kernel and an amenable quotient. To prove that $G/K$ is
sofic we shall instead complete the chain
\begin{equation}\label{blk:two}
 G/K\ \lhook\joinrel\longrightarrow\
 C(X,S_m)\rtimes\beta(G)
 \ \lhook\joinrel\longrightarrow\
 \prod_\omega\Sym(X_n\times[m]).
\end{equation}
The first embedding is Theorem~\ref{blk:kernel}. The second requires
realizing $\beta(G)$ and the functions $v_g$ on the same finite sets.

\Needspace{9\baselineskip}

\section{Back to finite sets}\label{blk:backfinite}

In a model of $G*\Z$ the block permutations alone gave a sofic
approximation of $G$. For Theorem~\ref{thm:D} we start with a
model of $G$ itself and use the permutations of the labels
constructed in Section~\ref{blk:characters}.

\subsection{Sofic images}\label{blk:objective}
Fix a model $(\ph_n)$ of $G\in\Cr$, with $X_n=[s_n]$ and $\omega$
as in Section~\ref{blk:transfer}. We seek a homomorphism
\[
                 \rho:G\longrightarrow\prod_\omega\Sym(\Omega_n)
           \qquad\text{with abelian kernel},
\]
where $\Omega_n=X_n\times[m]$ for a fixed $m$. Indeed,
$\rho(G)$ is then sofic by Lemma~\ref{blk:soficsub}, and
$\res(G)\le\ker\rho$ by definition.

\begin{lem}\label{blk:soficsub}
Every countable subgroup of $\prod_\omega\Sym(X_n)$ is sofic.
\end{lem}
\begin{proof}
Choose representatives $\theta_n(g)$ of the subgroup elements
with $\theta_n(1)=1$. For a finite subset $E$ choose $0<c<1$
strictly below the ultralimit distance from $1$ of each element
of $E\setminus\{1\}$. This is possible since these distances are
positive. Given $\varepsilon>0$, take $d$ with
$(1-c)^d<\varepsilon$.

On $X_n^d$ let $\theta_n(g)$ act coordinatewise. A tuple is fixed
exactly when each coordinate is fixed, so the fixed fraction is
raised to the $d$th power. Likewise a distance $a$ becomes
$1-(1-a)^d\le da$. For $\omega$-many $n$ the original distances
from $1$ exceed $c$ on $E\setminus\{1\}$ and all multiplication
errors on $E\times E$ are below $\varepsilon/d$. For any such $n$
both required bounds on $X_n^d$ are below $\varepsilon$. Exhaust
the subgroup by finite sets and let $\varepsilon$ tend to zero.
\end{proof}

\subsection{From the spectrum to permutations of finite sets}\label{blk:transition}
By Proposition~\ref{blk:dictionary}, the algebras in
\eqref{blk:ultra} and $\ph$ satisfy the hypotheses of
Section~\ref{blk:abstract}. Theorem~\ref{blk:kernel} supplies
$B\subseteq M_m(A)$ and an action $\alpha$ with abelian kernel $K$,
represented by the pairs $(v_g,\beta_g)$ with $v_g\in C(X,S_m)$.
The integer $m$ is independent of $n$.

We shall realize the action $(x,i)\mapsto(gx,v_g(gx)(i))$ on
$X\times[m]$ by permutations of $X_n\times[m]$. The sequence
$\sigma_n(g)$ already represents $\beta_g$. For $v_g$ we have no
given map $X_n\to X$ at which to evaluate it. Its finitely many
level sets are clopen, however, so their indicators belong to $A$.
We represent these projections by subsets of $X_n$, using
$\norm{\one_E-\one_F}^2=|E\triangle F|/|X_n|$ for $E,F\subseteq X_n$.

\begin{lem}[Representing a finite partition]\label{blk:lift}
Let $X_n$ be finite nonempty sets, $A=\prod_\omega\ell^\infty(X_n)=C(X)$
and $m\ge1$ a fixed integer. For every $v\in C(X,S_m)$ there are functions
$v_n:X_n\to S_m$ such that
\begin{equation}\label{blk:levels}
             \one_{\{v=\eta\}}=[\one_{\{v_n=\eta\}}]
                       \qquad(\eta\in S_m).
\end{equation}
Two sequences represent the same function precisely when the
fraction of points of $X_n$ on which they differ tends to zero
along $\omega$.
\end{lem}
\begin{proof}
We describe the clopen subsets of the spectrum $X$ of $A$.
Put $J=\bigsqcup_n X_n$, writing its elements as $(n,j)$.
For $E\subseteq J$ write $E_n=\{j:(n,j)\in E\}$, and call $E$ full
if $\ul |E_n|/|X_n|=1$. Each $x\in X$ determines an ultrafilter
\[
        \mathcal V_x=\{E\subseteq J:x([\one_{E_n}])=1\}.
\]
Indeed, evaluation at $x$ preserves products and complements of
projections and takes only the values zero and one on them.
Every full set belongs to $\mathcal V_x$, since $[\one_{E_n}]=1$.

Conversely, an ultrafilter $\mathcal V$ containing every full set
defines a character by
\[
        x_{\mathcal V}([a_n])=\lim_{(n,j)\to\mathcal V}a_n(j).
\]
The representatives are uniformly bounded. If $\ul\norm{a_n}=0$,
then $\{(n,j):|a_n(j)|<\varepsilon\}$ is full for every
$\varepsilon>0$ by Chebyshev's inequality, so the formula is
independent of representatives. Ultralimits respect sums, products
and complex conjugation. The two constructions are inverse on
indicators, hence on $A$ by uniform approximation of bounded
functions on $J$ by finite-valued functions.

The clopen sets $E^*=\{x:E\in\mathcal V_x\}$ have indicators
$[\one_{E_n}]$. They separate points and are closed under finite
Boolean operations. For an open set $U$ containing $x$, every point
of $X\setminus U$ lies in some $E^*$ missing $x$. A finite subcover
of $X\setminus U$ gives, by complementation, a basic set containing
$x$ inside $U$. Every clopen set is therefore a finite union of
basic sets by compactness, hence itself of the form $E^*$.
Moreover $E^*=F^*$ precisely when
$\ul |E_n\triangle F_n|/|X_n|=0$, by the $2$-norm formula above.

Apply this construction to $q_\eta=\one_{\{v=\eta\}}$ and denote
the resulting sets by $E_{\eta,n}$. At any point belonging to
several sets or to none, the integer
$\sum_\eta\one_{E_{\eta,n}}-1$ has absolute value at least one.
The fraction of such points is bounded by
\[
       \left\|\sum_{\eta\in S_m}\one_{E_{\eta,n}}-1\right\|_2^2
                      \longrightarrow_\omega 0 ,
\]
since $\sum_\eta q_\eta=1$. Assign each exceptional point to the
identity part alone. This changes none of the classes. Taking
$v_n(j)$ to be the index of the part containing $j$ proves
\eqref{blk:levels}.

For functions $v_n,w_n:X_n\to S_m$ put
\[
 \Delta_n(v_n,w_n)=
       \frac{|\{j\in X_n:v_n(j)\ne w_n(j)\}|}{|X_n|}.
\]
At a disagreement exactly two level indicators differ. Hence
\begin{equation}\label{blk:deltadef}
  2\Delta_n(v_n,w_n)=\sum_{\eta\in S_m}
      \norm{\one_{\{v_n=\eta\}}-\one_{\{w_n=\eta\}}}^2 .
\end{equation}
Every sequence defines a function in $C(X,S_m)$ since the classes
of its level indicators form a clopen partition. The sum is finite,
so $\Delta_n(v_n,w_n)$ tends to zero along $\omega$ exactly when
these classes agree for every $\eta$.
\end{proof}

An element $\sigma=[\sigma_n]$ of $\prod_\omega\Sym(X_n)$ acts on $A$ by
$\beta_\sigma([a_n])=[a_n\circ\sigma_n^{-1}]$, where the functions
$a_n:X_n\to\mathbb{C}$ are uniformly bounded. Composition preserves the
$2$-norm, and altering $\sigma_n$ on a fraction $\delta$ of points
changes $a_n\circ\sigma_n^{-1}$ by at most
$2\|a_n\|_\infty\sqrt\delta$ in $2$-norm. Thus the action is well
defined. As in Section~\ref{blk:perms}, it induces the actions
$\sigma x=x\circ\beta_\sigma^{-1}$ and
$\widetilde\beta_\sigma(w)(x)=w(\sigma^{-1}x)$ on $X$ and
$C(X,S_m)$, respectively. For $\sigma=\sigma(g)$ these agree
with the actions of $g$ by \eqref{blk:pull}. In the description of
Lemma~\ref{blk:lift}, $\mathcal V_{\sigma x}$ is the pushforward
of $\mathcal V_x$ by $s_\sigma(n,j)=(n,\sigma_n j)$. Indeed,
$E\in\mathcal V_{\sigma x}$ precisely when
$s_\sigma^{-1}E\in\mathcal V_x$, by evaluation on $[\one_{E_n}]$.

\begin{figure}[!ht]
\centering
\definecolor{blockink}{RGB}{24,66,100}
\begin{tikzpicture}[>=stealth,font=\small,
  lab/.style={circle,draw,fill=white,inner sep=1.3pt,font=\scriptsize},
  blk/.style={rectangle,draw,minimum width=34pt,minimum height=11pt,inner sep=0pt,font=\scriptsize}]
\foreach \x/\n/\c/\d in {0/I/white/black,3.1/II/blockink/white,6.2/III/white/black,9.3/IV/blockink/white} {
  \node[font=\scriptsize] at (\x,1.35) {\n};
  \node[lab] (a\n1) at (\x-0.45,1.35) {1}; \node[lab] (a\n2) at (\x+0.45,1.35) {2};
  \node[lab] (b\n1) at (\x-0.45,0) {1}; \node[lab] (b\n2) at (\x+0.45,0) {2};
  \node[blk,fill=\c,text=\d] at (\x,-0.45) {\n};
}
\draw[->,black!50,semithick] (aII1)--(bI1); \draw[->,black!50,semithick] (aII2)--(bI2);
\draw[->,blockink,semithick] (aI1)--(bII2); \draw[->,blockink,semithick] (aI2)--(bII1);
\draw[->,black!50,semithick] (aIII1)--(bIII1); \draw[->,black!50,semithick] (aIII2)--(bIII2);
\draw[->,blockink,semithick] (aIV1)--(bIV2); \draw[->,blockink,semithick] (aIV2)--(bIV1);
\node[left] at (-1,1.35) {before}; \node[left] at (-1,0) {after}; \node[left] at (-1,-0.45) {color};
\end{tikzpicture}
\caption{For $m=2$, $\sigma_n$ exchanges I and II and fixes III and IV.
White denotes $v_n=1$ and dark denotes $v_n=(1\,2)$. In particular,
$\rho_n$ interchanges the two pairs over the fixed block IV.}
\label{blk:figrho}
\end{figure}
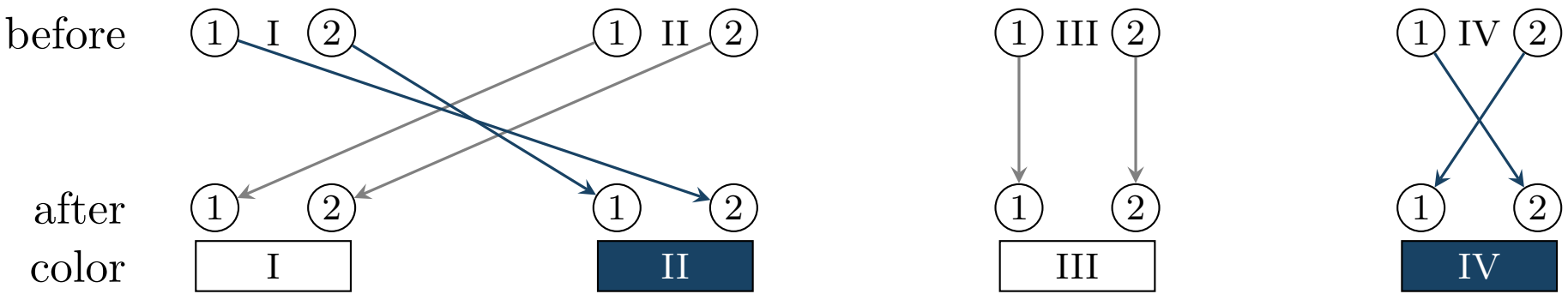

The permutation $\rho_n$ in \eqref{blk:theta} first moves a block by
$\sigma_n$ and then permutes the labels according to the value of
$v_n$ on the destination block. Figure~\ref{blk:figrho} illustrates
the convention.

\Needspace{10\baselineskip}
\begin{prop}[The permutation of the pairs]\label{blk:pairhom}
Let $X_n$, $A=C(X)$ and $m$ be as in Lemma~\ref{blk:lift}. For $v\in C(X,S_m)$
represented by $(v_n)$ and $\sigma=[\sigma_n]\in\prod_\omega\Sym(X_n)$ put
\begin{equation}\label{blk:theta}
 \Theta(v,\sigma)=[\rho_n],\qquad
 \rho_n(j,i)=\big(\sigma_nj,\,v_n(\sigma_nj)(i)\big)
       \quad\big((j,i)\in X_n\times[m]\big).
\end{equation}
Then $\Theta$ is a well-defined injective homomorphism
\[
        \Theta:\ C(X,S_m)\rtimes\prod_\omega\Sym(X_n)
                  \ \lhook\joinrel\longrightarrow\
                       \prod_\omega\Sym(X_n\times[m]).
\]
\end{prop}

\begin{proof}
The map $\rho_n$ permutes the fibers by $\sigma_n$ and maps each
fiber bijectively to its image. Changing $\sigma_n$ on a fraction
$\delta$ of the points affects at most a fraction $\delta$ of pairs.
The same bound holds for changes to $v_n$ since $j\mapsto\sigma_nj$
is bijective. By Lemma~\ref{blk:lift}, $[\rho_n]$ depends only on
$v$ and $\sigma$.

Let $(w_n)$ represent $w$ and let $\eta=[\eta_n]$. The function
$\widetilde\beta_\sigma(w)$ is represented by $w_n\circ\sigma_n^{-1}$, since for
every $\kappa\in S_m$
\[
 \one_{\{\widetilde\beta_\sigma(w)=\kappa\}}
   =\beta_\sigma\big(\one_{\{w=\kappa\}}\big)
   =[\one_{\{w_n=\kappa\}}\circ\sigma_n^{-1}] .
\]
For $v,w'\in C(X,S_m)$ we have the finite identity
\[
 \one_{\{vw'=\kappa\}}
       =\sum_{ab=\kappa}\one_{\{v=a\}}\one_{\{w'=b\}},
\]
valid also for representatives. Thus pointwise products represent
products, and the pair
$(v,\sigma)(w,\eta)=(v\,\widetilde\beta_\sigma(w),\sigma\eta)$
is represented by $t\mapsto v_n(t)w_n(\sigma_n^{-1}t)$ and
$\sigma_n\eta_n$. Composing the two permutations gives
\[
 (j,i)\ \longmapsto\ \big(\eta_nj,\,w_n(\eta_nj)(i)\big)\ \longmapsto\
 \big(\sigma_n\eta_nj,\,v_n(\sigma_n\eta_nj)\,w_n(\eta_nj)(i)\big).
\]
For $t=\sigma_n\eta_nj$ we have $\eta_nj=\sigma_n^{-1}t$, so the two results agree.

If $\sigma_nj\ne j$, all $m$ pairs over $j$ move because the first
coordinate changes. If $\sigma_n j=j$ and $v_n(j)\ne1$, at least
one pair over $j$ moves. In particular every $t$ with $v_n(t)\ne1$
accounts for a moved pair over $\sigma_n^{-1}t$. Hence
\begin{equation}\label{blk:moves}
 \dH(\rho_n,1)\ge\dH(\sigma_n,1),\qquad
 \dH(\rho_n,1)\ge\frac1m\,\frac{|\{t\in X_n:v_n(t)\ne1\}|}{|X_n|} .
\end{equation}
If $\Theta(v,\sigma)=1$, both lower bounds tend to zero along
$\omega$. The first gives $\sigma=1$, the second $v=1$ by
Lemma~\ref{blk:lift}, since $m$ is fixed.
\end{proof}

Restricting the second factor to $\sigma(G)\simeq\beta(G)$ gives the second
embedding in \eqref{blk:two}. In particular we may choose representatives
of the functions $v_g$ separately for each $g$. Their cocycle identity
\eqref{blk:coc} gives the multiplication law for the resulting permutations
in the metric ultraproduct. No exact identity at each $n$ is required.

\Needspace{12\baselineskip}

\begin{proof}[Proof of Theorem~\ref{thm:D}]
Take the pairs $(v_g,\beta_g)$ of Theorem~\ref{blk:kernel} for the algebras in
\eqref{blk:ultra}. By Proposition~\ref{blk:dictionary} we can replace $\beta_g$ by
$\sigma(g)=[\sigma_n(g)]$. Thus $g\mapsto(v_g,\sigma(g))$ is a homomorphism with
kernel $K$, and so is its composition with $\Theta$,
\[
          \rho:G\longrightarrow\prod_\omega\Sym(X_n\times[m]),\qquad
          \rho(g)=\Theta(v_g,\sigma(g))=[\rho_n(g)].
\]
If $v_{g,n}:X_n\to S_m$ represent $v_g$, then
\begin{equation}\label{blk:rho}
   \rho_n(g)(j,i)=\big(\sigma_n(g)j,\,v_{g,n}(\sigma_n(g)j)(i)\big),
       \qquad (j,i)\in X_n\times[m] .
\end{equation}
By Lemma~\ref{blk:soficsub}, $G/K\simeq\rho(G)$ is sofic.
Hence $\res(G)\le K$, so $\res(G)$ is abelian.
Lemma~\ref{thm:2.1} gives soficity of $G/\res(G)$.
\end{proof}

\section{Consequences and examples}\label{sec:11}

\subsection{The abelian residual condition}\label{sec:11.1}
\begin{cor}[Comparison of the classes]\label{thm:11.1}
Every group in $\Cb$ belongs to $\Hyp_\varnothing$, and hence to $\Hyp^{(2)}$.
The hyperlinear groups $\Z\wr W$, $(\Z/p\Z)\wr W$ for a prime number $p$,
$W*\Z$ and $\Gamma$ in Section~\ref{sec:5.1} have no block model. In particular,
$\Cb\subsetneq\Hyp^{(2)}$, and $\Cb\subsetneq\Hyp_S$ for every nonempty set $S$
of prime numbers.
\end{cor}
\begin{proof}
Let $G\in\Cb$. Then $G$ is hyperlinear, and $\res(G)$ is abelian by Theorem~\ref{thm:D}.
So $G\in\Hyp_\varnothing$, and $G\in\Hyp^{(2)}$ by Corollary~\ref{thm:5.5}.

The sofic residuals of $\Z\wr W$, $(\Z/p\Z)\wr W$, $W*\Z$ and $\Gamma$
are not abelian by Corollary~\ref{thm:5.2}(a) and (d), Lemma~\ref{thm:5.1} and Proposition~\ref{thm:5.3}.
So these groups have no block model. We have $\Z\wr W\in\Hyp^{(2)}$ by Corollary~\ref{thm:5.5},
and $(\Z/p\Z)\wr W\in\Hyp_S$ for $p\in S$ by Corollary~\ref{thm:5.2}(d).
\end{proof}

This proves \eqref{eq:1.5} in conjunction with Theorems~\ref{thm:A}
and~\ref{thm:C} and Corollary~\ref{thm:5.5}.

\begin{cor}\label{thm:11.2}
Let $G$ be a countable group whose only abelian normal subgroup is $\{1\}$.
Then $G\in\Cb$ if and only if $G\in\Sof$.
\end{cor}
\begin{proof}
Let $G\in\Cb$. The subgroup $\res(G)$ is normal, and by Theorem~\ref{thm:D} it is abelian.
So it is $\{1\}$, and $G=G/\res(G)$ is sofic. The converse is contained in \eqref{eq:1.3}.
\end{proof}

The corollary applies to every countable nonabelian simple group. It also applies to every
noncyclic torsion-free hyperbolic group. In a torsion-free hyperbolic
group the centralizer $J=C_G(g)$ of any $g\ne1$ contains $\langle g\rangle$
as a subgroup of finite index \cite[Corollary~III.$\Gamma$.3.10(2)]{BH}.
To see that $J$ is cyclic, choose coset representatives $t_1,\ldots,t_d$
and write $h t_i=t_{\pi_h(i)}g^{a_i(h)}$ for $h\in J$.
Multiplication gives $a_i(hk)=a_{\pi_k(i)}(h)+a_i(k)$.
Hence $h\mapsto\sum_i a_i(h)$ is a homomorphism to $\Z$ sending $g$ to
$d$. Its kernel intersects $\langle g\rangle$ trivially and so is finite.
Torsion-freeness makes the kernel trivial. Thus a nontrivial abelian normal subgroup
would be cyclic, say $\langle c\rangle$. Conjugation on it is by a sign,
so $g^2$ commutes with $c$ for all $g$. If $g\ne1$, then $g^2\ne1$
and $g,c$ belong to the same cyclic centralizer $C_G(g^2)$. Hence they
commute, and $G=C_G(c)$ would be cyclic. In particular the torsion-free
hyperbolic group of Sandhu and Thom \cite[Theorem~A]{20} is nonsofic
and has no block model of any fixed size.

\begin{cor}[Subgroups]\label{thm:11.3}
Let $G\in\Cb$ and let $H$ be a subgroup of $G$. Then the normal subgroup of $G$
generated by $\res(H)$ is abelian.
\end{cor}
\begin{proof}
By Proposition~\ref{thm:2.2}(b), $\res(H)\leq\res(G)$. The latter
subgroup is normal and abelian by Theorem~\ref{thm:D}, so it contains
the normal closure of $\res(H)$.
\end{proof}

For nonsofic $H$ choose $1\ne h\in\res(H)$. The elements $h$ and
$tht^{-1}$ do not commute in $H*\langle t\rangle$, so $H*\Z\notin\Cb$.
Theorem~\ref{thm:C}(1) gives the additional conclusion that the block
permutations of every model restrict to a sofic approximation of $H$.
Likewise, whenever $W\le G\in\Cb$, the subgroups $gCg^{-1}$ commute
pairwise. The simple group $\Gamma$ of Proposition~\ref{thm:5.3}
contains $W$ and admits no block model.

\begin{rem}[ICC groups]\label{thm:11.4}
Let $G\in\Cb$ be ICC and not sofic, and put $R=\res(G)$. Then $R\ne\{1\}$. An ICC
group has no finite normal subgroup except $\{1\}$, so $R$ is infinite. Thus
$L(R)$ is a diffuse abelian subalgebra of the $\II$ factor $L(G)$, and it is normalized
by all unitaries $\lambda_G(g)$, which generate $L(G)$. Since $G$ is not sofic,
it is not amenable by Section~\ref{sec:2.1}. Therefore $L(G)$ is
nonamenable by \cite[Propositions~10.1.3 and~10.2.2]{AP}.
In a free group factor the normalizer
of a diffuse amenable subalgebra generates an amenable algebra, by a theorem of
Ozawa and Popa~\cite[Corollary~4.2]{17}. Thus $L(G)$ is not isomorphic to a free group factor.
Corollary~\ref{thm:11.8} gives an example of such a group $G$.
\end{rem}

\begin{rem}[Finitely generated residuals]\label{thm:11.5}
Let $G\in\Cb$, and suppose that $\res(G)$ is finitely generated. Then there is a
shorter proof that $\res(G)$ is abelian. Take a block model of $G$, and let $N$
be the kernel \eqref{blk:Ndef} of its block permutations. The group $G/N$ is a subgroup of
$\prod_\omega\Sym(X_n)$, so it is sofic by Lemma~\ref{blk:soficsub}. Hence $\res(G)\leq N$.
By Lemma~\ref{blk:virtually} the group $N$ is virtually abelian, and so is $\res(G)$. A finitely
generated virtually abelian group is residually finite. Indeed, the core of
an abelian subgroup of finite index is a finitely generated abelian normal
subgroup $J$ of finite index. In additive notation, the subgroups $nJ$,
$n\ge1$, are normal of finite index and have trivial intersection by
the structure theorem for finitely generated abelian groups.
Proposition~\ref{thm:2.2}(e) now gives the assertion. This argument
does not apply to the infinitely generated residual $C$ of $W$.
\end{rem}

\subsection{A noncentral sofic residual}\label{sec:11.2}
We use two permanence properties of block models.

\begin{lem}\label{thm:11.6}
If $G_1\in\Cr$ and $G_2\in\mathcal C_q$, then
$G_1\times G_2\in\mathcal C_{rq}$.
If $G$ has a finite-index subgroup $L\in\Cr$, then $G\in\Cr$.
\end{lem}
\begin{proof}
For a direct product take tensor products of the two models.
The block sizes and normalized traces multiply. The $2$-norm error is
at most the sum of the errors, since for unitaries $U,U',V,V'$,
\[
 U\otimes V-U'\otimes V'=(U-U')\otimes V+U'\otimes(V-V')
\]
and $\norm{A\otimes B}=\norm{A}\norm{B}$.

For the second assertion put $b=[G:L]$ and let $t_iL$, $1\le i\le b$,
list the left cosets. Define $g\cdot i$ by $gt_iL=t_{g\cdot i}L$.
Write $gt_i=t_{g\cdot i}\,c(g,i)$ with
$c(g,i)\in L$. Then $c(gh,i)=c(g,h\cdot i)c(h,i)$.
Let $(\ph_n)$ be a model of $L$ with $s_n$ blocks of dimension $r$.
On $\mathbb{C}^b\otimes\mathbb{C}^{s_n}\otimes\mathbb{C}^r$ define, for
$\xi\in\mathbb{C}^{s_n}\otimes\mathbb{C}^r$,
\[
       \theta_n(g)(\delta_i\otimes\xi)
           =\delta_{g\cdot i}\otimes\ph_n(c(g,i))\xi .
\]
The $r$-dimensional blocks have indices $(i,j)\in[b]\times[s_n]$.
Each unitary permutes them by the coset permutation followed by
the permutation within the corresponding copy of the model.
The squared multiplication
error at $(g,h)$ is the average over $i$ of the squared errors of
$\ph_n$ at $(c(g,h\cdot i),c(h,i))$, hence tends to zero.
Only the fixed cosets contribute to the trace,
\[
      \tr(\theta_n(g))=\frac1b\sum_{g\cdot i=i}
                     \tr(\ph_n(t_i^{-1}gt_i)).
\]
For $g\ne1$ each conjugate here is nontrivial, so the trace tends to
zero. At the identity the matrices are identities.
\end{proof}

\begin{cor}\label{thm:11.7}
Let the nonidentity element of $\Z/2\Z$ interchange the two
factors of $W\times W$. Then
$G=(W\times W)\rtimes(\Z/2\Z)=W\wr(\Z/2\Z)$ belongs to
$\mathcal C_1$ and $\res(G)=C\times C$ is noncentral.
\end{cor}
\begin{proof}
Proposition~\ref{thm:3.1} and Lemma~\ref{thm:11.6} give monomial
models first for $W\times W$ and then for its index-two extension $G$.
Proposition~\ref{thm:4.7}(a) gives $\res(G)=\res(W)\times\res(W)=C\times C$. The swap sends
$(c,1)$ to $(1,c)$ for $1\ne c\in C$, proving noncentrality.
\end{proof}

\subsection{An ICC group with a monomial model}\label{sec:11.3}
Replacing the transposition by the bilateral shift makes every
nonidentity conjugacy class infinite.

\begin{cor}\label{thm:11.8}
The group $W\wr\Z$ belongs to $\mathcal C_1$. It is ICC, and
$\res(W\wr\Z)=\bigoplus_{\Z} C$.
\end{cor}
\begin{proof}
The ICC assertion follows from Section~\ref{sec:4.2} and the residual
formula from Proposition~\ref{thm:4.7}(a). To construct a monomial
model, observe that $W^k$ has index $k$ in $W\wr(\Z/k\Z)$, which
therefore belongs to $\mathcal C_1$ by Proposition~\ref{thm:3.1}
and Lemma~\ref{thm:11.6}. Fix a finite $E\subset W\wr\Z$ with $1\in E$.
Choose $n$ such that $|t|\leq n$ and $f$ is supported in $[-n,n]$ for every
$(f,t)\in E$. The products of two elements of $E$ satisfy the same conditions with
$2n$ in place of $n$. Let $k>4n$. Then the integers in $[-2n,2n]$ are different
modulo $k$. So we can reduce $t$ and the arguments of $f$ modulo $k$. This gives
an injective map from $E\cup EE$ to $W\wr(\Z/k\Z)$ that preserves the products
of two elements of $E$. Compose this map with a model of $W\wr(\Z/k\Z)$, and assign
the identity matrix to all elements outside $E\cup EE$. The resulting maps are
defined on the whole group $W\wr\Z$ and send $1$ to the identity matrix, as
Definition~\ref{thm:1.3} requires. At a late stage of the model the conditions in \eqref{eq:1.1} hold
for the elements of $E$ up to a small error. Exhaust $W\wr\Z$ by finite sets $E$
and let the errors tend to zero.
\end{proof}

Thus $W\wr\Z$ admits a monomial model, whereas $\Z\wr W$ has no block model of any fixed size.

\section{Questions}\label{sec:12}
The construction of Section~\ref{blk:backfinite} gives permutations
representing a quotient of $G$. Recovering a block approximation
of $G$ itself would require control of the abelian kernel.
\begin{enumerate}
\item Does every hyperlinear group with abelian sofic residual admit
a block model? Equivalently, does $\Cb=\Hyp_\varnothing$?
\item Does every group in $\Cb$ admit a monomial model, that is, is $\Cb=\mathcal C_1$?
\item For which $r<q$ with $r\mid q$ is $\Cr\subsetneq\mathcal C_q$?
\end{enumerate}
The wreath products used in Theorems~\ref{thm:A} and~\ref{thm:B}
also suggest three questions.
\begin{enumerate}[start=4]
\item Is $\Z\wr G$ hyperlinear for every hyperlinear group $G$? By Remark~\ref{thm:4.6} this
is the question whether $\mathcal F=\Hyp$.
\item Is there a hyperlinear group whose sofic residual $R$ is nilpotent, but
not abelian? This is not possible if $R$ is generated by subgroups that are
isomorphic to $C$. In that case the abelianization $V=R/[R,R]$
is a quotient of a direct sum of copies of $C$, hence divisible and
torsion. Thus $V\otimes V=0$, since for $nv=0$ we can write
$v\otimes w=v\otimes nw'=nv\otimes w'=0$. The commutator is
biadditive modulo $[R,[R,R]]$ and induces a surjection
$V\otimes V\to[R,R]/[R,[R,R]]$. The lower central series is therefore
constant from $[R,R]$ onwards. Nilpotence forces $[R,R]=1$.
\item By Remark~\ref{thm:6.3}, ICC groups in different classes $\Hyp_S$ can have the same $\II$
factor. Can a sofic ICC group and an ICC group that is not sofic have isomorphic
$\II$ factors?
\end{enumerate}

\appendix

\section{The monomial model of \texorpdfstring{$W$}{W}}\label{sec:A}
The construction of Proposition~\ref{thm:3.1} in Section~\ref{sec:3.2}
must account for the quotient in \eqref{eq:3.1}. Reduction modulo
an odd integer $q>1$, given by $a/2^j\mapsto a(2^{-1})^j\bmod q$,
sends $z(1)$ to an element of order $q$ and therefore does not
descend to $W$.

\begin{proof}[Proof of Proposition~\ref{thm:3.1}]
We choose the characters in Thom's construction
\cite[Corollary~3.8 and second proof of Proposition~3.3]{22}
to obtain monomial representations $u_n$ of $K_0(\Lambda)$ with
\begin{equation}\label{eq:A.1}
      \lim_{n\to\infty}\tr(u_n(a))=\one_{z(\Z)}(a)
           \qquad(a\in K_0(\Lambda)).
\end{equation}

Write $\bar a$ for reduction of $a\in K_0(\Lambda)$ modulo
$q_n=4^n-1$, $n\ge1$. The image $F_n$ contains the central subgroup
$Z_n=z(\Z/q_n\Z)$, already obtained by reducing $z(\Z)$.
For $0\le\ell<2^n$ define a character by
\[
  \chi_{n,\ell}(z(\bar b))=\exp(2\pi i\ell b/q_n).
\]
The value is independent of the integral lift $b$.

Choose $t_x\in F_n$ representing each coset $x\in F_n/Z_n$.
For $f\in F_n$ put $\zeta(f,x)=t_{fx}^{-1}f t_x\in Z_n$.
Let $s_n=2^n[F_n:Z_n]$. Index the standard basis of $\mathbb{C}^{s_n}$ by
$0\le\ell<2^n$ and $x\in F_n/Z_n$. Define
\begin{equation}\label{eq:A.2}
 u_n(a)\delta_{\ell,x}
       =\chi_{n,\ell}(\zeta(\bar a,x))\,\delta_{\ell,\bar a x}
       \qquad(a\in K_0(\Lambda)).
\end{equation}
These matrices are monomial. Inserting $t_{f'x}t_{f'x}^{-1}$ gives
$\zeta(ff',x)=\zeta(f,f'x)\zeta(f',x)$, so \eqref{eq:A.2} respects products.
For fixed $\ell$ this is the pullback of
$\Ind_{Z_n}^{F_n}\chi_{n,\ell}$. When $\bar a\in Z_n$, we have
$\bar a x=x$ and $\zeta(\bar a,x)=\bar a$ by centrality.
Then $u_n(a)$ acts as the scalar $\chi_{n,\ell}(\bar a)$ on that
summand.

If $a\notin z(\Lambda)$, an entry of $a-I_8$ outside $(1,8)$ equals
$b/2^k\ne0$. Once $q_n>|b|$, this entry stays nonzero modulo $q_n$,
so $\bar a\notin Z_n$. Left multiplication by $\bar a$ on $F_n/Z_n$
fixes no coset, since $\bar a x=x$ would imply $\bar a\in Z_n$ by
normality. Thus no coordinate line is fixed and the trace is zero.

Fix $t=b/2^k\in\Lambda$ with $b\in\Z$, $k\ge0$, and take $n\ge k$. Since $4^n\equiv1\bmod q_n$,
the integer $4^n/2^k$ represents the inverse of $2^k$ modulo $q_n$.
Consequently $z(t)$ acts on the $\ell$th summand by
$\exp(2\pi i\ell t\,4^n/q_n)$. The summands have equal dimension, so
\[
 \tr(u_n(z(t)))=2^{-n}\sum_{\ell=0}^{2^n-1}
         \exp\big(2\pi i\ell t(1+1/q_n)\big).
\]
Replacing $1+1/q_n$ by $1$ changes the average by at most
$2\pi|t|\,2^n/q_n\to0$. The resulting average is $1$ if $t\in\Z$
and $0$ otherwise, since $\exp(2\pi it)$ is a $2^n$th root of unity.
This proves \eqref{eq:A.1}.

Choose a section $s:W\to K_0(\Lambda)$ of the quotient map with
$s(1)=1$ and put $\ph_n(g)=u_n(s(g))$. By \eqref{eq:A.2},
$g\in C$ fixes every coordinate line, whereas $g\notin C$ eventually
fixes none. Formula~\eqref{eq:A.1} gives the required traces.
For $g,h\in W$ we have $a=s(gh)^{-1}s(g)s(h)\in z(\Z)$, so
\[
 \norm{\ph_n(gh)-\ph_n(g)\ph_n(h)}^2
       =2-2\Rea\tr(u_n(a))\ \longrightarrow\ 0 .\qedhere
\]
\end{proof}

\Needspace{12\baselineskip}
\section{An exact formula for Bernoulli shifts}\label{app:bernoulli}

In the proof of Theorem~\ref{thm:B} the minimum of independent random
variables selected a copy of a single tensor factor. Here we use the
same construction to select a copy of the entire Bernoulli base.

Jiang and Wu \cite[Lemma~3.4(3), eq.~(7), and Proposition~4.1]{JW}
use this construction for the Thompson group factor. They compute
the probability that two selections disagree and obtain an embedding
of the ultrapower of the factor into a relative commutant. See also
the paragraph following the proof of their Proposition~4.1.

An earlier construction in the Bernoulli setting occurs in Ioana
\cite[preprint, proof of Theorem~6.2, pp.~24--26]{Ioana}. For an
infinite amenable acting group and a $\II$ factor at each site,
Ioana uses Ornstein--Weiss towers \cite{OW} to obtain uniform estimates
for sums of translated compressions of unitaries supported outside
a finite set of sites.

In the Bernoulli tensor product we can arrange that the copies used
in the minimum construction occupy disjoint sets of sites. The product
trace then gives an exact formula for the conditional expectation
onto the selected copy.

Let $G$ be a countably infinite group and $(A,\tau)$ a von Neumann algebra
with a faithful normal tracial state. Write
\[
 B=\overline{\bigotimes}_{k\in G}(A,\tau),\qquad
 M=B\rtimes_\sigma G,\qquad
 u_g a_k u_g^*=\sigma_g(a_k)=a_{gk},
\]
where $a_k$ is the copy of $a\in A$ at $k$ and $u_g$ is the canonical
unitary. Put $B_S=W^*(a_k:a\in A,\ k\in S)$ for $S\subseteq G$.
We use $\tau$ also for the product and crossed product traces.

\Needspace{14\baselineskip}
\begin{prop}\label{central:theorem}
Let $D,F\subset G$ be finite with $1\in D$ and $F\ne\varnothing$.
There is a normal unital trace-preserving $*$-embedding
$\Phi:B\to B_{G\setminus D}\subseteq B_D'\cap B$ with the following
property. Put $P=\Phi(B)$, let $E_P:B\to P$ be the trace-preserving
conditional expectation and set
$r_g=|F\cap gF|/|F\cup gF|$. For every $g\in D$ and $x\in B$,
\begin{align}
 E_P\bigl(\sigma_g(\Phi(x))\bigr)
   &=r_g\Phi(x)+(1-r_g)\tau(x)1, \label{central:expect}\\
 \norm{[u_g,\Phi(x)]}^2
   &=2\,\frac{|F\triangle gF|}{|F\cup gF|}
                \bigl(\norm{x}^2-|\tau(x)|^2\bigr). \label{central:exact}
\end{align}
\end{prop}

\begin{proof}
For $A=\mathbb C1$ the identity works. Otherwise choose a projection
$p\in A$ with $0<t=\tau(p)<1$. Put $E=DF$. We need an independent
copy of $B$ and a random variable for every $h\in E$. Choose right
translates $Es_k$ for $k\in G$ and $Et_j$ for $j\ge1$, all pairwise
disjoint and disjoint from $D$. Enumerate the two families together.
If $U$ is the union of $D$ and the finitely many translates already
chosen, only the finitely many $v\in E^{-1}U$ must be avoided for
the next translate $Ev$.

For $h\in E$ define
\[
       \iota_h(a_k)=a_{hs_k},\qquad
       X_h=\sum_{j\ge1}2^{-j}p_{ht_j}.
\]
Relabeling by the injection $k\mapsto hs_k$ gives a normal
trace-preserving $*$-embedding $\iota_h:B\to B$. Indeed the relabeling
of elementary tensors preserves their inner products and extends to a
unitary onto the $L^2$ space of the indicated tensor subalgebra,
intertwining the left actions. The norm-convergent series define
independent, identically distributed variables. A prescribed string
of $m$ binary digits has probability at most $\max(t,1-t)^m$.
Since each real number has at most two binary expansions, the common
law is atomless. All the copies $\iota_h(B)$ and the abelian algebra
generated by the $X_h$ use disjoint sites, so they commute and their
traces multiply. The use of right translates gives, for $g\in D$ and
$h\in F$,
\[
              \sigma_g\iota_h=\iota_{gh},\qquad
              \sigma_g(X_h)=X_{gh}.
\]

For each nonempty $V\subseteq E$ let $e_{V,h}$ be the projection
where $X_h$ is the unique minimum over $V$, with $e_{V,h}=0$ for
$h\notin V$. These projections partition $1$. By
Lemma~\ref{tensor:choice} the maps
\[
       \Phi_V(x)=\sum_{h\in E}e_{V,h}\iota_h(x)
\]
are normal unital trace-preserving $*$-embeddings into $B_{G\setminus D}$.
Take $\Phi=\Phi_F$. The two covariance identities give
$\sigma_g\Phi=\Phi_{gF}$ for $g\in D$. The choices for $F$ and $gF$
agree exactly when the minimum over their union occurs in their
intersection. Each index of the union is equally likely, hence
$\tau(\sum_h e_{F,h}e_{gF,h})=r_g$
\cite[Lemma~3.4, eq.~(7)]{JW}. See also \cite[eq.~(5)]{BCFM}.

In \eqref{tensor:trace} the partial trace takes values in the abelian
algebra $W^*(X_h:h\in E)$. To compute the conditional expectation onto
$P=\Phi(B)$, we first take the scalar trace in \eqref{tensor:trace}
and test against $\Phi(y)$ for every $y\in B$. We obtain
\[
 \tau\bigl(\Phi(y)^*\sigma_g(\Phi(x))\bigr)
    =r_g\tau(y^*x)+(1-r_g)\overline{\tau(y)}\tau(x).
\]
This is the inner product of the right side of \eqref{central:expect}
with $\Phi(y)$. As $\Phi(y)$ ranges over $P$, these inner products
determine $E_P(\sigma_g(\Phi(x)))$. Taking $y=x$ and expanding
$\norm{\sigma_g(\Phi(x))-\Phi(x)}^2$ gives \eqref{central:exact}.
\end{proof}

\begin{cor}\label{central:amenable}
If $G$ is amenable, there are normal unital trace-preserving
$*$-embeddings $\Phi_n:B\to B$ such that
\begin{equation}\label{central:limit}
      \lim_{n\to\infty}\sup_{\|x\|\le1}\norm{[T,\Phi_n(x)]}=0
                       \qquad(T\in M).
\end{equation}
For every free ultrafilter $\omega$ on $\N$ they induce a normal
unital trace-preserving $*$-embedding
\begin{equation}\label{central:map}
 B^\omega\ \lhook\joinrel\longrightarrow\ M'\cap B^\omega,\qquad
       [x_n]_\omega\longmapsto[\Phi_n(x_n)]_\omega .
\end{equation}
Here $M$ is the constant copy in $M^\omega$.
\end{cor}

\begin{proof}
Take finite $D_n\uparrow G$ containing $1$. By the F{\o}lner
criterion \cite[Theorem~G.5.1]{3} choose nonempty finite $F_n$ with
$|F_n\triangle gF_n|\le |F_n|/n$ for $g\in D_n$.
The maps of Proposition~\ref{central:theorem} for $D_n,F_n$ have
ranges commuting with $B_{D_n}$ and satisfy
$\norm{[u_g,\Phi_n(x)]}\le\sqrt{2/n}$ for $g\in D_n$ and $\|x\|\le1$.
For a finite sum $T_0=\sum_g b_g u_g$ with local tensor coefficients
the commutator norm is thus eventually at most
$\sqrt{2/n}\sum_g\|b_g\|$ on this ball. Such sums are dense in
$2$-norm, and replacing $T_0$ by $T$ costs at most $2\norm{T-T_0}$.
This proves \eqref{central:limit}.

The maps are contractive and preserve the $2$-norm. Thus
\eqref{central:map} is well defined and injective. The uniformity in
\eqref{central:limit} allows any bounded sequence $(x_n)$, so its
image commutes with $M$. The induced $*$-homomorphism preserves the
unit and trace. It is normal since for an increasing bounded net of
positive elements the supremum of the images is dominated by the image
of the supremum and has the same faithful trace.
\end{proof}

\medskip
\noindent\textit{Acknowledgement.}
ChatGPT and Claude were used to develop and check arguments and to
prepare the manuscript. The authors take full responsibility for its contents.


\begin{thebibliography}{99}
\setlength{\itemsep}{0.5pt minus 0.5pt}

\bibitem{1}
M.~Ab\'ert and B.~Weiss,
\emph{Bernoulli actions are weakly contained in any free action},
Ergodic Theory Dynam. Systems \textbf{33} (2013), no.~2, 323--333.
\doi{10.1017/S0143385711000988}.

\bibitem{AP}
C.~Anantharaman and S.~Popa, \emph{An introduction to $\II$ factors},
\href{https://www.math.ucla.edu/~popa/Books/IIun.pdf}{lecture notes, UCLA draft}.

\bibitem{2}
G.~Baumslag, \emph{Automorphism groups of residually finite groups},
J. London Math. Soc. \textbf{38} (1963), 117--118.
\doi{10.1112/jlms/s1-38.1.117}.

\bibitem{Bekka}
B.~Bekka, \emph{The Plancherel formula for countable groups},
Indag. Math. (N.S.) \textbf{32} (2021), 619--638.
\doi{10.1016/j.indag.2021.01.002}, \arxiv{2009.01065}.

\bibitem{3}
B.~Bekka, P.~de la Harpe and A.~Valette,
\emph{Kazhdan's property (T)}, New Mathematical Monographs \textbf{11},
Cambridge University Press, 2008. \doi{10.1017/CBO9780511542749}.

\bibitem{BH}
M.~R. Bridson and A.~Haefliger,
\emph{Metric Spaces of Non-Positive Curvature},
Grundlehren Math. Wiss. \textbf{319}, Springer, Berlin, 1999.
\doi{10.1007/978-3-662-12494-9}.

\bibitem{BCFM}
A.~Z. Broder, M.~Charikar, A.~M. Frieze and M.~Mitzenmacher,
\emph{Min-wise independent permutations},
J. Comput. System Sci. \textbf{60} (2000), 630--659.
\doi{10.1006/jcss.1999.1690}.

\bibitem{4}
N.~P. Brown, K.~J. Dykema and K.~Jung,
\emph{Free entropy dimension in amalgamated free products},
with an appendix by W.~L\"uck,
Proc. Lond. Math. Soc. (3) \textbf{97} (2008), 339--367.
\doi{10.1112/plms/pdm054}, \arxiv{math/0609080}.

\bibitem{5}
P.~Burton and K.~Juschenko,
\emph{The dyadic de Cornulier--Thom group is hyperlinear and nonsofic},
preprint (2026). \arxiv{2612.02968v1}.

\bibitem{6}
V.~Capraro and M.~Lupini,
\emph{Introduction to Sofic and Hyperlinear Groups and Connes'
Embedding Conjecture}, Lecture Notes in Math. \textbf{2136},
Springer, 2015. \doi{10.1007/978-3-319-19333-5}, \arxiv{1309.2034}.

\bibitem{CP}
V.~Capraro and L.~P\u{a}unescu, \emph{Product between ultrafilters and
applications to Connes' embedding problem}, J. Operator Theory
\textbf{68} (2012), no.~1, 165--172.
\href{https://www.theta.ro/jot/archive/2012-068-001/2012-068-001-008.pdf}{Journal text}.

\bibitem{7}
Y.~de Cornulier, \emph{Finitely presentable, non-Hopfian groups with
Kazhdan's property (T) and infinite outer automorphism group},
Proc. Amer. Math. Soc. \textbf{135} (2007), 951--959,
\doi{10.1090/S0002-9939-06-08588-1}.
Erratum, ibid. \textbf{139} (2011), 383--384,
\doi{10.1090/S0002-9939-2010-10579-8}. \arxiv{math/0502140}.

\bibitem{8}
G.~Elek and E.~Szab\'o, \emph{On sofic groups},
J. Group Theory \textbf{9} (2006), 161--171.
\doi{10.1515/JGT.2006.011}, \arxiv{math/0305352}.

\bibitem{9}
D.~Gao, S.~Kunnawalkam Elayavalli and G.~Patchell,
\emph{Soficity for group actions on sets and applications},
Res. Math. Sci. \textbf{12} (2025), Paper No.~48.
\doi{10.1007/s40687-025-00526-6}, \arxiv{2401.04945}.

\bibitem{10}
M.~Gromov, \emph{Endomorphisms of symbolic algebraic varieties},
J. Eur. Math. Soc. \textbf{1} (1999), 109--197. \doi{10.1007/PL00011162}.

\bibitem{11}
P.~de la Harpe, \emph{Simplicity of the projective unitary groups
defined by simple factors}, Comment. Math. Helv. \textbf{54} (1979),
334--345. \doi{10.1007/BF02566277}.

\bibitem{HayesKE}
B.~Hayes and S.~Kunnawalkam Elayavalli,
\emph{Approximate homomorphisms and sofic approximations of orbit
equivalence relations}, Ergodic Theory Dynam. Systems \textbf{44} (2024),
3455--3480. \doi{10.1017/etds.2024.22}, \arxiv{2306.16974}.

\bibitem{12}
B.~Hayes and A.~W. Sale, \emph{Metric approximations of wreath products},
Ann. Inst. Fourier (Grenoble) \textbf{68} (2018), no.~1, 423--455.
\doi{10.5802/aif.3166}, \arxiv{1608.02610}.

\bibitem{Ioana}
A.~Ioana, \emph{Rigidity results for wreath product $\II$ factors},
J. Funct. Anal. \textbf{252} (2007), no.~2, 763--791.
\doi{10.1016/j.jfa.2007.04.005}, \arxiv{math/0606574}.

\bibitem{JW}
B.~Jiang and W.~Wu, \emph{Central sequences and McDuff decompositions
of the Thompson group factor}, preprint (2026). \arxiv{2612.03653v1}.

\bibitem{13}
E.~Kaniuth, \emph{Der Typ der regul\"aren Darstellung diskreter Gruppen},
Math. Ann. \textbf{182} (1969), 334--339. \doi{10.1007/BF01350709}.

\bibitem{14}
D.~McDuff, \emph{Uncountably many $\II$ factors},
Ann. of Math. (2) \textbf{90} (1969), 372--377. \doi{10.2307/1970730}.

\bibitem{McDuff70}
D.~McDuff, \emph{Central sequences and the hyperfinite factor},
Proc. London Math. Soc. (3) \textbf{21} (1970), 443--461.
\doi{10.1112/plms/s3-21.3.443}.

\bibitem{15}
R.~Nicoara, S.~Popa and R.~Sasyk,
\emph{On $\II$ factors arising from 2-cocycles of w-rigid groups},
J. Funct. Anal. \textbf{242} (2007), 230--246. \doi{10.1016/j.jfa.2006.05.015}, \arxiv{math/0401139}.

\bibitem{OW}
D.~S. Ornstein and B.~Weiss,
\emph{Ergodic theory of amenable group actions. I. The Rohlin lemma},
Bull. Amer. Math. Soc. (N.S.) \textbf{2} (1980), no.~1, 161--164.
\doi{10.1090/S0273-0979-1980-14702-3}.

\bibitem{16}
N.~Ozawa, \emph{There is no separable universal $\II$-factor},
Proc. Amer. Math. Soc. \textbf{132} (2004), 487--490.
\doi{10.1090/S0002-9939-03-07127-2}, \arxiv{math/0210411}.

\bibitem{17}
N.~Ozawa and S.~Popa, \emph{On a class of $\II$ factors with at most
one Cartan subalgebra}, Ann. of Math. (2) \textbf{172} (2010), 713--749.
\doi{10.4007/annals.2010.172.713}.

\bibitem{18}
D.~S. Passman and W.~V. Temple,
\emph{Groups with all irreducible modules of finite degree},
in \emph{Algebra} (Moscow, 1998), Y.~Bahturin (ed.),
De Gruyter, Berlin--New York, 2000, 263--280.
\doi{10.1515/9783110805697.263}.
\href{https://people.math.wisc.edu/~passman/finite.pdf}{Authors' version}.

\bibitem{19}
F.~R\u{a}dulescu, \emph{The von Neumann algebra of the non-residually
finite Baumslag group $\langle a,b\mid ab^3a^{-1}=b^2\rangle$ embeds
into $\mathcal R^\omega$}, in \emph{Hot topics in operator theory},
Theta Ser. Adv. Math. \textbf{9}, Theta, Bucharest, 2008, 173--185.
\arxiv{math/0004172}.

\bibitem{Rob}
D.~J.~S. Robinson, \emph{A Course in the Theory of Groups}, 2nd ed.,
Graduate Texts in Math. \textbf{80}, Springer, New York, 1996.
\doi{10.1007/978-1-4419-8594-1}.

\bibitem{20}
H.~Sandhu and A.~Thom, \emph{An example of a non-sofic hyperbolic group},
preprint (2026). \arxiv{2610.24836v1}.

\bibitem{21}
M.~Smith, \emph{Regular representations of discrete groups},
J. Funct. Anal. \textbf{11} (1972), 401--406. \doi{10.1016/0022-1236(72)90062-6}.

\bibitem{22}
A.~Thom, \emph{Examples of hyperlinear groups without factorization
property}, Groups Geom. Dyn. \textbf{4} (2010), 195--208. \doi{10.4171/GGD/80}.

\bibitem{23}
D.~Voiculescu, \emph{A strengthened asymptotic freeness result for random
matrices with applications to free entropy}, Internat. Math. Res. Notices
\textbf{1998}, no.~1, 41--63. \doi{10.1155/S107379289800004X}.

\bibitem{24}
B.~Weiss, \emph{Sofic groups and dynamical systems},
Sankhy\=a Ser. A \textbf{62} (2000), no.~3, 350--359.
\end{thebibliography}
\end{document}